\documentclass[11pt,a4paper]{amsart}
\usepackage[T1]{fontenc}
\usepackage[utf8]{inputenc}
\usepackage[english]{babel}
\usepackage{lmodern,microtype}
\usepackage{amssymb,mathtools,mathrsfs}
\usepackage{booktabs,array,enumitem}
\usepackage{tikz}
\usetikzlibrary{arrows.meta,shapes.geometric}
\usepackage[a4paper,margin=27mm]{geometry}
\usepackage{xcolor}
\usepackage[colorlinks=true,linkcolor=blue!45!black,citecolor=green!35!black,urlcolor=blue!55!black]{hyperref}

\newtheorem{theorem}{Theorem}[section]
\newtheorem{proposition}[theorem]{Proposition}
\newtheorem{lemma}[theorem]{Lemma}
\newtheorem{corollary}[theorem]{Corollary}
\theoremstyle{definition}
\newtheorem{definition}[theorem]{Definition}
\newtheorem{example}[theorem]{Example}
\theoremstyle{remark}
\newtheorem{remark}[theorem]{Remark}

\def\<{\langle}
\def\>{\rangle}

\newcommand{\G}{\mathcal G}
\newcommand{\A}{\mathbb A}
\newcommand{\C}{\mathbb C}
\newcommand{\N}{\mathbb N}
\newcommand{\PP}{\mathbb P}
\newcommand{\Q}{\mathbb Q}
\newcommand{\Z}{\mathbb Z}
\newcommand{\Sn}{\mathfrak S}
\newcommand{\Sym}{\Lambda}
\newcommand{\Hilb}{\operatorname{Hilb}}
\newcommand{\Spec}{\operatorname{Spec}}
\newcommand{\ch}{\operatorname{ch}}

\newcommand{\cL}{\mathcal L}
\newcommand{\cT}{\mathcal T}
\newcommand{\W}{\mathcal W}
\newcommand{\FH}{\mathrm{FH}}
\newcommand{\gr}{\operatorname{gr}}

\newcommand{\End}{\operatorname{End}}
\newcommand{\Hom}{\operatorname{Hom}}
\newcommand{\Aut}{\operatorname{Aut}}
\newcommand{\bXi}{\boldsymbol{\Xi}}

\title[Differential operators for the graded Farahat--Higman algebra]
{Differential operators\\ for the graded Farahat--Higman algebra \\ and the Hilbert scheme of the plane}
\author[J.-Y. Thibon]{Jean-Yves Thibon}
\address{Laboratoire d'Informatique Gaspard-Monge,
Université Gustave Eiffel,
CNRS, ESIEE Paris,
F-77454 Marne-la-Vallée, France}
\email[Jean-Yves Thibon]{jean-yves.thibon@univ-eiffel.fr} 
\date{}

\begin{document}
\begin{abstract}
We develop a calculus of differential operators for the graded Farahat--Higman
algebra $\G$. Thanks to the Lehn--Sorger isomorphism, these operators implement
cup products in the rational cohomology of Hilbert schemes $\Hilb^n(\A^2)$ for
all $n$. Lehn's original operators for the tautological Chern characters
are recovered from the top defect part of a vertex operator introduced by Lascoux
and the author, and a normal ordering calculation gives the operators corresponding to 
Chern and Segre classes. We give explicit formulas for various base changes and product
rules in $\G$, and apply these results to other characteristic classes, in particular
those of the tangent bundle. The relations of these results with equivariant cohomology,
the quantized Hopf Hierarchy of Dubrovin, the $\W_{1+\infty}$ algebra, 
and the defect filtration on shifted symmetric functions are discussed.
This leads us to introduce an equivariant deformation of Macdonald's Lagrange basis, which arises 
as the constant term of an infinite series whose definition does not involve functional
inversion. We also review Hikita's model of $H^*(\Hilb^n(\A^2))$
in terms of MacMahon's bisymmetric functions, and give an independent proof of its
identification with the weight-$n$ quotient of $\G$. Finally, we interpret the top connection coefficients as
intersection numbers on the punctual Hilbert scheme $\Hilb_0^n(\A^2)$ and
identify the reduced incidence Hopf algebra of noncrossing partitions with a
stable homology coalgebra which is graded-dual to $\G$.
\end{abstract}

\maketitle
\setcounter{tocdepth}{1}
\tableofcontents

\section{Introduction}

This article is a continuation of \cite{LascouxThibon,Thibon}. These papers discussed various 
methods for $n$-independent calculations in the centers $Z_n =Z \C[\Sn_n]$ of all symmetric 
group algebras. 

There are several approaches to these questions. 
The oldest one is due to Farahat and Higman \cite{FarahatHigman}.
These authors proved that if conjugacy classes are represented by reduced 
cycle types (obtained by subtracting 1 to each part)
 as $C_\lambda(n)$, their structure constants
$a_{\lambda\mu}^\nu(n)$ are integer-valued polynomials in $n$,
\[
C_\lambda(n)C_\mu(n)=\sum_\nu a_{\lambda\mu}^\nu(n)C_\nu(n)
\]
and the coefficient of \(C_\nu(n)\) in top degree $|\lambda|+|\mu|$ is independent of $n$.

Another approach, due to Ivanov and Kerov, relies on a different notion of reduced cycle type,
obtained by removing an arbitrary number of fixed points, and defines a  
normalization ${\mathsf a}_{\mu;n}$ of the conjugacy class $\mu 1^{n-m}$ such that the structure
constants become nonnegative integers independent of $n$.

The center $Z_n$ can also be described as the algebra of symmetric polynomials in the Jucys--Murphy
elements $\Xi_n=\{\xi_1\ldots,\xi_n\}$. The Frobenius characteristic allows to
identify $Z_n$ with the space $\Lambda_n$ of symmetric functions of degree $n$.
In \cite{LascouxThibon}, Lascoux and the author introduced a vertex operator whose zero mode provides a generating series for differential
operators on symmetric functions ${\mathscr P}_k$,
implementing the multiplication by the power-sums $p_k(\Xi_n)$ simultaneously in all degrees.
They also derived from a matrix integral evaluation differential operators
$\Delta_\mu$
 implementing simultaneous multiplication by the Ivanov-Kerov elements, and proved that all 
these operators belonged to the basic Fock space representation of $U(\W_{1+\infty})$. In \cite{Thibon}, 
the author introduced rational symmetric series $\widehat p_\mu$ which are stable under
the normalized class product $\times$ and represent the Ivanov--Kerov elements.

The operators ${\mathscr P}_k$ are known to be related to the equivariant cohomology
of the Hilbert schemes $\Hilb^n(\A^2)$ of points of the plane. They implement the cup product
with the equivariant tautological Chern characters $\ch^T_k({\mathcal O}^{[n]})$ \cite{Vasserot}.

The Hilbert scheme provides a geometric model for symmetric functions at different levels.
The equivariant cohomology with symplectic action of the one-dimensional torus is related 
to Schur functions, which are the fixed points of the action. For the generic action with 
arbitrary weights, the fixed points correspond to Jack polynomials \cite{NakajimaJack}, and the equivariant 
$K$-theory involves Macdonald polynomials \cite{HaimanHilbert}.

The direct sum of all ordinary rational cohomology groups
\[
 {\mathbb H}=\bigoplus_{n\geq0}H^*(\Hilb^n(\A^2),\Q)
\]
is the bosonic Fock space, graded by the number of points.  This space should
not be confused with the stable algebra $\G$, which is graded by defect.
For each fixed $n$, the Lehn--Sorger isomorphism \cite{LehnSorger}
\[
 H^*(\Hilb^n(\mathbb A^2);\mathbb Q)
 \simeq \operatorname{gr}Z\mathbb Q[\mathfrak S_n]
\]
identifies the weight-$n$ cohomology ring with a finite quotient of the graded
Farahat--Higman algebra $\G$, whose structure constants are the top connection
coefficients $a_{\lambda\mu}^\nu$.  Equivalently, $\G$ is recovered from the
compatible fixed-defect cohomology groups by an inverse limit.  The cup product
at fixed weight is the associated-graded product of central convolution and is
obtained from the stable product by deleting the classes whose minimal support
is larger than $n$.  
The cup-product by the tautological Chern character
$\ch_k({\mathcal O}^{[n]})$ is implemented by Lehn's differential operator, which
is the top-defect component of our ${\mathscr P}_k$.

The purpose of this paper is to develop systematically such calculations in the graded Farahat--Higman algebra,
 and the associated differential operators. After recalling the necessary background
on differential operators (Section \ref{sec:stable-calculus}), we introduce the graded Farahat--Higman algebra and its various bases, and derive several product and base change formulas (Section  \ref{sec:FH}).
All cohomology and homology groups are taken with rational coefficients,
and the geometric constructions are over $\C$.
In Section \ref{sec:Hilb},
we provide some geometric background on the Hilbert scheme, and in Section \ref{sec:LS}, we explain the Lehn--Sorger isomorphism. In Section \ref{sec:content-homogenization}, we recover Lehn's Chern character operator from the defect homogenized vertex operator, and derive from it normally ordered differential operators
for multiplication by tautological Chern and Segre classes. Section \ref{sec:stable-Chern-multiplication} provides alternative descriptions of the multiplication by characteristic classes, 
with several examples, and recovers the Lehn--Sorger
isomorphism by the normal ordering method of Section \ref{sec:content-homogenization}.
Then, the algebra of differential operators generated by Lehn's operators and the Heisenberg modes is identified as a Block algebra, and
the Ben Dali basis of $\G$ is used to express the conjugacy classes operators as integral polynomials in the Chern classes operators.  
In Section \ref{sec:tangent}, the formalism is applied to the tangent bundle, and 
Section \ref{sec:characteristic-class-calculus} gives various examples of 
calculations with characteristic classes. Section \ref{sec:shifted-defect} discusses the relations with shifted symmetric functions and equivariant cohomology. The introduction of the Rees algebra allows to identify
the equivariant Chern character operators with the Hamiltonians of Dubrovin's quantized Hopf hierarchy, and the main results of his paper \cite{DubrovinSFT} are recovered as consequences of our formalism. Section \ref{sec:equivariant-Lagrange} introduces a deformation of the Lagrange basis adapted to the equivariant context and gives some applications. In Section \ref{sec:Hikita-fixed-scheme}, we describe Hikita's model of the rational cohomology in terms of multisymmetric functions and give an independent proof of his theorem relying only upon Lehn--Sorger. Finally,
Section \ref{sec:homological-Lagrange} interprets the Lagrange basis in the homology of the punctual Hilbert scheme $P_n=\Hilb_0^n(\A^2)$, realizes Macdonald's top connection coefficients as intersection numbers on $P_n$, and identifies the homological diagonal with the incidence coproduct of noncrossing partitions.
\section{The stable class calculus}

\label{sec:stable-calculus}

\subsection{Two normalizations of the class product}
\label{subsec:two-class-products}

Let $\Lambda$ be the algebra of symmetric functions, endowed with the Hall scalar product
\[
 \Sym=\Q[p_1,p_2,\ldots],
 \qquad
 \langle p_\lambda,p_\mu\rangle
   =z_\lambda\delta_{\lambda\mu},
\]
with
\(z_\lambda=\prod_{i\geq1}i^{m_i(\lambda)}m_i(\lambda)!\).

Let $\mathbf C_\rho$ be the sum of the permutations of ordinary cycle
type $\rho\vdash n$.  We use the Frobenius characteristic
\begin{equation}\label{eq:Frobenius-class-sum-normalization}
 \operatorname{ch}_n(\mathbf C_\rho)=\frac{p_\rho}{z_\rho}.
\end{equation}
Transporting multiplication in the center $Z\Q[\Sn_n]$ through
$\operatorname{ch}_n$ defines the unnormalized central product
\begin{equation}\label{eq:star-product-definition}
 F\star_nG
 :=\operatorname{ch}_n\!\left(
   \operatorname{ch}_n^{-1}(F)\operatorname{ch}_n^{-1}(G)
  \right)
 \qquad(F,G\in\Sym_n).
\end{equation}
This is the product whose defect-associated graded is identified with
cup product by the Lehn--Sorger theorem.

The earlier papers \cite{LascouxThibon,Thibon} use instead the normalized
class product
\begin{equation}\label{eq:times-star-normalization}
 F\times_nG:=\frac1{n!}(F\star_nG).
\end{equation}
Products of different weights are declared to be zero.  To compare the
two normalizations, let $e_\lambda$ be the primitive central idempotent
associated with the irreducible representation $[\lambda]$.  Since
\[
 \operatorname{ch}_n(e_\lambda)=\frac{f^\lambda}{n!}s_\lambda,
 \qquad e_\lambda e_\mu=\delta_{\lambda\mu}e_\lambda,
\]
we obtain
\begin{align}
 s_\lambda\star_ns_\mu
 &=\delta_{\lambda\mu}\frac{n!}{f^\lambda}s_\lambda,
 \label{eq:star-Schur-spectrum}\\
 s_\lambda\times_ns_\mu
 &=\delta_{\lambda\mu}\frac1{f^\lambda}s_\lambda.
 \label{eq:times-Schur-spectrum}
\end{align}
Thus $\star_n$ is the product transported literally from the center,
whereas $\times_n$ is its $n!$-normalized version.

The normalization by $n!$ is precisely what makes the rational series
used below stable.  If the weight-$n$ components of two stable series
$A,B$ have the form
\[
 [A]_n=n!a_n,\qquad [B]_n=n!b_n,
\]
then
\begin{equation}\label{eq:stable-times-fixed-star}
 \frac1{n!}[A\times B]_n=a_n\star_nb_n.
\end{equation}
Consequently, computations performed with $\times$ on the stable
representatives are exactly the computations performed with $\star_n$
on the corresponding fixed-weight class sums.

Ivanov and Kerov proved that the normalized elements
${\mathsf a}_{\mu;n}=(n)_mp_{\mu,1^{n-m}}$ have structure constants
independent of $n$:
\[
 {\mathsf a}_{\mu;n}\times {\mathsf a}_{\nu;n}
 =\sum_\lambda d_{\mu\nu}^{\lambda}{\mathsf a}_{\lambda;n},
 \qquad d_{\mu\nu}^\lambda\in\N.
\]
In this formula the power-sum normalization differs by the factor
$z_\mu$ from the class-sum normalization.  The latter will be denoted by
$\widehat C_\mu=\widehat p_\mu/z_\mu$ in
Subsection~\ref{subsec:stable-integral-recall}.  This stability statement
can be proved by the differential-operator formalism recalled below
\cite{Thibon}.

\subsection{Jucyc-Murphy elements and a vertex operator} \label{subsec:LT-vertex-recall}
The direct sum \(\bigoplus_{n\geq0}\Sym_n\) is the charge-zero bosonic
Fock space.  Creation and annihilation operators are
\begin{equation}\label{eq:Heisenberg-recall}
 \alpha_{-r}=p_r,
 \qquad
 \alpha_r=r\frac{\partial}{\partial p_r}
 \quad(r\geq1),
 \qquad
 [\alpha_r,\alpha_s]=r\delta_{r,-s}.
\end{equation}
The energy operator is
\[
 \mathcal E=\sum_{r\geq1}r p_r\frac{\partial}{\partial p_r};
\]
it acts by the scalar \(n\) on \(\Sym_n\).

Let \(\Xi_n=(\xi_1,\ldots,\xi_n)\) be the Jucys--Murphy alphabet,
\[
 \xi_j=\sum_{i<j}(i,j).
\]
The elements \(\xi_j\) commute, and a symmetric function of them is
central.  On the irreducible representation indexed by \(\lambda\),
\(f(\Xi_n)\) acts by the scalar \(f(C_\lambda)\), where
\[
 C_\lambda=\{j-i:(i,j)\in\lambda\}
\]
is the multiset of contents of the Young diagram.

Introduce the normally ordered vertex operator
\begin{align}
 V(z;q)
 &:=\exp\left(\sum_{k\geq1}(q^k-1)p_k\frac{z^k}{k}\right)
    \exp\left(\sum_{k\geq1}(1-q^{-k})z^{-k}
                    \frac{\partial}{\partial p_k}\right)
 \label{eq:LT-vertex-recall}\\
 &=\  :\!\exp\left(
       \sum_{k\neq0}\frac{1-q^{-k}}{k}z^{-k}\alpha_k
                 \right)\!:\ 
   =\sum_{m\in\Z}V_m(q)z^{-m}.
\end{align}
Here normal ordering means that all creation operators are placed to the
left of all annihilation operators.  If \([z^0]\) denotes the constant
term in \(z\), then the single operator
\begin{equation}\label{eq:LT-content-generating-operator}
 \mathscr D(q)
 :=[z^0]\frac{V(z;q)-1}{(q-1)(1-q^{-1})}-\mathcal E
\end{equation}
implements, simultaneously in every weight, multiplication by
\begin{equation}\label{eq:LT-JM-exponential}
 \sum_{i=1}^n(q^{\xi_i}-1).
\end{equation}
More precisely, after writing \(q=e^t\),
\begin{equation}\label{eq:content-modes-definition}
 \mathscr D(e^t)=\sum_{d\geq1}\frac{t^d}{d!}\mathscr P_d,
\end{equation}
At fixed weight, the precise normalization is
\begin{equation}\label{eq:content-modes-star-times}
 \mathscr P_d\big|_{\Sym_n}
 =\operatorname{ch}_n\!\bigl(p_d(\Xi_n)\bigr)\star_n-
 =\left(n!\operatorname{ch}_n\!\bigl(p_d(\Xi_n)\bigr)\right)
   \times_n- .
\end{equation}
Equivalently,
\begin{equation}\label{eq:content-mode-Schur-spectrum-recall}
 \mathscr P_d(s_\lambda)=p_d(C_\lambda)s_\lambda.
\end{equation}
Thus the vertex operator packages all power sums of the
Jucys--Murphy elements \cite{LascouxThibon}.

There is a symmetric normalization which is often encountered in the literature.
It is adapted to the usual convention of vertex algebras, where fermionic operators have half-integer
weight (spin).
Write
\begin{equation}\label{eq:zeta-q-definition}
 q=e^t,
 \qquad
 \varsigma(t)=q^{1/2}-q^{-1/2}.
\end{equation}
Then
\[
 (q-1)(1-q^{-1})=\varsigma(t)^2.
\]
Moreover the change of spectral variable \(z\mapsto q^{-1/2}z\)
symmetrizes the two halves of the vertex:
\begin{align}
 \widetilde V(z;q)
 &:=V(q^{-1/2}z;q)\notag\\
 &=\exp\left(\sum_{k\geq1}
       (q^{k/2}-q^{-k/2})p_k\frac{z^k}{k}\right)
   \exp\left(\sum_{k\geq1}
       (q^{k/2}-q^{-k/2})z^{-k}
       \frac{\partial}{\partial p_k}\right).
 \label{eq:symmetric-vertex-normalization}
\end{align}
The constant mode is unchanged:
\(\widetilde V_0(q)=V_0(q)\).  Consequently
\begin{equation}\label{eq:content-versus-completed-cycle-vertex}
 \mathscr D(e^t)+\mathcal E
 =\frac{\widetilde V_0(e^t)-1}{\varsigma(t)^2}.
\end{equation}
Multiplying this identity by \(\varsigma(t)\) produces the standard
completed-cycle series.  Indeed, set
\begin{equation}\label{eq:unregularized-shifted-power-sums}
 \mathbf p_r^0(\lambda)
 :=\sum_{i\geq1}
 \left[
  (\lambda_i-i+\tfrac12)^r-(-i+\tfrac12)^r
 \right].
\end{equation}
The elementary row-by-row identity
\begin{equation}\label{eq:contents-to-shifted-exponentials}
 \varsigma(t)\sum_{\square\in\lambda}e^{t c(\square)}
 =\sum_{i\geq1}
 \left(
  e^{t(\lambda_i-i+1/2)}-e^{t(-i+1/2)}
 \right)
\end{equation}
gives
\begin{equation}\label{eq:completed-cycle-vertex-spectrum}
 \frac{\widetilde V_0(e^t)-1}{\varsigma(t)}s_\lambda
 =\left(
   \sum_{r\geq1}\frac{t^r}{r!}\mathbf p_r^0(\lambda)
  \right)s_\lambda.
\end{equation}
After adding the conventional partition-independent vacuum constants
to \(\mathbf p_r^0\), the coefficients on the right are precisely the
shifted power sums corresponding to the completed cycles of
Okounkov and Pandharipande
\cite{OkounkovPandharipandeCompletedCycles}.

For example, the coefficient of \(t\) in
\eqref{eq:LT-content-generating-operator} is the cut-and-join operator
\begin{equation}\label{eq:full-cut-and-join-recall}
 \mathscr P_1
 =\frac12\sum_{i,j\geq1}
 \left(
 (i+j)p_ip_j\frac{\partial}{\partial p_{i+j}}
 +ij p_{i+j}\frac{\partial^2}{\partial p_i\partial p_j}
 \right).
\end{equation}

\subsection{Stable rational series and matrix integrals}
\label{subsec:stable-integral-recall}

Let \(\mu\) be a partition of $m$.  The rational stable series of \cite{Thibon} is
\begin{equation}\label{eq:hat-p-mu-recall}
 \widehat p_\mu
 =\frac{m!p_\mu}{(1-p_1)^{m+1}}.
\end{equation}
Its component of weight \(n\geq m\) is the Ivanov-Kerov class ${\mathsf a}_{\mu;n}$
\begin{equation}\label{eq:hat-p-component-recall}
 [\widehat p_\mu]_n
 =\frac{n!}{(n-m)!}p_\mu p_1^{n-m}.
\end{equation}
The class-sum normalization is
\begin{equation}\label{eq:hat-C-mu-recall}
 \widehat C_\mu=\frac{\widehat p_\mu}{z_\mu}.
\end{equation}
If $\mu$ has no parts equal to one, then
\begin{equation}\label{eq:hat-C-fixed-weight-component}
 [\widehat C_\mu]_n
 =n!\,\operatorname{ch}_n\!\left(\mathbf C_{\mu\sqcup1^{n-m}}\right)
 =n!\frac{p_\mu p_1^{n-m}}{z_\mu(n-m)!}.
\end{equation}
Combining \eqref{eq:stable-times-fixed-star} and
\eqref{eq:hat-C-fixed-weight-component} shows that the stable
$\times$-product of the $\widehat C_\mu$ has the same structure
constants as the fixed-weight $\star_n$-product of the class sums.

The stability of \eqref{eq:hat-p-mu-recall} follows from the existence
of associated differential operators, which can be defined by means of matrix integrals
\cite{LascouxThibon}.

Let \(\Gamma\) be the coproduct dual to \(\times\):
\begin{equation}\label{eq:class-coproduct-definition-recall}
 \langle\Gamma(F),G\otimes H\rangle
 =\langle F,G\times H\rangle.
\end{equation}
Let \(A,B\) be Hermitian \(N\times N\) matrices and
\(Z\in M_N(\C)\).  With
\begin{equation}\label{eq:modified-Gaussian-measure-recall}
 d\mu_{A,B}(Z)
 =(2\pi)^{-N^2}
 \exp\left\{-\frac12\operatorname{tr}
       (ZZ^*-AZBZ^*)\right\}\,dZ,
\end{equation}
one has, for \(N\) large enough,
\begin{equation}\label{eq:matrix-integral-stable-coproduct-recall}
 \Gamma(\widehat p_\mu)(A,B)
 =\int_{M_N(\C)}p_\mu(AZBZ^*)\,d\mu_{A,B}(Z).
\end{equation}
The total mass (assuming convergence)  is the Cauchy kernel
\begin{equation}\label{eq:modified-Gaussian-total-mass-recall}
 \int_{M_N(\C)}d\mu_{A,B}(Z)
 =\prod_{i,j}(1-a_ib_j)^{-1}
 =\sigma_1(AB).
\end{equation}
Wick's
formula expands \eqref{eq:matrix-integral-stable-coproduct-recall} and,
after dualization, produces the differential operator of stable
multiplication by \(\widehat p_\mu\).

\subsection{\texorpdfstring{The operators \(\Delta_\mu\) and
\(\mathcal W_{1+\infty}\)}{The operators Delta(mu) and W(1+infinity)}}

Define \(\Delta_\mu\) by
\begin{equation}\label{eq:stable-Delta-definition-recall}
 \Delta_\mu F=\widehat p_\mu\times F.
\end{equation}
Formula \eqref{eq:matrix-integral-stable-coproduct-recall} provides its
normally ordered expansion as follows \cite{LascouxThibon}.
Choose a permutation $\sigma\in\Sym_m$ of
cycle type $\mu$.  For $L=(l_1,\ldots,l_m)\in(\mathbb Z_{>0})^m$
and $\tau\in\Sym_m$, define
\begin{equation}\label{eq:p-L-tau}
  p_L^\tau
  =\prod_{c\in\operatorname{Cycles}(\tau)}
    p_{\sum_{i\in c}l_i}.
\end{equation}
The operator implementing the $\times$-multiplication by
$\widehat p_\mu$ is
\begin{equation}\label{eq:A-mu-explicit}
  \Delta_\mu
  =\sum_{l_1,\ldots,l_m\geq1}
    \sum_{\tau\in\Sym_m}
    p_L^{\sigma\tau}D_{p_L^\tau}.
\end{equation}

For any symmetric function \(f\), we use \(f(\Xi)\) for the
simultaneous complete content operator whose restriction to weight
\(n\) is multiplication by \(f(\Xi_n)\).

There are therefore two complementary commuting families:
\begin{equation}\label{eq:two-stable-operator-families}
 \begin{array}{c|c|c}
 \text{central element}&\text{operator}&\text{eigenvalue on }s_\lambda\\ \hline
 p_d(\Xi)&\mathscr P_d&p_d(C_\lambda)\\
 \widehat p_\mu&\Delta_\mu&p_\mu^\#(\lambda).
 \end{array}
\end{equation}
Here \(p_\mu^\#\) is the normalized central character in the 
notation of \cite{OkounkovOlshanski}.  The vertex
modes \(V_m(q)\), or equivalently their coefficients at \(q=e^t\),
generate the charge-one bosonic representation of
\(\mathcal W_{1+\infty}\).  The content operators \(\mathscr P_d\)
belong to its completed enveloping algebra.  The matrix-integral
operators \(\Delta_\mu\), which multiply by normalized stable
conjugacy classes, belong to the same completed commutative algebra
\cite{LascouxThibon}.

The distinction between these two families is important.  The
\(\mathscr P_d\) come from symmetric functions of the Jucys--Murphy
alphabet, whereas the \(\Delta_\mu\) come from individual stable
conjugacy classes.  They are related by a triangular change of basis.
Passing to the highest-defect symbols of either family will give the
Farahat--Higman operators studied below.

\subsection{Partial permutations}

A partial permutation of \([n]\) is a pair \((d,\sigma)\), where
\(d\subseteq[n]\) and \(\sigma\in\Sn_d\).  Extend \(\sigma\) by the
identity outside \(d\), and define \cite{IvanovKerov}
\[
 (d,\sigma)(e,\tau)=(d\cup e,\sigma\tau).
\]
Passing to invariants under relabelling and then to the projective limit
over \(n\) gives the Ivanov--Kerov algebra \(\mathcal A_\infty\).  Its
basis ${\mathsf a}_\mu$ is indexed by ordinary partitions, and its projection to
\(Z\C[\Sn_n]\) simply forgets the chosen support.  The associated graded
algebra for the defect filtration is 
the algebra \(\mathcal G\) defined in Section \ref{sec:FH}. 
The Ivanov-Kerov  algebra is isomorphic to
our stable class algebra by ${\mathsf a}_\mu\mapsto \hat p_\mu$ and also to the algebra
of shifted symmetric functions by ${\mathsf a}_\mu\mapsto p^\#_\mu$, where $p_\mu^\#(\lambda)$
is defined as the eigenvalue of $\Delta_\mu$ on the Schur function $s_\lambda$.

\section{Stable conjugacy classes and the Farahat--Higman algebra}
\label{sec:FH}

\subsection{Reduced cycle types}

A partition \(\lambda=(\lambda_1,\ldots,\lambda_\ell)\) will encode
cycles of lengths \(\lambda_i+1\).  In \(\Sn_n\), it determines the
ordinary cycle type
\[
 \lambda^+[n]
 = (\lambda_1+1,\ldots,\lambda_\ell+1,
       1^{\,n-|\lambda|-\ell(\lambda)}),
\]
provided
\[
 N(\lambda):=|\lambda|+\ell(\lambda)\leq n.
\]
We call \(\lambda\) the \emph{reduced cycle type}, \(|\lambda|\) its
\emph{defect}, and \(N(\lambda)\) its minimal support.  If \(\sigma\) has
reduced type \(\lambda\), then
\[
 |\lambda|=n-\#\{\text{cycles of }\sigma\}.
\]
Conversely, if $\mu=\lambda^+[n]$, we set $\bar \mu=(\mu_1-1,\cdots,\mu_r-1)=\lambda$.

Let \(C_\lambda(n)\) be the sum of all permutations of reduced type
\(\lambda\) in \(\C[\Sn_n]\), and set it equal to zero when
\(N(\lambda)>n\). 
Farahat and Higman proved that there exist integral valued polynomials  $a_{\lambda\mu}^\nu(n)$
such that
\[
C_\lambda(n)C_\mu(n)=\sum_\nu a_{\lambda\mu}^\nu(n)C_\nu(n)
\]

 The filtration by defect satisfies
\[
 \deg(C_\lambda(n)C_\mu(n))\leq |\lambda|+|\mu|.
\]
The coefficient of \(C_\nu(n)\) in top degree
\(|\nu|=|\lambda|+|\mu|\) is independent of \(n\).  We denote it by
\(a_{\lambda\mu}^{\nu}\).

\begin{definition}
The graded Farahat--Higman algebra \({\mathcal G} =\gr \FH \) is the vector space
with basis \((c_\lambda)_\lambda\) and product
\[
 c_\lambda c_\mu
 =\sum_{|\nu|=|\lambda|+|\mu|}
    a_{\lambda\mu}^{\nu}c_\nu.
\]
\end{definition}
Only factorizations without loss of defect survive.  

\subsection{The Lagrange basis and Macdonald's theorem}
\label{sec:Lagrange}
Let
\[
 H(t)=\sigma_t(X)=\sum_{n\geq0}h_nt^n
 =\exp\left(\sum_{r\geq1}\frac{p_r}{r}t^r\right),
\]
and define the Lagrange series by
\[
 g(t)=\sum_{n\geq0}g_nt^n,\qquad g(t)=H(tg(t)).
\]

The Lagrange transform \(\cL\) is the graded automorphism of \(\Sym\) determined by
\(\cL(h_n)=g_n\). Let
\[
 \cT=(\cL^{-1})^\perp.
\]
The Lagrange basis is defined as $g_\lambda=\cL(h_\lambda)$.

The $k$-Lagrange series \cite{NovelliThibonGeode} can be  defined 
by\footnote{When $t$ is omitted, it is assumed to be 1. The underlying alphabet $X$
is usually omitted when there is no ambiguity.}

\begin{equation}\label{eq:klag}
g^{(k)} = \cL^k(H) = \sum_{n\ge 0}h_n\left(g^{(k)}\right)^{kn}
\end{equation}
or equivalently by $g^{(k)}=\phi_k(g)$, 
where $\phi_k$ is the algebra morphism sending $h_n$ to $h_{n/k}$ if $n$ is divisible by
$k$, and to 0 otherwise. 
Note also that\begin{equation}
g^{(k)}=\sum_{n\ge 0}g_n^{(k-1)}\left[g^{(k)}\right]^n
\end{equation}

The hierarchy of $k$-Lagrange series can be extended to negative values of $k$, 
and in fact to any complex value of $k$, since \eqref{eq:klag} still makes sense 
in this case. Then, $g^{(0)}$ is just
$\sigma_1$, and 
\begin{equation}
g^{(-1)} = \sum_{n\ge 0}h_n\left[g^{(-1)}\right]^{-n},
\end{equation}
which can be interpreted as defining  $g^{(0)}$ in terms of $g^{(-1)}$. 
It can be shown that  $g^{(-1)}=g(-X)^{-1}$, see \cite{NovelliThibonGeode} and references therein.

For example,
\begin{align*}
g &= 1+h_1+ (h_2+h_{11}) +(h_3+3 h_{21}+h_{111})+\cdots\\
&=1+e_1+(-e_2+2e_{11})+(e_3-5e_{21}+5e_{111})+\cdots\\
g^{(2)}&= 1+ h_1 +(h_2+2h_{11}) +(h_3+6h_{21}+5h_{111})+\cdots\\
&=1+r_1+(-e_2+3e_{11})+(e_3-8e_{21}+12e_{111})+\cdots\\
g^{(-1)}&= 1+h_1+(h_2-h_{11})+(h_3-3h_{21}+2h_{111})+\cdots\\
&=1+e_1 -e_2+(e_{3}+e_{21})+\cdots
\end{align*}

\begin{theorem}\cite[Ch.7, Ex. 24-25]{Macdonald}
If
\[
 \Delta g_\nu=\sum_{\lambda,\mu}
 a_{\lambda\mu}^{\nu}g_\lambda\otimes g_\mu,
\]
then \(a_{\lambda\mu}^{\nu}\), in total degree
\(|\nu|=|\lambda|+|\mu|\), is the top connection coefficient and
\[
 c_\lambda c_\mu=\sum_\nu a_{\lambda\mu}^{\nu}c_\nu.
\]
\end{theorem}
Thus, $c_\lambda$ can be identified with the dual basis of $g_\lambda$.

\begin{proposition}
For \(n\geq1\),
\[
 \cL(p_n)=h_n[nX]=[u^n]H(u)^n.
\]
Since \((c_\lambda)\) is dual to \((g_\lambda)\), we have
\[
 c_\lambda=\cT(m_\lambda).
\]
\end{proposition}

\begin{proof}
Put \(w=tg(t)\), so that \(w=tH(w)\).  Lagrange inversion applied to
\(\log H(w)\) gives
\[
 n[t^n]\log g(t)=[u^n]H(u)^n.
\]
This is the first formula.  For the second, use the duality of the
monomial and complete bases:
\[
 \langle\cT(m_\lambda),g_\mu\rangle
 =\langle m_\lambda,\cL^{-1}(g_\mu)\rangle
 =\langle m_\lambda,h_\mu\rangle=\delta_{\lambda\mu}.
\]
\end{proof}

\subsection{Principal symbols of Jucys--Murphy evaluations}

Let \(\FH\) denote the completed filtered Farahat--Higman algebra, with
basis represented in weight \(n\) by the class sums
\(C_\lambda(n)\).  Its associated graded algebra is \(\mathcal G\).
We write
\[
 \pi:\FH\longrightarrow\mathcal G,
 \qquad C_\lambda(n)\longmapsto c_\lambda,
\]
for passage to the principal symbol.  Thus \(\pi\) means the top
homogeneous component on each filtered piece; its multiplicative content
is the familiar identity
\(\pi(ab)=\pi(a)\pi(b)\) for principal symbols.

Let
\[
 \Xi_n=(\xi_1,\ldots,\xi_n),
 \qquad \xi_i=\sum_{j<i}(j,i),
\]
be the Jucys--Murphy alphabet.
For a homogeneous symmetric function \(f\), we write
\begin{equation}\label{eq:stable-JM-symbol-notation}
 f(\bXi):=\pi\bigl(f(\Xi_n)\bigr)
\end{equation}
once \(n\) is large enough relative to \(\deg f\).  Thus
\(f(\Xi_n)\) denotes the complete central element, including its
lower-defect terms, whereas \(f(\bXi)\) denotes its stable principal
symbol.

\begin{proposition}\label{prop:JM-principal-symbol}
For every homogeneous symmetric function \(f\), and for \(n\) large
enough relative to its degree,
\[
 f(\bXi)=f(X).
\]
Here the right-hand side is read in
\(\mathcal G\simeq\Sym\), in the convention in which \(p_r(X)=c_r\).
\end{proposition}

\begin{proof}
The formula of \cite{LascouxThibon} for \(p_r(\Xi_n)\) shows that its
highest-defect, \(n\)-independent term is \(c_r\).  Since the power sums
freely generate \(\Sym\) and principal symbols are multiplicative, the
assertion follows for every \(f\).  This is Murray's projection theorem
\cite{Murray}, written in our convention.
\end{proof}

This observation also makes the top coefficients of monomial evaluations
particularly transparent.  Write
\[
m_\lambda(\bXi)=\sum_\mu L_\mu^\lambda c_\mu
\]
in the associated graded algebra.  Since \((c_\mu)\) is dual to
the Lagrange basis \((g_\mu)\),
\begin{equation}\label{eq:MN-duality}
 L_\mu^\lambda=\langle m_\lambda,g_\mu\rangle,
 \qquad
 g_\mu=\prod_{i=1}^{\ell(\mu)}
 \frac{1}{\mu_i+1}h_{\mu_i}[(\mu_i+1)X].
\end{equation}
Indeed, Lagrange inversion gives
\[
 g_r=\sum_{\alpha\vdash r}\operatorname{RC}(\alpha)h_\alpha,
 \qquad
 \operatorname{RC}(\alpha)=
 \frac{r!}{(r-\ell(\alpha)+1)!\prod_{j\geq1}m_j(\alpha)!}.
\]
Taking the coefficient of \(h_\lambda\) in \(g_\mu=\prod_i g_{\mu_i}\)
therefore yields
\begin{equation}\label{eq:MN-refinement}
 L_\mu^\lambda=
 \sum_{\substack{
  \lambda^{(1)}\sqcup\cdots\sqcup\lambda^{(\ell(\mu))}=\lambda\\
  |\lambda^{(i)}|=\mu_i}}
 \prod_{i=1}^{\ell(\mu)}
 \operatorname{RC}(\lambda^{(i)}).
\end{equation}
This formula is due to  Matsumoto and Novak \cite{MatsumotoNovak}; 
it is simply the $h$-expansion of the Lagrange basis.

\subsection{The changes of basis from \(p\) to \(g\) and from \(c\) to \(p\)}
\label{subsec:Lagrange-changes-of-basis}

We now derive two changes of basis that will be used
later.  The first one expresses the power sums in the multiplicative
Lagrange basis.  The second one follows from it by inserting the first
change of basis into the Cauchy kernel.  

Write
\[
 g(z;Y)=1+\sum_{n\geq1}g_n(Y)z^n.
\]
The defining Lagrange equation is
\begin{equation}\label{eq:Lagrange-series-alphabet-Y}
g(z;Y) = \sigma_{zg(z;Y)}(Y).
\end{equation}
Put
\[
 t=zg(z;Y).
\]
Equation \eqref{eq:Lagrange-series-alphabet-Y} then gives
\[
 g(z;Y)=\sigma_t(Y),
 \qquad
 \log g(z;Y)=\sum_{s\geq1}\frac{p_s(Y)}s t^s.
\]
We shall re-expand the left-hand side as a series in the generators
\(g_n(Y)\).

Set
\[
 A(z)=\sum_{n\geq1}g_n(Y)z^n,
 \qquad g(z;Y)=1+A(z),
\]
and denote by \(Z(t)\) the compositional inverse of
\(t=z(1+A(z))\).  Thus
\begin{equation}\label{eq:inverse-Lagrange-g-series}
 Z(t)=\frac{t}{1+A(Z(t))}.
\end{equation}
Consequently
\begin{equation}\label{eq:power-sum-as-Lagrange-coefficient}
 \frac{p_s(Y)}s
 =[t^s]\log\bigl(1+A(Z(t))\bigr).
\end{equation}
We apply Lagrange--B\"urmann in the form
\[
 [t^s]F(Z(t))
 =\frac1s[z^{s-1}]F'(z)\phi(z)^s,
 \qquad Z=t\phi(Z),
\]
with
\[
 F(z)=\log(1+A(z)),
 \qquad \phi(z)=(1+A(z))^{-1}.
\]
It follows that
\begin{align}
 \frac{p_s(Y)}s
 &=\frac1s[z^{s-1}]
       \frac{A'(z)}{(1+A(z))^{s+1}}\notag\\
 &=-\frac1{s^2}[z^{s-1}]
       \frac{d}{dz}(1+A(z))^{-s}\notag\\
 &=-\frac1s[z^s](1+A(z))^{-s}.
 \label{eq:LB-power-sum-intermediate}
\end{align}
Expanding the last member by the binomial theorem gives
\begin{align}
 \frac{p_s(Y)}s
 &=\sum_{r\geq1}\frac{(-1)^{r-1}}s
       \binom{s+r-1}{r}[z^s]A(z)^r\notag\\
 &=\sum_{r\geq1}\frac{(-1)^{r-1}}{r!}
       \frac{(s+r-1)!}{s!}
       \sum_{\substack{i_1,\ldots,i_r\geq1\\
                       i_1+\cdots+i_r=s}}
       g_{i_1}(Y)\cdots g_{i_r}(Y).
 \label{eq:power-sums-in-Lagrange-basis}
\end{align}
For example,
\begin{equation}\label{eq:first-power-sums-in-g-basis}
 p_1=g_1,\qquad
 p_2=2g_2-3g_1^2,\qquad
 p_3=3g_3-12g_2g_1+10g_1^3.
\end{equation}

We next insert \eqref{eq:power-sums-in-Lagrange-basis} into the
Cauchy kernel for the dual bases \((c_\lambda)\) and
\((g_\lambda)\):
\begin{align}
 \sum_\lambda c_\lambda(X)g_\lambda(Y)
 &=\sigma_1(XY)
  =\exp\left(\sum_{s\geq1}\frac{p_s(X)p_s(Y)}s\right)\notag\\
 &=\exp\left(
   \sum_{r\geq1}\frac{(-1)^{r-1}}{r!}
   \sum_{i_1,\ldots,i_r\geq1}
   \frac{(i_1+\cdots+i_r+r-1)!}
        {(i_1+\cdots+i_r)!}\right.\notag\\[-1mm]
 &\hspace{37mm}\left. {}\vphantom{\sum_{i} }\times p_{i_1+\cdots+i_r}(X) g_{i_1}(Y)\cdots g_{i_r}(Y) \right).
 \label{eq:Cauchy-kernel-p-to-g-expanded}
\end{align}
Let \(\lambda=(\lambda_1,\ldots,\lambda_\ell)\), and put
\[
 \lambda_B=\sum_{i\in B}\lambda_i
 \qquad(B\subseteq[\ell]).
\]
To extract the coefficient of
\(g_\lambda(Y)=g_{\lambda_1}(Y)\cdots g_{\lambda_\ell}(Y)\)
from the exponential in
\eqref{eq:Cauchy-kernel-p-to-g-expanded}, first regard the
\(\ell\) parts as labelled.  Choosing the factors that come from one
term of the exponent amounts to choosing a nonempty block
\(B\subseteq[\ell]\).  That block contributes
\begin{equation}\label{eq:dual-Lagrange-one-block-weight}
 (-1)^{|B|-1}
 \frac{(\lambda_B+|B|-1)!}{\lambda_B!}
 p_{\lambda_B}(X).
\end{equation}
The exponential formula then partitions the labelled set
\([\ell]\) into such blocks.  Finally, forgetting the labels of equal
parts divides the result by
\(\prod_{r\geq1}a_r(\lambda)!\).  We have proved
\begin{equation}\label{eq:dual-Lagrange-set-partitions}
 c_\lambda=
 \frac1{\prod_{r\geq1}a_r(\lambda)!}
 \sum_{\pi\in\Pi_\ell}(-1)^{\ell-|\pi|}
 \prod_{B\in\pi}
 \frac{(\lambda_B+|B|-1)!}{\lambda_B!}\,
 p_{\lambda_B}.
\end{equation}
Thus the signs in this formula come directly from the binomial
expansion of \((1+A(z))^{-s}\), whereas the set partitions come from
the exponential in the Cauchy kernel.

The first values are
\[
\begin{array}{c|l}
\lambda&c_\lambda\\ \hline
(1)&p_1 = m_1\\
(2)&p_2=m_2\\
(1,1)&(p_1^2-3p_2)/2= m_{11}-m_2\\
(3)&p_3=m_3\\
(2,1)&p_2p_1-4p_3=m_{21}-3m_3\\
(1,1,1)&p_1^3/6-3p_2p_1/2+10p_3/3=m_{111}-m_{21}+2m_3.
\end{array}
\]

\subsection{Top connection coefficients and first products}
\label{subsec:FH-top-products}
Since $g$ is a multiplicative basis, its coproduct can be computed from that of $g_n$.
We have
\begin{equation}
g_n(X+Y) = \frac1{n+1}\sum_{p+q=n}h_p((n+1)X) h_q((n+1)Y)
\end{equation}
and since, by the Lagrange-B\"urmann theorem,  $g^{[r]}:=g^r$ satisfies
\begin{equation}\label{eq:abel}
g^{[r]}_n(X)=\frac{r}{n+r}h_n((n+r)X)
\end{equation}
(a symmetric version of Abel's identity), we can write
\begin{equation}
h_k((n+1)X) = h_k((k + (n+1-k))X) =\frac{n+1}{n+1-k}g_k^{[n+1-k]}(X)
\end{equation}
with
\begin{equation}
g_k^{[r]} = \sum_{\alpha\vdash k}m_\alpha(r)g_\alpha(X),\quad
m_\alpha(r)=\frac{\ell(\alpha)!}{a_1!\cdots a_k!}
\binom r{\ell(\alpha)},
\end{equation}
where $m_\alpha(r)$ denotes the evaluation of the monomial symmetric function $m_\alpha(x_1,\ldots x_r)$ at $x_1=\ldots=x_r=1$.
The coefficient of $g_\alpha(X)g_\beta(Y)$ in $g_n(X+Y)$ is thus
\begin{equation}
a_{\alpha\beta}^n:= (n+1)
\prod_i\frac{1}{a_i!}\prod_j\frac1{b_j!}
\frac{(n-|\alpha|)!(n-|\beta|)!}{(n+1-|\alpha|-\ell(\alpha))!(n+1-|\beta|-\ell(\beta))!}
\end{equation}
The general case follows by multiplicativity
\begin{equation}
a_{\alpha\beta}^\gamma =\sum_{\substack{\mu^1\cup\cdots\cup\mu^r=\alpha\\
\nu^1\cup\cdots\cup\nu^r=\beta}}\prod_i a_{\mu^i\nu^i}^{\gamma_i}.
\end{equation}
For $\alpha,\beta\vdash n$ with
$\ell(\alpha)+\ell(\beta)=n+1$, substituting $n\rightarrow n-1$,
and taking into account the relations
$|\bar \alpha|=n-\ell(\alpha)$,
$|\bar \beta|=n-\ell(\beta)$, $a_1=\ell(\alpha)-\ell(\bar \alpha)$,
$b_1=\ell(\beta)-\ell(\bar \beta)$, we obtain the
Goulden--Jackson formula \cite{GouldenJackson}
\begin{equation}
a_{\bar\alpha,\bar\beta}^{\,n-1}
= \<c_{\bar \alpha}\otimes c_{\bar \beta},\Delta g_{n-1}\>
=n\frac{(\ell(\alpha)-1)!(\ell(\beta)-1)!}{a_1!\cdots a_p!b_1!\cdots b_q!}.
\end{equation}
This extends immediately to an arbitrary number of factors:
\begin{equation}
a_{\bar\alpha^1,\ldots,\bar\alpha^k}^{\,n-1}
=n^{k-1}\prod_{i=1}^k
\frac{(\ell(\alpha^i)-1)!}{|\Aut(\alpha^i)|}
\end{equation}
where for a partition $\alpha=1^{a_1}2^{a_2}\cdots n^{a_n}$,
$|\Aut(\alpha)|=a_1!a_2!\cdots a_n!$.
As an interesting particular case, the number of factorizations of a permutation of type
$\alpha\vdash n$  into a minimal number  $k=n-\ell(\alpha)$ of  transpositions is
\begin{equation}
(n-\ell(\alpha))!\prod_{i=1}^{\ell(\alpha)}\frac{\alpha_i^{\alpha_i-1}}{\alpha_i!}.
\end{equation}
This simple formula should be contrasted with the much more difficult
enumeration of transitive factorizations, where a global connectedness
condition couples the cycles.

For reference, the first products in the class basis are
\begin{align}
 c_1^2&=2c_{11}+3c_2,
 &c_1c_2&=c_{21}+4c_3,
 \label{eq:first-FH-class-products}\\
 c_1c_{11}&=3c_{111}+3c_{21}+2c_3,
 &c_{11}c_2&=c_{211}+4c_{31}+5c_4.
 \label{eq:first-FH-class-products-continued}
\end{align}
They follow either from the coproduct of the Lagrange basis or by
substituting the expressions of the \(c_\lambda\)'s in the power-sum
basis displayed above.  We now derive general positive formulas for
\(c_{1^i}c_j\), and more generally for \(e_kc_\mu\) and
\(h_kc_\mu\).

\subsection{Catalan products and Pieri rules}
\label{subsec:minimal-generators-Catalan}
\subsubsection{Involutions}
The involution classes \(c_{1^r}\), corresponding to products of
\(r\) disjoint transpositions, have a particularly simple expression
in symmetric functions.  Recall that the \emph{forgotten basis} is
\begin{equation}\label{eq:forgotten-basis-definition}
 f_\lambda=\omega(m_\lambda),
 \qquad
 \langle f_\lambda,e_\mu\rangle=\delta_{\lambda\mu},
\end{equation}
where \(\omega(p_r)=(-1)^{r-1}p_r\).

Let
\[
 C_r=\frac1{r+1}\binom{2r}{r},
 \qquad
 C_\lambda=\prod_{i=1}^{\ell(\lambda)}C_{\lambda_i}.
\]

\begin{proposition}[Catalan expansion of the involution classes]
\label{prop:matching-forgotten-Catalan}
In the graded Farahat--Higman algebra one has
\begin{equation}\label{eq:matching-forgotten-Catalan}
 c_{1^r}=\sum_{\lambda\vdash r}C_\lambda f_\lambda.
\end{equation}
\end{proposition}

\begin{proof}
It is proved in \cite{Macdonald, NovelliThibon2} that $e_n\leftrightarrow g_n$ is an involution.
Thus, the coefficient of $g_{1^r}$ in $e_r$ is equal to the coefficient of
$e_{1^r}$ in $g_r$, which, according to   \cite[Sec. 7]{NovelliThibon}, is
\begin{equation}\label{eq:elementary-extreme-Lagrange-Catalan}
 [g_{1^r}]e_r=C_r.
\end{equation}
The first cases are
\begin{equation}\label{eq:elementary-first-Lagrange-expansions}
 e_1=g_1,
 \qquad
 e_2=2g_{11}-g_2,
 \qquad
 e_3=5g_{111}-5g_{21}+g_3.
\end{equation}

Now let \(\lambda\vdash r\).  Since both the elementary and Lagrange
bases are multiplicative,
\[
 e_\lambda=\prod_i e_{\lambda_i}.
\]
The only way to obtain \(g_{1^r}\) in this product is to select
\(g_{1^{\lambda_i}}\) in every factor.  Hence
\begin{equation}\label{eq:elementary-Lagrange-Catalan-product}
 [g_{1^r}]e_\lambda
 =\prod_i[g_{1^{\lambda_i}}]e_{\lambda_i}
 =\prod_i C_{\lambda_i}=C_\lambda.
\end{equation}
If
\(c_{1^r}=\sum_{\lambda\vdash r}b_\lambda f_\lambda\), the two
dualities give
\[
 b_\lambda
 =\langle c_{1^r},e_\lambda\rangle
 =[g_{1^r}]e_\lambda
 =C_\lambda,
\]
which proves \eqref{eq:matching-forgotten-Catalan}.
\end{proof}

There is also a more compact  form of the result.  Let
\(\mathcal C\) be the virtual \emph{Catalan alphabet} defined by
\begin{equation}\label{eq:Catalan-alphabet}
 e_r(\mathcal C)=C_r.
\end{equation}
Since the forgotten and elementary bases are dual, the Cauchy identity
gives
\begin{equation}\label{eq:matching-Cauchy-Catalan}
 \sum_{r\geq0}c_{1^r}(X)
 =\sigma_1(X\mathcal C).
\end{equation}
The alphabet \(\mathcal C\) is itself characterized by the Lagrange
equation
\begin{equation}\label{eq:Catalan-alphabet-Lagrange}
 E_\mathcal C(z):=\sum_{r\geq0}e_r(\mathcal C)z^r
 =1+zE_\mathcal C(z)^2.
\end{equation}
Since $h_n({\mathcal C})=-C_{n-1}$, we get as well the monomial expansion
of $c_{1^r}$.

\medskip
For example,
\begin{align*}
 c_1&=f_=m_1,\\
 c_{11}&=f_{11}+2f_2=m_{11}-m_2,\\
 c_{111}&=f_{111}+2f_{21}+5f_3= m_{111}-m_{21}+2m_3,\\
 c_{1111}&=f_{1111}+2f_{211}+4f_{22}+5f_{31}+14f_4
=m_{1111}-m_{211}+m_{22}+2m_{31}-5m_4.
\end{align*}
Thus the sums of the coefficients begin with
\[
 1,\ 3,\ 8,\ 26,\ 78,\ 271,\ldots.
\]
More generally, if \(a_r=\sum_{\lambda\vdash r}C_\lambda\), then
\begin{equation}\label{eq:A306485-generating-series}
 \sum_{r\geq0}a_rz^r
 =\prod_{k\geq1}\left(\sum_{j\geq0}C_k^jz^{kj}\right)
 =\prod_{k\geq1}\frac1{1-C_kz^k}.
\end{equation}
This is sequence \texttt{A306485} in the OEIS.

\subsubsection{Products of cycles and involutions}
The same alphabet gives a closed formula for all the products which
occur in the change of generators of
\cite{BianchiChristgauPedersen}.  Recall that \(c_j=p_j\), and use the
convention \(c_{1^0}=1\).

\begin{proposition}\label{prop:Catalan-hook-products}
For \(i\geq0\) and \(j\geq1\),
\begin{equation}\label{eq:Catalan-hook-product}
 c_{1^i}c_j
 =\delta_{j,1}(i+1)c_{1^{i+1}}
 +\sum_{r=\max(2,j)}^{\min(i+j,2j+1)}
   \frac{r+1}{j+1}\binom{j+1}{r-j}
   c_{(r,1^{i+j-r})}.
\end{equation}
In particular, only reduced cycle types with at most one part greater
than \(1\) occur.  For fixed \(j\), the exceptional part is confined
to the interval \(j\leq r\leq2j+1\).
\end{proposition}

\begin{proof}
For alphabets \(A,X\), Cauchy duality
for the bases \((g_\lambda)\) and \((c_\lambda)\) reads
\begin{equation}\label{eq:Lagrange-class-Cauchy}
 \sigma_1(AX)=\sum_\lambda g_\lambda(A)c_\lambda(X).
\end{equation}
Here, as usual in plethystic notation, \(1-q\) denotes the virtual
alphabet consisting of the difference of the one-letter alphabets
\(1\) and \(q\).  Consider the first-order difference
\begin{equation}\label{eq:Catalan-hook-kernel}
 \mathscr K(u,v;X):=
 \left.
 \frac{\sigma_u(\mathcal CX)\sigma_v((1-q)X)
       -\sigma_u(\mathcal CX)}{1-q}
 \right|_{q=1}.
\end{equation}
Since
\[
 \left.\frac{\sigma_v((1-q)X)-1}{1-q}\right|_{q=1}
 =\sum_{j\geq1}p_j(X)v^j
 =\sum_{j\geq1}c_j(X)v^j,
\]
whereas \eqref{eq:matching-Cauchy-Catalan}, with the degree recorded by
\(u\), gives
\[
 \sigma_u(\mathcal CX)=\sum_{i\geq0}c_{1^i}(X)u^i,
\]
we have
\begin{equation}\label{eq:Catalan-hook-kernel-left}
 \mathscr K(u,v;X)
 =\sum_{i\geq0}\sum_{j\geq1}
   c_{1^i}(X)c_j(X)u^iv^j.
\end{equation}

We now expand the same kernel by \eqref{eq:Lagrange-class-Cauchy}.
The explicit formula
\[
 g_r(A)=\frac1{r+1}h_r((r+1)A)
\]
reduces the calculation to complete functions.  First,
\[
 \sum_{s\geq0}h_s((r+1)v(1-q))z^s
 =\left(\frac{1-qvz}{1-vz}\right)^{r+1}.
\]
Consequently, for \(s\geq1\),
\begin{equation}\label{eq:virtual-letter-first-order}
 \left.
 \frac{h_s((r+1)v(1-q))}{1-q}
 \right|_{q=1}
 =(r+1)v^s.
\end{equation}
Adding the alphabets \(u\mathcal C\) and \(v(1-q)\), and using
\eqref{eq:virtual-letter-first-order}, gives
\begin{equation}\label{eq:single-g-first-order}
 \left.
 \frac{g_r(u\mathcal C+v(1-q))-g_r(u\mathcal C)}{1-q}
 \right|_{q=1}
 =\sum_{j=1}^r
   u^{r-j}v^j h_{r-j}((r+1)\mathcal C).
\end{equation}

It remains to evaluate the last complete function.  Put
\[
 H_{\mathcal C}(z)=\sum_{k\geq0}h_k(\mathcal C)z^k.
\]
From \eqref{eq:Catalan-alphabet-Lagrange},
\[
 H_{\mathcal C}(z)=\frac1{E_{\mathcal C}(-z)},
 \qquad
 H_{\mathcal C}(z)^2-H_{\mathcal C}(z)-z=0,
\]
or equivalently \(H_{\mathcal C}=1+z/H_{\mathcal C}\).  Lagrange
inversion therefore yields, for \(0\leq k<N\),
\begin{equation}\label{eq:Catalan-complete-power}
 [z^k]H_{\mathcal C}(z)^N
 =\frac{N}{N-k}\binom{N-k}{k}.
\end{equation}
Taking \(N=r+1\) and \(k=r-j\) in
\eqref{eq:Catalan-complete-power}, we obtain
\begin{equation}\label{eq:Catalan-ballot-coefficient}
 h_{r-j}((r+1)\mathcal C)
 =\frac{r+1}{j+1}\binom{j+1}{r-j}.
\end{equation}
Formula
\eqref{eq:Catalan-complete-power}, now with \(N=r+1\) and \(k=r\),
shows that
\begin{equation}\label{eq:g-on-Catalan-alphabet}
 g_r(u\mathcal C)=
 \begin{cases}
  1,&r=0,\\
  u,&r=1,\\
  0,&r\geq2.
 \end{cases}
\end{equation}
Since \(g_\lambda=\prod_a g_{\lambda_a}\), the first-order difference
of \(g_\lambda(u\mathcal C+v(1-q))\) can be nonzero only
if all parts of \(\lambda\), except possibly the one on which the
difference acts, are equal to \(1\).  Hence \(\lambda=(r,1^m)\).
If \(r>1\), equations \eqref{eq:single-g-first-order} and
\eqref{eq:Catalan-ballot-coefficient} give
\[
 \left.
 \frac{g_{(r,1^m)}(u\mathcal C+v(1-q))
       -g_{(r,1^m)}(u\mathcal C)}{1-q}
 \right|_{q=1}
 =u^m\sum_{j=1}^r
   \frac{r+1}{j+1}\binom{j+1}{r-j}u^{r-j}v^j.
\]
If \(\lambda=1^m\), any of its \(m\) identical factors may carry the
first-order difference, and the result is \(m u^{m-1}v\).
Substitution into \eqref{eq:Lagrange-class-Cauchy} and comparison with
\eqref{eq:Catalan-hook-kernel-left} proves
\eqref{eq:Catalan-hook-product}.  The upper bound \(r\leq2j+1\)
follows at once from the vanishing of
\(\binom{j+1}{r-j}\).
\end{proof}

\begin{remark}[The Harer--Zagier product] \label{rem:Harer-Zagier-full-product}
Formula \eqref{eq:Catalan-hook-product} is reminiscent of
the Harer--Zagier problem \cite{HarerZagier}, which amounts to the
calculation of the scalar specialization of the complete product $p_{2n}\times p_{2^n}$, of which
the restricted product $c_{2n-1}c_{1^n}$ gives only the terms of
maximal defect. The full product is explicitly known in the monomial basis \cite{Lass}.
We give here a short algebraic argument recovering this formula.

Since the complete and monomial bases are
dual, the coefficient of \(m_\mu\) is
\begin{align}
 [m_\mu](p_{2n}\times p_{2^n})
 &=\langle p_{2n}\times p_{2^n},h_\mu\rangle \notag\\
 &=\langle p_{2n},p_{2^n}\times h_\mu\rangle \notag\\
 &=\langle\Gamma(p_{2n}),p_{2^n}\otimes h_\mu\rangle .
 \label{eq:Harer-Zagier-coproduct-pairing}
\end{align}
The second equality uses the self-adjointness of the class
multiplication operators, and the third is the defining duality for
\(\Gamma\).  Using the Schur expansion of $p_{2n}$, the full-cycle coproduct can be evaluated as
\cite{Vassilieva}
\begin{equation}\label{eq:full-cycle-monomial-coproduct}
 \Gamma(p_{2n})
 =\frac1{(2n-1)!}
 \sum_{\alpha,\beta\vdash2n}
 \frac{(2n-\ell(\alpha))!(2n-\ell(\beta))!}
 {(2n+1-\ell(\alpha)-\ell(\beta))!}
 m_\alpha\otimes m_\beta,
\end{equation}
where a summand is understood to be zero when the factorial in the
denominator has a negative argument.  Now
\begin{equation}\label{eq:matching-power-sum-complete}
 p_{2^n}=p_2^n=(2h_2-h_1^2)^n
 =\sum_{k=0}^n(-1)^k\binom nk2^{n-k}
 h_2^{n-k}h_1^{2k}.
\end{equation}
Writing \(l=\ell(\mu)\), and using
\(\langle m_\lambda,h_\rho\rangle=\delta_{\lambda\rho}\), equations
\eqref{eq:Harer-Zagier-coproduct-pairing}--%
\eqref{eq:matching-power-sum-complete} give
\begin{align}
 [m_\mu](p_{2n}\times p_{2^n})
 &=
 \frac1{(2n-1)!}
 \sum_{k=0}^n(-1)^k\binom nk2^{n-k}
 \frac{(n-k)!(2n-l)!}{(n+1-k-l)!}
 \notag\\
 &=
 \frac{n!(2n-l)!}
 {(2n-1)!(n+1-l)!}
 \sum_{k=0}^{n+1-l}
 (-1)^k2^{n-k}\binom{n+1-l}{k}
 \notag\\
 &=
 \frac{2^{l-1}n!(2n-l)!}
 {(2n-1)!(n+1-l)!}
 \notag\\
 &=
 \frac{2n}{(2n-1)!!}
 \frac{(2n-l)!}
 {2^{n+1-l}(n+1-l)!}.
 \label{eq:Lass-Harer-Zagier-monomial-coefficient}
\end{align}
This coefficient is zero for \(l>n+1\).  Equivalently,
\begin{equation}\label{eq:Lass-Harer-Zagier-symmetric-function}
 p_{2n}\times p_{2^n}
 =
 \frac{2n}{(2n-1)!!}
 \sum_{\substack{\mu\vdash2n\\\ell(\mu)\leq n+1}}
 \frac{(2n-\ell(\mu))!}
 {2^{n+1-\ell(\mu)}(n+1-\ell(\mu))!}\,m_\mu.
\end{equation}
\end{remark}

\subsubsection{Elementary functions}
There is a second Cauchy-kernel calculation which gives a closed
positive rule for multiplication by every elementary function.  It
will also provide a direct geometric application of the preceding
formulas.  We use again the notation
\begin{equation}\label{eq:Abel-multiplicity-coefficient}
 {m}_\alpha(r)
 :=
 \frac{\ell(\alpha)!}{\prod_{s\geq1}m_s(\alpha)!}
 \binom r{\ell(\alpha)},
 \qquad
 g_d^{(r)}
 =\sum_{\alpha\vdash d}{m}_\alpha(r)g_\alpha,
\end{equation}
and put \({m}_\varnothing(r)=1\).

\begin{proposition}\label{prop:elementary-class-Pieri}
Let
\[
 e_kc_\mu
 =\sum_{\lambda\vdash|\mu|+k}
 E_{\mu,k}^{\lambda}c_\lambda.
\]
Choose an ordering of the parts of
\(\lambda=(\lambda_1,\ldots,\lambda_\ell)\).  Then
\begin{equation}\label{eq:elementary-class-Pieri}
 E_{\mu,k}^{\lambda}
 =
 \sum_{\substack{
  a_1+\cdots+a_\ell=k,\ 0\leq a_t\leq\lambda_t\\
  \alpha^{(1)}\sqcup\cdots\sqcup\alpha^{(\ell)}=\mu\\
  |\alpha^{(t)}|=\lambda_t-a_t}}
 \prod_{t=1}^{\ell}
 \left\{
  \frac1{a_t+1}\binom{\lambda_t+1}{a_t}
  { m}_{\alpha^{(t)}}(a_t+1)
 \right\}.
\end{equation}
Here \(\sqcup\) denotes multiset union, and empty
\(\alpha^{(t)}\)'s are allowed.  In particular,
\(E_{\mu,k}^{\lambda}\) is a nonnegative integer.  In terms of the
top connection coefficients,
\begin{equation}\label{eq:elementary-sum-connection-coefficients}
 E_{\mu,k}^{\lambda}
 =\sum_{\nu\vdash k}a_{\nu\mu}^{\lambda}.
\end{equation}
\end{proposition}

\begin{proof}
The degree-refined Cauchy identity is
\[
 \sum_\mu v^{|\mu|}c_\mu(X)g_\mu(Y)
 =\sigma_1(vXY).
\]
Since
\[
 \sum_{k\geq0}(-u)^ke_k(X)=\sigma_1(-uX),
\]
multiplication of the two kernels gives
\begin{align}
 &\left(\sum_{k\geq0}(-u)^ke_k(X)\right)
  \left(\sum_\mu v^{|\mu|}c_\mu(X)g_\mu(Y)\right)
 \notag\\
 &\hspace{25mm}
 =\sigma_1\bigl(X(vY-u)\bigr)
 =\sum_\lambda c_\lambda(X)g_\lambda(vY-u).
 \label{eq:elementary-shifted-Cauchy}
\end{align}

For one part, the Lagrange formula gives
\begin{align*}
 g_n(vY-u)
 &=\frac1{n+1}h_n((n+1)(vY-u))\\
 &=\frac1{n+1}\sum_{a=0}^n
    v^{n-a}h_{n-a}((n+1)Y)h_a(-(n+1)u).
\end{align*}
The negative one-letter alphabet satisfies
\[
 h_a(-(n+1)u)=(-u)^a\binom{n+1}{a}.
\]
Moreover, the Abel identity
\[
 g_d^{[r]}=\frac r{d+r}h_d((d+r)Y)
\]
with \(d=n-a\) and \(r=a+1\) yields
\[
 h_{n-a}((n+1)Y)
 =\frac{n+1}{a+1}g_{n-a}^{[a+1]}(Y).
\]
Consequently,
\begin{equation}\label{eq:single-g-negative-shift}
 g_n(vY-u)
 =\sum_{a=0}^n(-u)^av^{n-a}
   \frac1{a+1}\binom{n+1}{a}
   g_{n-a}^{[a+1]}(Y).
\end{equation}
Substitution of \eqref{eq:Abel-multiplicity-coefficient} gives the
fully expanded form
\begin{equation}\label{eq:single-g-negative-shift-expanded}
 g_n(vY-u)
 =\sum_{a=0}^n\ \sum_{\alpha\vdash n-a}
 (-u)^av^{|\alpha|}
 \frac1{a+1}\binom{n+1}{a}
 { m}_\alpha(a+1)g_\alpha(Y).
\end{equation}

Finally,
\(g_\lambda(vY-u)=\prod_{t=1}^{\ell}g_{\lambda_t}(vY-u)\).
To obtain the coefficient of
\((-u)^kv^{|\mu|}g_\mu(Y)\), choose an integer \(a_t\) and a
partition \(\alpha^{(t)}\) in the \(t\)-th factor of
\eqref{eq:single-g-negative-shift-expanded}.  The conditions on these
choices are precisely those displayed in
\eqref{eq:elementary-class-Pieri}, and their weights multiply.  Taking
the same coefficient on the left-hand side of
\eqref{eq:elementary-shifted-Cauchy} proves that formula.
Nonnegativity follows directly from it, while integrality follows
either from the left-hand side or from the class-algebra
interpretation.  Finally, \(e_k=\sum_{\nu\vdash k}c_\nu\), which gives
\eqref{eq:elementary-sum-connection-coefficients}.
\end{proof}

The specialization \(\mu=\varnothing\) is a useful check.  All
\(\alpha^{(t)}\)'s must be empty, so \(a_t=\lambda_t\), and every
factor in braces in \eqref{eq:elementary-class-Pieri} is \(1\).  We
recover
\[
 e_k=\sum_{\lambda\vdash k}c_\lambda.
\]
For \(j>1\), the case \(k=1,\mu=(j)\) gives the particularly simple
rule
\begin{equation}\label{eq:first-elementary-Pieri}
 e_1c_j=c_{(j,1)}+(j+2)c_{j+1},
\end{equation}
whereas the repeated parts in the exceptional case \(j=1\) give
\(e_1c_1=2c_{11}+3c_2\).  One further example is
\begin{equation}\label{eq:second-elementary-Pieri-example}
 e_2c_1=3c_{111}+4c_{21}+6c_3.
\end{equation}

\subsubsection{Complete functions}
The same method gives the products with complete functions.
\begin{proposition}\label{prop:complete-class-Pieri}
Write
\[
 h_kc_\mu
 =\sum_{\lambda\vdash|\mu|+k}
 S_{\mu,k}^{\lambda}c_\lambda.
\]
After choosing an ordering of the parts
\(\lambda=(\lambda_1,\ldots,\lambda_\ell)\), one has
\begin{equation}\label{eq:complete-class-Pieri}
 S_{\mu,k}^{\lambda}
 =
 \sum_{\substack{
  a_1+\cdots+a_\ell=k,\ 0\leq a_t\leq\lambda_t\\
  \alpha^{(1)}\sqcup\cdots\sqcup\alpha^{(\ell)}=\mu\\
  |\alpha^{(t)}|=\lambda_t-a_t}}
 \prod_{t=1}^{\ell}
 \left\{
  \frac1{a_t+1}\binom{\lambda_t+a_t}{a_t}
  { m}_{\alpha^{(t)}}(a_t+1)
 \right\}.
\end{equation}
In particular, all \(S_{\mu,k}^{\lambda}\) are nonnegative integers.
\end{proposition}

\begin{proof}
Multiplying the degree-refined Cauchy kernel by the generating series
of the complete functions gives
\begin{align}
 &\left(\sum_{k\geq0}u^kh_k(X)\right)
  \left(\sum_\mu v^{|\mu|}c_\mu(X)g_\mu(Y)\right)
 \notag\\
 &\hspace{25mm}
 =\sigma_1\bigl(X(vY+u)\bigr)
 =\sum_\lambda c_\lambda(X)g_\lambda(vY+u).
 \label{eq:complete-shifted-Cauchy}
\end{align}
For one part,
\begin{align*}
 g_n(vY+u)
 &=\frac1{n+1}
   \sum_{a=0}^n
   v^{n-a}h_{n-a}((n+1)Y)h_a((n+1)u).
\end{align*}
Here the positive one-letter specialization is
\[
 h_a((n+1)u)=\binom{n+a}{a}u^a.
\]
Using the same Abel identity as in the proof of
Proposition~\ref{prop:elementary-class-Pieri}, we obtain
\begin{equation}\label{eq:single-g-positive-shift}
 g_n(vY+u)
 =
 \sum_{a=0}^n
 u^av^{n-a}
 \frac1{a+1}\binom{n+a}{a}
 g_{n-a}^{[a+1]}(Y).
\end{equation}
Expanding \(g_{n-a}^{[a+1]}\) by
\eqref{eq:Abel-multiplicity-coefficient}, multiplying
\eqref{eq:single-g-positive-shift} over the indexed parts of
\(\lambda\), and extracting
\(u^kv^{|\mu|}g_\mu(Y)\) gives
\eqref{eq:complete-class-Pieri}.  Its summands are nonnegative, and
integrality follows from the left-hand side of
\eqref{eq:complete-shifted-Cauchy}.
\end{proof}

For \(\mu=\varnothing\), all \(\alpha^{(t)}\)'s are empty and
\(a_t=\lambda_t\).  The \(t\)-th factor in
\eqref{eq:complete-class-Pieri} is then
\[
 \frac1{\lambda_t+1}\binom{2\lambda_t}{\lambda_t}
 =C_{\lambda_t}.
\]
We therefore obtain a second appearance of exactly the same Catalan
weights as in Proposition~\ref{prop:matching-forgotten-Catalan}:
\begin{equation}\label{eq:complete-Catalan-class-expansion}
 h_k=\sum_{\lambda\vdash k}C_\lambda c_\lambda,
 \qquad C_\lambda=\prod_iC_{\lambda_i}.
\end{equation}
Thus
\begin{align*}
 h_1&=c_1,\\
 h_2&=c_{11}+2c_2,\\
 h_3&=c_{111}+2c_{21}+5c_3,\\
 h_4&=c_{1111}+2c_{211}+4c_{22}+5c_{31}+14c_4.
\end{align*}
For example, Propositions~\ref{prop:elementary-class-Pieri} and
\ref{prop:complete-class-Pieri} give
\begin{equation}\label{eq:complete-Pieri-example}
 h_2c_1=3c_{111}+5c_{21}+10c_3.
\end{equation}

\subsection{Multiplication by a one-part class}

We finish this section with a consequence of Macdonald's coproduct
formula which will be used repeatedly below.  If \(\gamma\subseteq
\alpha\), the inclusion is understood in the multiset sense, and
\[
 \operatorname{Aut}(\gamma)
 :=\prod_{r\geq1}m_r(\gamma)!.
\]

\begin{proposition}
\label{prop:one-part-class-product}
For \(k\geq1\) and every partition \(\alpha\), put
\[
 \beta(\alpha,\gamma;k)
 :=(\alpha\setminus\gamma)\sqcup(k+|\gamma|).
\]
Then
\begin{align}
 c_kc_\alpha
 ={}&\sum_{\substack{\gamma\subseteq\alpha\\
                      \ell(\gamma)\leq k+1}}
 m_{k+|\gamma|}\bigl(\beta(\alpha,\gamma;k)\bigr)
 \frac{(k+|\gamma|+1)k!}
 {(k+1-\ell(\gamma))!\operatorname{Aut}(\gamma)}
 c_{\beta(\alpha,\gamma;k)}.
 \label{eq:one-part-class-product}
\end{align}
Equivalently,
\begin{align}
 \langle c_kc_\alpha,g_\beta\rangle
 ={}&\sum_{\substack{\gamma\subseteq\alpha\\
 \beta=(\alpha\setminus\gamma)\sqcup(k+|\gamma|)\\
 \ell(\gamma)\leq k+1}}
 m_{k+|\gamma|}(\beta)
 \frac{(k+|\gamma|+1)k!}
 {(k+1-\ell(\gamma))!\operatorname{Aut}(\gamma)}.
 \label{eq:one-part-class-pairing}
\end{align}
\end{proposition}

\begin{proof}
Write \(\beta=(\beta_1,\ldots,\beta_s)\).  Since
\(g_\beta=\prod_{j=1}^sg_{\beta_j}\),
\[
 \langle c_kc_\alpha,g_\beta\rangle
 =\langle c_k\otimes c_\alpha,\Delta g_\beta\rangle,
 \qquad
 \Delta g_\beta=\prod_{j=1}^s\Delta g_{\beta_j}.
\]
To obtain \(g_k\) in the first tensor factor, exactly one factor,
say \(\Delta g_{\beta_j}\), must contribute \(g_k\); all the other
factors contribute \(1\).  If \(\gamma\) is the part of \(\alpha\)
contributed by the distinguished factor, the corresponding coefficient
is
\[
 a_{(k),\gamma}^{\beta_j},
 \qquad
 \alpha=(\beta\setminus\beta_j)\sqcup\gamma,
 \qquad
 \beta_j=k+|\gamma|.
\]
The one-output formula of Subsection~\ref{subsec:FH-top-products}, with
\(m=k+|\gamma|\), gives
\[
 a_{(k),\gamma}^{k+|\gamma|}
 =(k+|\gamma|+1)
   \frac{k!}
   {(k+1-\ell(\gamma))!\operatorname{Aut}(\gamma)}.
\]
For fixed \(\gamma\), there are
\(m_{k+|\gamma|}(\beta)\) possible distinguished factors of
\(g_\beta\).  Summing over them proves
\eqref{eq:one-part-class-pairing}, and hence
\eqref{eq:one-part-class-product} by duality.
\end{proof}

For example, the subpartitions \(\gamma\subseteq(1,1)\) give
\[
 c_1c_{11}=3c_{111}+3c_{21}+2c_3,
 \qquad
 c_2c_{11}=c_{211}+4c_{31}+5c_4,
\]
in agreement with \eqref{eq:first-FH-class-products-continued}.

\section{Hilbert schemes of points and symmetric functions}
\label{sec:Hilb}
This section provides some geometric background, more detailed
expositions can be found in \cite{HaimanHilbert,Nakajima}.
Throughout this section, $S$ is the affine scheme \(S=\A^2=\Spec\C[x,y]\).  

\subsection{The Hilbert scheme \texorpdfstring{\(\Hilb^n(S)\)}{Hilb n(S)}}
A point of \(\Hilb^n(S)\) is an ideal
\[
 I\subset\C[x,y]\qquad\text{such that}\qquad
 \dim_\C\C[x,y]/I=n.
\]
The quotient is the algebra of functions on a zero-dimensional
subscheme \(Z\subset S\) of length \(n\).  Length is dimension of the
coordinate algebra, not the number of distinct geometric points.

\begin{example}
For distinct points \(P_1,\ldots,P_n\), the ideal
\(I=\bigcap_i\mathfrak m_{P_i}\) has quotient \(\C^n\).  These are the
points in the open dense locus where the Hilbert scheme is simply an
unordered configuration space.
\end{example}

\begin{example}
The ideal \((x^2,y)\) has quotient with basis \(1,x\).  It is a
length-two point supported at the origin, with a chosen tangent
direction.  Such non-reduced objects fill in the diagonals which are
singular in the symmetric product.
\end{example}

The Hilbert--Chow morphism
\[
 \rho:\Hilb^n(S)\longrightarrow S^{(n)}=S^n/\Sn_n
\]
forgets the infinitesimal structure and records the support with
multiplicities.  The variety \(\Hilb^n(S)\) is smooth of complex
dimension \(2n\), and \(\rho\) resolves the singularities of the
symmetric product \cite{Fogarty}.

\subsection{The universal family and the tautological bundle}

There is a universal closed subscheme
\[
 \mathcal Z_n\subset \Hilb^n(S)\times S.
\]
Its fiber over \(I\in\Hilb^n(S)\) is precisely the subscheme defined by
\(I\).  Concretely, the ideal specifies more than its common zero set:
the quotient algebra
\[
 A_I=\C[x,y]/I
\]
records both the support and its infinitesimal multiplicities.  The
notation \(Z_I=\Spec A_I\subset S\) means that regular functions on
\(Z_I\) are polynomial functions modulo the equations in \(I\).  For
example, \((x^2,y)\) and \((x,y)\) have the same set of complex zeros,
namely the origin, but the corresponding quotient algebras have
dimensions two and one.  They therefore define different subschemes.
Let
\[
 p:\mathcal Z_n\to\Hilb^n(S)
\]
be the first projection.  The tautological bundle is
\[
 \mathcal O^{[n]}=p_*\mathcal O_{\mathcal Z_n}.
\]
Its fiber at \(I\) is
\[
 (\mathcal O^{[n]})_I=\C[x,y]/I.
\]
Since this vector space has dimension \(n\) for every \(I\),
\(\mathcal O^{[n]}\) is a rank-\(n\) vector bundle.  Its Chern classes
\(c_k(\mathcal O^{[n]})\in H^{2k}(\Hilb^n(S))\) are the geometric
classes studied below.

\subsection{Affine charts from monomial bases}
\label{subsec:Hilbert-affine-charts}
We now describe explicit coordinates on the Hilbert scheme.  
Let
\(\lambda\vdash n\), and denote by
\[
 B_\lambda=\{x^iy^j:(i,j)\in\lambda\}
\]
the \(n\) monomials in its Young diagram.  Thus \(1\in B_\lambda\),
and every divisor of a monomial in \(B_\lambda\) again belongs to
\(B_\lambda\).  Define
\begin{equation}\label{eq:monomial-basis-chart}
 U_\lambda
 =\left\{I\in\Hilb^n(S):
   \{\overline b:b\in B_\lambda\}
   \text{ is a basis of }\C[x,y]/I\right\}.
\end{equation}
The condition that these \(n\) residue classes be linearly independent
is the nonvanishing of a determinant, so \(U_\lambda\) is open.
These sets cover the Hilbert scheme.  Indeed, after choosing any
monomial order, the monomials outside the initial ideal
\(\operatorname{in}(I)\) form such a divisor-closed basis; in two
variables their exponent set is a Young diagram.

The \emph{border} of
\(B_\lambda\) is
\[
 \partial B_\lambda
 =(xB_\lambda\cup yB_\lambda)\setminus B_\lambda.
\]
For each \(m\in\partial B_\lambda\), division modulo \(I\) gives a
unique relation
\begin{equation}\label{eq:border-relation}
 m=\sum_{b\in B_\lambda}a_{m,b}b
 \qquad \bmod I.
\end{equation}
Thus \(U_\lambda\) is described by finitely many coefficients
\(a_{m,b}\).  They are not arbitrary: reducing \(xyb\) first by
multiplication by \(x\) and then by \(y\), or in the opposite order,
must give the same answer.  These are polynomial equations in the
\(a_{m,b}\).  Consequently \(U_\lambda\) is an affine variety.

It is useful to package these equations into two matrices.  Order the
basis \(B_\lambda=(b_1,\ldots,b_n)\), with \(b_1=1\), and let
\(X_\lambda(a)\) and \(Y_\lambda(a)\) be the matrices of multiplication
by \(x\) and \(y\) in this basis.  If \(xb_j\) belongs to
\(B_\lambda\), the \(j\)-th column of \(X_\lambda(a)\) is the
corresponding basis vector; if it belongs to the border, that column is
given by \eqref{eq:border-relation}.  The matrix \(Y_\lambda(a)\) is
defined similarly.  The compatibility equations above are exactly
\begin{equation}\label{eq:border-commuting-matrices}
 [X_\lambda(a),Y_\lambda(a)]=0.
\end{equation}
Conversely, coefficients satisfying \eqref{eq:border-commuting-matrices}
define the ideal generated by the border relations
\[
 m-\sum_{b\in B_\lambda}a_{m,b}b,
 \qquad m\in\partial B_\lambda,
\]
and the quotient has basis \(B_\lambda\).  We have therefore obtained
the concrete affine presentation
\begin{equation}\label{eq:affine-chart-border-presentation}
 U_\lambda\simeq
 \left\{(a_{m,b})\in
 \A^{\,n|\partial B_\lambda|}:
 [X_\lambda(a),Y_\lambda(a)]=0\right\}.
\end{equation}
The equations in the displayed affine space are generally redundant;
Fogarty's theorem says that their solution variety is nevertheless
smooth of dimension \(2n\).

\begin{example}\label{ex:Hilb2-affine-chart}
For \(n=2\) and \(B_{(2)}=(1,x)\), write
\[
 x^2=a+bx,\qquad y=c+dx.
\]
Then
\[
 X=\begin{pmatrix}0&a\\1&b\end{pmatrix},
 \qquad
 Y=c\,\operatorname{Id}+dX
   =\begin{pmatrix}c&ad\\d&c+bd\end{pmatrix}.
\]
The two matrices commute identically, so
\[
 U_{(2)}\simeq\A^4_{a,b,c,d},\qquad
 I=(x^2-bx-a,\ y-c-dx).
\]
For example, \(a=b=c=d=0\) gives the double point
\((x^2,y)\).  The second chart, with basis \((1,y)\), is obtained by
interchanging \(x\) and \(y\).  Together the two charts cover
\(\Hilb^2(\A^2)\).
\end{example}

\subsection{The commuting-matrix quotient}
\label{subsec:commuting-matrix-Hilbert}

The preceding local matrices have a basis-free global formulation.
Fix an \(n\)-dimensional vector space \(V\), and set
\begin{equation}\label{eq:cyclic-commuting-triples}
 \mathcal M_n^{\mathrm{cyc}}
 =\left\{(X,Y,v)\in\End(V)^2\times V:
 [X,Y]=0,\quad \C[X,Y]v=V\right\}.
\end{equation}
The last condition says that \(v\) is a cyclic vector.  The group
\(GL(V)\) acts freely by
\[
 g\cdot(X,Y,v)=(gXg^{-1},gYg^{-1},gv).
\]
There is a direct correspondence
\begin{equation}\label{eq:commuting-matrix-Hilbert-quotient}
 \Hilb^n(\A^2)\simeq\mathcal M_n^{\mathrm{cyc}}/GL(V).
\end{equation}
Indeed, an ideal \(I\) gives
\[
 V_I=\C[x,y]/I,\qquad
 X(\overline f)=\overline{xf},\quad
 Y(\overline f)=\overline{yf},\quad v=\overline1.
\]
The operators commute and \(v\) is cyclic.  Conversely, a cyclic
commuting triple gives the surjective map
\begin{equation}\label{eq:cyclic-triple-evaluation-map}
 \C[x,y]\longrightarrow V,\qquad
 f\longmapsto f(X,Y)v.
\end{equation}
Its kernel is an ideal of colength \(n\).  Changing the basis of \(V\)
does not change this kernel, and the two constructions are inverse.

The chart \(U_\lambda\) is obtained by imposing the gauge condition
that the vectors
\[
 \{b(X,Y)v:b\in B_\lambda\}
\]
are the chosen basis of \(V\).  Thus the border matrices are not an
additional geometric model: they are explicit local sections of the
quotient \eqref{eq:commuting-matrix-Hilbert-quotient}.  They also
trivialize the tautological bundle, whose local frame is
\((\overline b)_{b\in B_\lambda}\).  Globally, if
\(\mathcal M_n^{\mathrm{cyc}}\to\Hilb^n(\A^2)\) denotes the resulting
principal \(GL(V)\)-bundle, then
\begin{equation}\label{eq:tautological-associated-bundle}
 \mathcal O^{[n]}
 \simeq\mathcal M_n^{\mathrm{cyc}}\times_{GL(V)}V.
\end{equation}

Only at this point do we need mention the usual terminology.  The
quotient \eqref{eq:commuting-matrix-Hilbert-quotient} is the rank-one
case of the ADHM--Nakajima construction.  Its symmetric moment-map
presentation adds a one-dimensional framing space \(W\), a map
\(i:W\to V\), a map \(j:V\to W\), and replaces \([X,Y]=0\) by
\([X,Y]+ij=0\).  In rank one, stability forces \(j=0\), and one
recovers the cyclic commuting triples above.  We shall use the enlarged
presentation  in Section~\ref{sec:tangent} in order to compute the characteristic
classes of the tangent bundle.

\subsection{Partitions from the torus action}

The torus \((\C^\times)^2\) acts on \(S\) by scaling the coordinates and
hence on \(\Hilb^n(S)\).  Its fixed points are the monomial ideals of
colength \(n\).  Such ideals are indexed by partitions
\(\lambda\vdash n\): the monomials not in the ideal are the boxes of the
Young diagram,
\[
 I_\lambda=\langle x^iy^j:(i,j)\notin\lambda\rangle,
 \qquad
 \C[x,y]/I_\lambda
 =\bigoplus_{(i,j)\in\lambda}\C x^iy^j.
\]
Here is the meaning of the resulting cell decomposition.  Choose a
generic one-parameter subgroup \(t\mapsto(t^a,t^b)\) of the torus.  The
attracting set of the fixed point \(I_\lambda\) is
\[
 X_\lambda^+=\{I:\lim_{t\to0}(t^a,t^b)\cdot I=I_\lambda\}.
\]
The Bia\l ynicki--Birula decomposition writes the Hilbert scheme as the
disjoint union of these locally closed sets.  In this case every
\(X_\lambda^+\) is an affine space, hence a cell, and the cells are
indexed by partitions of \(n\).  Filtering the Hilbert scheme by unions
of cells computes its cohomology with one generator per cell.  Since a
complex affine space has even real dimension, ordinary cohomology is
concentrated in even degrees.  The cell dimensions give, more precisely,
\[
 \dim H^{2k}(\Hilb^n(S))
 =\#\{\lambda\vdash n:n-\ell(\lambda)=k\}.
\]
This is the first visible reason for the defect grading on conjugacy
classes.

\subsection{Nakajima's Fock-space description}

The direct sum
\[
 \mathbb H=\bigoplus_{n\geq0}H^*(\Hilb^n(S);\Q)
\]
is naturally a Fock representation of a Heisenberg algebra
\cite{Nakajima,Grojnowski}.  Creation operators add a punctual
subscheme of length \(r\), while annihilation operators remove one.  For
the affine plane, after the standard normalization, the correspondence
with symmetric functions is
\[
 \mathbb H\simeq\Sym,
 \qquad \mathfrak q_{-r}\leftrightarrow p_r,
 \qquad \mathfrak q_r\leftrightarrow r\partial_{p_r}.
\]
Weight in \(\Sym\) is the number of points \(n\); half the cohomological
degree is the defect.  The vector \(p_\lambda\) represents the
cohomology class indexed by the cycle type \(\lambda\), up to the chosen
normalization.  Notice that the Fock-space product of symmetric
functions changes the weight and is \emph{not} the cup product inside a
fixed \(H^*(\Hilb^n(S))\).  The latter needs a separate operator.

\subsection{Middle homology versus the full cohomology}

There are two closely related Fock-space realizations in the literature
which should not be confused.  In his geometric construction of Jack
polynomials \cite{NakajimaJack}, Nakajima takes for \(S\) the total space
of a line bundle over a projective curve \(C\), and uses only the
Heisenberg correspondences whose added punctual schemes are supported on
\(C\).  These correspondences preserve the displacement from middle
homological degree.  Starting from the vacuum, they therefore give an
identification
\begin{equation}\label{eq:Nakajima-middle-homology}
 \Sym_n\simeq H_{2n}(S^{[n]};\C),
 \qquad \dim_\C S^{[n]}=2n.
\end{equation}

The dimension count makes the construction transparent.  For
\(\lambda=(\lambda_1,\ldots,\lambda_\ell)\vdash n\), impose that the
\(i\)-th punctual component, of length \(\lambda_i\), be supported at a
point of \(C\).  The support contributes one complex parameter and the
punctual Hilbert scheme contributes \(\lambda_i-1\).  Hence the cycle
representing \(p_\lambda\) has complex dimension
\begin{equation}\label{eq:curve-supported-middle-dimension}
 \sum_{i=1}^{\ell}\bigl(1+(\lambda_i-1)\bigr)
 =\sum_{i=1}^{\ell}\lambda_i=n,
\end{equation}
independently of \(\ell(\lambda)\).  All partitions of \(n\) consequently
occur in the same, middle, homological degree.  In Nakajima's situation
the middle Betti number is \(p(n)\), so these classes exhaust
\(H_{2n}(S^{[n]})\).

For the affine plane we instead use the creation operators
\(\mathfrak q_{-r}(1)\) associated with the unit
\(1\in H^0(\C^2)\).  Their cohomological degree is \(2(r-1)\), and
therefore
\begin{equation}\label{eq:affine-plane-Fock-degree}
 \deg\bigl(
 \mathfrak q_{-\lambda_1}(1)\cdots
 \mathfrak q_{-\lambda_\ell}(1)|0\rangle\bigr)
 =2\sum_i(\lambda_i-1)
 =2\bigl(n-\ell(\lambda)\bigr).
\end{equation}
Thus the same homogeneous component \(\Sym_n\) is now spread over all
the ordinary cohomological degrees:
\begin{equation}\label{eq:Symn-full-cohomology-grading}
 \Sym_n\simeq
 \bigoplus_{d=0}^{n-1}H^{2d}((\C^2)^{[n]};\Q),
 \qquad
 \operatorname{span}\{p_\lambda:n-\ell(\lambda)=d\}
 \simeq H^{2d}((\C^2)^{[n]};\Q).
\end{equation}
Geometrically, the generic support points now move in the surface rather
than on a curve.  The corresponding stratum has complex dimension
\begin{equation}\label{eq:surface-supported-stratum-dimension}
 2\ell(\lambda)+\sum_i(\lambda_i-1)
 =n+\ell(\lambda),
\end{equation}
and hence complex codimension \(n-\ell(\lambda)\), in agreement with
\eqref{eq:affine-plane-Fock-degree}.

Equivariant cohomology gives a useful dictionary between the two
gradings.  If \(u\) has cohomological degree two, a class of defect
\(d=n-\ell(\lambda)\) can be placed in total degree \(2n\) by multiplying
it by
\begin{equation}\label{eq:middle-degree-equivariant-homogenization}
 u^{n-d}=u^{\ell(\lambda)}.
\end{equation}
This fixed-weight homogenization should be distinguished from the Rees
normalization \(u^d\) used below for the defect filtration.  After
inverting \(u\), the two conventions are exchanged, at weight \(n\), by
\(u^d\mapsto u^{n-d}=u^n u^{-d}\).  The former packages all ordinary
degrees into equivariant middle degree; the latter records the
Farahat--Higman filtration and its associated graded product.

\section{The Lehn--Sorger product as a fixed-weight restriction}
\label{sec:LS}

\subsection{Filtered convolution}

Let \(\mathcal C_n\) be the space of class functions on \(\Sn_n\), or
equivalently the center of its group algebra, equipped with its ordinary
product.  Under the Frobenius characteristic this is the product $\star_n$
of \eqref{eq:star-product-definition}, not its normalized version $\times_n$.
Give a permutation the degree
\[
 \deg(\sigma)=n-\#\{\text{cycles of }\sigma\}.
\]
Since transposition length is subadditive, this defines a filtration.
In the associated graded product, a factorization \(\sigma\tau=\pi\)
contributes only if
\[
 \deg(\pi)=\deg(\sigma)+\deg(\tau).
\]
Thus the associated graded algebra retains exactly the top connection
coefficients.

\begin{theorem}[Lehn--Sorger]
\cite[Theorem~1.1]{LehnSorger}
There is an isomorphism of graded rings
\[
 \Phi_n:\gr\mathcal C_n\xrightarrow{\sim}
 H^*(\Hilb^n(\A^2);\Q),
\]
where defect \(k\) corresponds to cohomological degree \(2k\).
With integral normalizations, the statement holds over \(\Z\).
\end{theorem}

The theorem should be read as a rule for computing cup products.  If
two cohomology classes correspond to class sums, multiply the class sums
in \(\Q[\Sn_n]\), or equivalently use $\star_n$ on their Frobenius
characteristics, discard all terms of degree smaller than the sum of
the input degrees, and translate back.  Formula
\eqref{eq:stable-times-fixed-star} explains why the same structure
constants are obtained from the stable $\times$-product after rescaling
each weight-$n$ component by $n!$.

\begin{example}
The reduced class \(c_1\) is the transposition class.  In top degree,
\[
 c_1^2=3c_2+2c_{11}.
\]
The coefficients count minimal factorizations: two transpositions can
form a 3-cycle, or two disjoint transpositions.  The terms in which the
same transposition is used twice have defect zero and disappear in
\(\gr\mathcal C_n\).  After evaluation at weight \(n\), the formula is
the corresponding cup-product identity in \(H^*(\Hilb^n(\A^2))\);
terms with minimal support greater than \(n\) are simply absent.
\end{example}

\subsection{Why all weights should be considered simultaneously}

For every reduced partition \(\lambda\), the same symbol \(c_\lambda\)
evaluates to a class in weight \(n\) whenever \(N(\lambda)\leq n\).
The Lehn--Sorger ring is therefore obtained from the graded
Farahat--Higman algebra by the map
\[
 \operatorname{ev}_n(c_\lambda)=
 \begin{cases}
  \Phi_n(C_\lambda(n)),&N(\lambda)\leq n,\\
 0,&N(\lambda)>n.
 \end{cases}
\]
The product is computed stably and then truncated by support.  In other
words, Macdonald's top connection coefficients are universal structure
constants, and Lehn--Sorger use precisely the finite set visible in
weight \(n\).

This yields the central diagram of the paper:
\[
\begin{array}{ccc}
 \mathcal G & \xrightarrow{\ \text{stable multiplication}\ }&\mathcal G\\
 \downarrow\operatorname{ev}_n&&\downarrow\operatorname{ev}_n\\
 H^*(\Hilb^n(\A^2))&\xrightarrow{\ \text{cup product}\ }&
 H^*(\Hilb^n(\A^2)).
\end{array}
\]
The vertical maps vary with \(n\), whereas the upper operator does not.
This is why stable series are the natural language: one formula acts on
the whole Fock space and all fixed-\(n\) cup products are its homogeneous
components.

\subsection{The tautological Chern classes}

Jucys' identity reads
\[
 \prod_{i=1}^n(1+u\xi_i)
 =\sum_{\sigma\in\Sn_n}u^{n-\#\mathrm{cycles}(\sigma)}\sigma.
\]
Hence \(e_k(\Xi_n)\) is the sum of all permutations of defect \(k\).
Lehn--Sorger identify the alternating character with the total Chern
class \cite[Proposition~5.2]{LehnSorger}.  Taking its homogeneous
component of defect \(k\) gives
\[
 \Phi_n(e_k(\Xi_n))=(-1)^k
 c_k(\mathcal O^{[n]}).
\]
The sign is geometric; it does not alter the Farahat--Higman product.

\subsection{Frobenius normalization and sample cup products}
\label{subsec:geometric-normalization}

It is useful to make explicit which power-sum normalization represents
an individual geometric class.  Let \(\mu\) have no parts equal to one,
let \(m=|\mu|\), and set
\(\rho=\mu\sqcup1^{n-m}\).  Define
\[
 \gamma_\mu^{(n)}
 :=\Phi_n\bigl(C_{\bar\mu}(n)\bigr)
 \in H^*(X_n),
 \qquad
 \bar\mu=(\mu_1-1,\ldots,\mu_{\ell(\mu)}-1).
\]
With the Frobenius characteristic used here, this class is represented
by
\begin{equation}\label{eq:geometric-class-Frobenius}
 \operatorname{ch}_{\mathrm{Frob}}
   \bigl(C_{\bar\mu}(n)\bigr)
 =\frac{p_\rho}{z_\rho}
 =\frac{p_\mu p_1^{n-m}}
        {z_\mu(n-m)!}.
\end{equation}
Thus the geometric class-sum basis is \(p_\rho/z_\rho\).

The Farahat--Higman identities now translate literally into cup
products.  The first three products by the transposition class are
\begin{align}
 \gamma_{(2)}^{(n)}\smile\gamma_{(2)}^{(n)}
 &=3\gamma_{(3)}^{(n)}+2\gamma_{(2,2)}^{(n)},
 \label{eq:cup-example-1}\\
 \gamma_{(2)}^{(n)}\smile\gamma_{(3)}^{(n)}
 &=4\gamma_{(4)}^{(n)}+\gamma_{(3,2)}^{(n)},
 \label{eq:cup-example-2}\\
 \gamma_{(2)}^{(n)}\smile\gamma_{(2,2)}^{(n)}
 &=2\gamma_{(4)}^{(n)}+3\gamma_{(3,2)}^{(n)}
   +3\gamma_{(2,2,2)}^{(n)}.
 \label{eq:cup-example-3}
\end{align}
As always, a term is omitted when its support is larger than \(n\).
For instance, \eqref{eq:cup-example-1} is the geometric image of
\(c_1^2=3c_2+2c_{11}\); it may be checked by multiplying two
transposition sums and keeping only factorizations with additive
defect.

The relation with the usual tautological characteristic classes is
\begin{equation}\label{eq:gamma-tautological}
 \gamma_{(2)}^{(n)}=-c_1({\mathcal O}^{[n]}),
 \qquad
 \gamma_{(r+1)}^{(n)}=(-1)^r r!\,
 \operatorname{ch}_r({\mathcal O}^{[n]}),
\end{equation}
and, more generally,
\[
 \sum_{|\lambda|=k}\gamma_{\lambda^+[n]}^{(n)}
 =(-1)^kc_k({\mathcal O}^{[n]}).
\]
Consequently, the first example also reads
\[
 c_1({\mathcal O}^{[n]})^2
 =2c_2({\mathcal O}^{[n]})+2\operatorname{ch}_2({\mathcal O}^{[n]}),
\]
which is Newton's identity.  The point of
\eqref{eq:cup-example-1}--\eqref{eq:cup-example-3} is that the same
calculation works in the individual class-sum basis, where all
coefficients are visibly nonnegative integers.

\section{Content operators and defect homogenization}
\label{sec:content-homogenization}

The vertex operator of Subsection~\ref{subsec:LT-vertex-recall} describes,
at fixed weight, the ordinary central operators
\[
 \operatorname{ch}_n(p_d(\Xi_n))\star_n-.
\]
Equivalently, it describes their $n!$-rescaled representatives for the
normalized product $\times_n$.
The Lehn--Sorger theorem keeps their defect-additive parts.  We now perform
this passage directly on operators.  This also produces, in one
formula, all the operators associated with \(e_k(\Xi_n)\).

For \(f\in\Sym\), let \(M_f\) denote ordinary multiplication by \(f\),
and define stable Farahat--Higman multiplication by
\begin{equation}\label{eq:nabla-definition-before-Chern}
 \nabla_f=\cT^{-1}M_{\cT(f)}\cT.
\end{equation}

\subsection{The defect filtration}

Let
\begin{equation}\label{eq:length-operator}
 \mathcal N=\sum_{r\geq1}p_r\frac{\partial}{\partial p_r}
\end{equation}
be the length operator.  Thus \(\mathcal Np_\lambda=\ell(\lambda)
p_\lambda\), and \(u^{\mathcal N}\) sends every \(p_r\) to \(up_r\).
A normally ordered monomial containing \(a\) multiplication operators
and \(b\) derivatives changes length by \(a-b\), hence changes defect
\(|\lambda|-\ell(\lambda)\) by \(b-a\).

If an operator \(A\) comes from a class of defect at most \(d\), define
its defect homogenization by
\begin{equation}\label{eq:defect-homogenization-definition}
 A^{[u]}:=u^d u^{\mathcal N}Au^{-\mathcal N}.
\end{equation}
The monomial just described receives the factor \(u^{d+a-b}\).
Specializing at \(u=0\) therefore keeps exactly the summands which
raise defect by \(d\), that is, the principal symbol of \(A\).

This is the Rees construction associated with the defect filtration:
instead of discarding lower-defect summands, it records their distance
from the principal symbol by powers of \(u\).  From this point on we
call \(u\) the Rees parameter.  For content operators only even powers
occur, since the difference between the length of a transposition word
and the defect it creates is even.

\subsection{The homogenized vertex operator}
\label{subsec:Rees-vertex}

Apply \eqref{eq:defect-homogenization-definition} to the operators
\(\mathscr P_d\) of \eqref{eq:content-modes-definition}:
\begin{equation}\label{eq:Rees-content-conjugation}
 \mathscr P_d(u):=u^d u^{\mathcal N}\mathscr P_d u^{-\mathcal N}.
\end{equation}
Since \(\mathscr P_d\) is multiplication by \(p_d(\Xi_n)\), its
principal symbol is stable multiplication by \(p_d\).  Hence
\begin{equation}\label{eq:FH-operator-as-vertex-limit}
 \mathscr P_d(0)=\nabla_{p_d}.
\end{equation}

The whole family is obtained without expanding \(\mathscr P_d\).  Set
\begin{align}
 V_u(z;t)
 &:=u^{\mathcal N}V(z;e^{ut})u^{-\mathcal N} \notag\\
 &=\exp\left(
     u\sum_{k\geq1}(e^{ukt}-1)p_k\frac{z^k}{k}\right)
   \exp\left(
     u^{-1}\sum_{k\geq1}(1-e^{-ukt})z^{-k}
                   \frac{\partial}{\partial p_k}\right).
 \label{eq:Rees-vertex}
\end{align}
The second exponential is regular at \(u=0\), because
\(u^{-1}(1-e^{-ukt})\in\Q[u][[t]]\).  Taking the constant term in
\(z\) gives
\begin{equation}\label{eq:Rees-content-generating-operator}
 \mathscr D_u(t)
 :=[z^0]\frac{V_u(z;t)-1}
 {(e^{ut}-1)(1-e^{-ut})}-\mathcal E
 =\sum_{d\geq1}\frac{t^d}{d!}\mathscr P_d(u).
\end{equation}
The apparent pole in the middle expression is removable
coefficientwise; the last equality follows from
\eqref{eq:content-modes-definition} by conjugation.

We can now extract the special fibre directly from the vertex operator.  Put
\[
 P(z)=\sum_{i\geq1}p_i z^i,
 \qquad
 Q(z)=\sum_{i\geq1}i z^{-i}\frac{\partial}{\partial p_i}.
\]
As \(u\to0\), the two exponentials in \eqref{eq:Rees-vertex} have the
expansions
\[
 \exp\left(u^2tP(z)+O(u^3)\right),
 \qquad
 \exp\left(tQ(z)+O(u)\right).
\]
Terms in the second exponential alone contain only negative powers of
\(z\), so their constant term is \(1\).  The first nonconstant
contribution to the constant mode is therefore
\[
 [z^0](V_u(z;t)-1)
 =u^2t[z^0]P(z)e^{tQ(z)}+O(u^3).
\]
Since
\((e^{ut}-1)(1-e^{-ut})=u^2t^2+O(u^4)\), formula
\eqref{eq:Rees-content-generating-operator} gives
\begin{align}
 \mathscr D_0(t)
 &=\frac1t[z^0]P(z)e^{tQ(z)}-\mathcal E \notag\\
 &=\sum_{q\geq2}\frac{t^{q-1}}{q!}
   \sum_{i_1,\ldots,i_q\geq1}
   (i_1\cdots i_q)p_{i_1+\cdots+i_q}
   \frac{\partial^q}
   {\partial p_{i_1}\cdots\partial p_{i_q}}.
 \label{eq:direct-special-fibre-vertex}
\end{align}
Here the term \(q=1\) is \(\mathcal E\) and is cancelled by the last
term in the definition of \(\mathscr D_u(t)\).  Comparing coefficients
of \(t^d/d!\) yields 
\begin{equation}\label{eq:direct-nabla-power-sum}
 \nabla_{p_d}
 =\frac1{d+1}\sum_{i_0,\ldots,i_d\geq1}
   (i_0\cdots i_d)p_{i_0+\cdots+i_d}
   \frac{\partial^{d+1}}
   {\partial p_{i_0}\cdots\partial p_{i_d}}.
\end{equation}
This is, up to a scalar factor, Lehn's Chern character operator \cite{LehnChern}.

For \(d=1\), this gives
\begin{equation}\label{eq:Rees-cut-and-join-from-vertex}
 \mathscr P_1(u)=\frac12\sum_{i,j\geq1}
 \left(
 ijp_{i+j}\frac{\partial^2}{\partial p_i\partial p_j}
 +u^2(i+j)p_ip_j\frac{\partial}{\partial p_{i+j}}
 \right).
\end{equation}
Thus the defect-additive join term survives at \(u=0\), while the cut
term has weight \(u^2\).  This is the operator \(J+u^2C\) used later
in equivariant cohomology and in Dubrovin's first Hamiltonian.

The symmetric normalization behaves in the same way:
\begin{equation}\label{eq:symmetric-Rees-vertex}
 \widetilde V_u(z;t)
 :=u^{\mathcal N}\widetilde V(z;e^{ut})u^{-\mathcal N}.
\end{equation}
Its natural denominators are \(\varsigma(ut)^2\) for content Hamiltonians
and \(\varsigma(ut)\) for completed cycles.  Thus passage from contents to
completed cycles commutes with defect homogenization.

\subsection{Elementary functions of the content alphabet}
\label{subsec:elementary-content-operator}

Define the diagonal operator
\begin{equation}\label{eq:total-elementary-content-operator}
 \mathscr E(v)s_\lambda
 :=\prod_{\square\in\lambda}(1+v c(\square))s_\lambda
 =\sum_{k\geq0}v^k e_k(C_\lambda)s_\lambda.
\end{equation}
On \(\Sym_n\), its coefficient \(\mathscr E_k\) is multiplication by
\(e_k(\Xi_n)\).  Newton's exponential identity gives
\begin{equation}\label{eq:elementary-content-composition-exponential}
 \mathscr E(v)=\exp_\circ\left(
   \sum_{d\geq1}\frac{(-1)^{d-1}}d\,v^d\mathscr P_d\right),
\end{equation}
where \(\exp_\circ(A)=\sum_{r\geq0}A^{\circ r}/r!\).  Indeed, on
\(s_\lambda\), both sides have eigenvalue
\(\prod_{\square\in\lambda}(1+v c(\square))\).

Apply defect homogenization directly to
\eqref{eq:elementary-content-composition-exponential}.  Since the
coefficient \(\mathscr E_k\) has defect at most \(k\), this gives
\begin{align}
 \mathscr E_u(v)
 &:=u^{\mathcal N}\mathscr E(uv)u^{-\mathcal N} \notag\\
 &=\sum_{k\geq0}v^k u^k
      u^{\mathcal N}\mathscr E_k u^{-\mathcal N} \notag\\
 &=\exp_\circ\left(
   \sum_{d\geq1}\frac{(-1)^{d-1}}d\,v^d\mathscr P_d(u)\right).
 \label{eq:homogenized-elementary-content-operator}
\end{align}
At \(u=0\), equations \eqref{eq:FH-operator-as-vertex-limit} and
Newton's identity inside the commutative algebra of stable
multiplication operators yield
\begin{equation}\label{eq:FH-elementary-content-limit}
 \mathscr E_0(v)
 =\sum_{k\geq0}v^k\nabla_{e_k}
 =\exp_\circ\left(
   \sum_{d\geq1}\frac{(-1)^{d-1}}d\,v^d\nabla_{p_d}\right).
\end{equation}
Thus all tautological Chern multiplication operators arise as the
special fibre of one explicitly defined content operator.  Forest or
normal-ordering formulas are still needed if one wants the coefficients
as differential operators with all creations placed to the left of all
annihilations.

Indeed, equations \eqref{eq:Rees-content-generating-operator} and
\eqref{eq:elementary-content-composition-exponential}, respectively
(95) and (101) in the present numbering, give \(\nabla_{p_d}\) directly
but initially give \(\nabla_{e_k}\) only as an exponential for ordinary
composition:
\begin{equation}\label{eq:direct-nabla-elementary}
 \nabla_{e_k}
 =[v^k]\exp_\circ\left(
  \sum_{d\geq1}\frac{(-1)^{d-1}v^d}{d(d+1)}
  \sum_{i_0,\ldots,i_d\geq1}
  (i_0\cdots i_d)p_{i_0+\cdots+i_d}
  \frac{\partial^{d+1}}
  {\partial p_{i_0}\cdots\partial p_{i_d}}
                         \right).
\end{equation}
Formula \eqref{eq:direct-nabla-elementary} is explicit but is
\emph{not} normally ordered: derivatives in one factor may act on the
creation operators in another factor.

To state the actual normal-ordering result, let \(A\diamond B\) denote
the disjoint normal product: concatenate the creation factors of
\(A,B\), followed by their annihilation factors, without contractions,
and put
\[
 \operatorname{NExp}_{\diamond}(A)
 :=\sum_{m\geq0}\frac1{m!}A^{\diamond m}.
\]
\begin{theorem}
For \(q\geq2\), define the connected join operator
\begin{equation}\label{eq:connected-join-operator-early}
 \mathsf J_q
 :=\frac1{q!}\sum_{i_1,\ldots,i_q\geq1}
 \left(\prod_{a=1}^qi_a\right)
 (S-1)_{q-2}p_S
 \prod_{a=1}^q\frac{\partial}{\partial p_{i_a}},
 \qquad S=i_1+\cdots+i_q.
\end{equation}
The required conversion of (101) into normal order is
\begin{equation}\label{eq:composition-to-normal-exponential-early}
 \exp_\circ\left(
   \sum_{d\geq1}\frac{(-1)^{d-1}}d
       v^d\nabla_{p_d}\right)
 =\operatorname{NExp}_{\diamond}\left(
   \sum_{q\geq2}v^{q-1}\mathsf J_q\right).
\end{equation}
Consequently,
\begin{equation}\label{eq:direct-normal-nabla-elementary}
 \nabla_{e_k}
 =[v^k]\operatorname{NExp}_{\diamond}\left(
   \sum_{q\geq2}v^{q-1}\mathsf J_q\right),
\end{equation}
which is normally ordered by construction. 
\end{theorem}

\begin{proof}
Introduce independent commuting variables \(t_1,t_2,\ldots\) and the
coherent state
\[
 E_t(p):=\exp\left(\sum_{m\geq1}t_mp_m\right),
 \qquad
 t(z):=\sum_{m\geq1}m t_mz^m.
\]
If \(A\) is normally ordered, then
\[
 A E_t=\sigma(A)(p,t)E_t,
\]
where \(\sigma(A)(p,t)\) is obtained by replacing every
\(\partial/\partial p_m\) by \(t_m\).  Since the \(t_m\)'s are
independent, this identity determines the normal symbol, and hence the
normally ordered operator \(A\).

Put
\[
 \Omega(v):=\sum_{d\geq1}\frac{(-1)^{d-1}}d\,v^d\nabla_{p_d}.
\]
Formula \eqref{eq:direct-nabla-power-sum} gives directly
\begin{equation}\label{eq:coherent-action-power-sum}
 \nabla_{p_d}E_t
 =\left(\sum_{n\geq d+1}p_n[z^n]
          \frac{t(z)^{d+1}}{d+1}\right)E_t.
\end{equation}
The scalar series which occurs after summing over \(d\) is
\[
 \sum_{d\geq1}\frac{(-1)^{d-1}}{d(d+1)}v^du^{d+1}
 =\Phi_v(u),
 \qquad
 \Phi_v(u):=\frac{(1+vu)\log(1+vu)-vu}{v}.
\]
Thus
\begin{equation}\label{eq:coherent-action-Omega}
 \Omega(v)E_t
 =\left(\sum_{n\geq1}p_n[z^n]\Phi_v(t(z))\right)E_t.
\end{equation}
To compute the composition exponential, introduce a formal time \(s\)
and write
\[
 F_s(p):=\exp_\circ(s\Omega(v))E_t(p)
        =\exp\left(\sum_{n\geq1}T_n(s)p_n\right),
 \qquad
 T(s,z):=\sum_{n\geq1}nT_n(s)z^n.
\]
The initial condition is \(T(0,z)=t(z)\).  Applying
\eqref{eq:coherent-action-Omega} with \(t_m\) replaced by \(T_m(s)\)
is legitimate because
\[
 \frac{\partial^{r}F_s}
 {\partial p_{i_1}\cdots\partial p_{i_r}}
 =T_{i_1}(s)\cdots T_{i_r}(s)F_s.
\]
It gives, on the one hand,
\[
 \frac1{F_s}\frac{\partial F_s}{\partial s}
 =\sum_{n\geq1}p_n\frac{dT_n}{ds},
\]
and, on the other hand,
\[
 \frac{\Omega(v)F_s}{F_s}
 =\sum_{n\geq1}p_n[z^n]\Phi_v(T(s,z)).
\]
Comparison of the coefficients of \(p_n\) therefore gives
\[
 \frac{dT_n}{ds}=[z^n]\Phi_v(T(s,z)).
\]
Multiplying by \(nz^n\), summing over \(n\geq1\), and using
\[
 \sum_{n\geq1}nz^n[z^n]A(z)=z\frac{\partial A(z)}{\partial z}
\]
gives
\begin{equation}\label{eq:formal-characteristic-equation}
 \frac{\partial T}{\partial s}
 =z\frac{\partial}{\partial z}\Phi_v(T)
 =z\log(1+vT)\frac{\partial T}{\partial z}.
\end{equation}
Here the last equality follows from
\(\Phi_v'(u)=\log(1+vu)\).
This is a quasilinear equation in the standard transport form
\[
 \frac{\partial T}{\partial s}
 -z\log(1+vT)\frac{\partial T}{\partial z}=0.
\]
If \(s\mapsto z(s)\) is a characteristic, then
\[
 \frac{d}{ds}T(s,z(s))
 =\frac{\partial T}{\partial s}
  +\frac{dz}{ds}\frac{\partial T}{\partial z}.
\]
Thus the choice
\begin{equation}\label{eq:normal-order-characteristics}
 \frac{dz}{ds}=-z\log(1+vT)
\end{equation}
makes \(T\) constant along the characteristic.  
If the characteristic
starts at \(z(0)=z_0\), its constant value is \(T=t(z_0)\), and
\eqref{eq:normal-order-characteristics} integrates formally to
\[
 z(s)=z_0\exp\bigl(-s\log(1+vt(z_0))\bigr)
     =\frac{z_0}{(1+vt(z_0))^s}.
\]
At \(s=1\), writing \(z=z(1)\) and \(T(z)=T(1,z)=t(z_0)\), we obtain
\[
 z=\frac{z_0}{1+vT(z)},\qquad
 z_0=z(1+vT(z)).
\]
Consequently \(T(z)\) is characterized by
\begin{equation}\label{eq:normal-order-Lagrange-equation}
 T(z)=t\bigl(z(1+vT(z))\bigr).
\end{equation}
Lagrange inversion applied to
\eqref{eq:normal-order-Lagrange-equation} yields, for \(n\geq1\),
\begin{align}
 [z^n]T(z)
 &=\frac1n[Z^{n-1}]t'(Z)(1+vt(Z))^n \notag\\
 &=\sum_{q=1}^n\frac1q\binom n{q-1}v^{q-1}
       [Z^n]t(Z)^q. \label{eq:normal-order-Lagrange-coefficients}
\end{align}
Since \([z^n]T(z)=nT_n\), the term \(q=1\) is exactly \(nt_n\), and
therefore
\begin{equation}\label{eq:normal-order-T-minus-t}
 T_n-t_n
 =\sum_{q=2}^n\frac1{nq}\binom n{q-1}v^{q-1}
       [Z^n]t(Z)^q.
\end{equation}

It remains to read this identity as a normal-symbol calculation.  By
definition of the disjoint product, normal symbols turn
\(\diamond\)-products into ordinary products.  Hence
\[
 \operatorname{NExp}_\diamond(A)E_t
 =\exp(\sigma(A)(p,t))E_t.
\]
On the other hand,
\[
 \exp_\circ(\Omega(v))E_t
 =\exp\left(\sum_{n\geq1}p_nT_n\right)
 =\exp\left(\sum_{n\geq1}p_n(T_n-t_n)\right)E_t.
\]
The exponent in the normal symbol is therefore
\(\sum_np_n(T_n-t_n)\).  Its coefficient of \(v^{q-1}\), by
\eqref{eq:normal-order-T-minus-t}, is
\[
 \sum_{n\geq q}p_n\frac1{nq}\binom n{q-1}[Z^n]t(Z)^q.
\]
Now
\[
 \frac1{nq}\binom n{q-1}
 =\frac1{q!}(n-1)_{q-2},
\]
and the expansion of \(t(Z)^q\) gives
\[
 \frac1{q!}\sum_{i_1,\ldots,i_q\geq1}
 (i_1\cdots i_q)(S-1)_{q-2}p_S
 t_{i_1}\cdots t_{i_q},
 \qquad S=i_1+\cdots+i_q.
\]
This is exactly the normal symbol of \(\mathsf J_q\) in
\eqref{eq:connected-join-operator-early}.  Since coherent states
determine normally ordered operators, this proves
\eqref{eq:composition-to-normal-exponential-early}, and hence
\eqref{eq:direct-normal-nabla-elementary}.
\end{proof}

\medskip

The same argument gives a parallel normal form for multiplication by
the complete functions.  For \(r\geq0\), write
\[
 (x)^{\overline r}:=x(x+1)\cdots(x+r-1),
 \qquad (x)^{\overline0}:=1.
\]
For \(q\geq2\), define
\begin{equation}\label{eq:connected-complete-join-operator}
 \mathsf K_q
 :=\frac1{q!}\sum_{i_1,\ldots,i_q\geq1}
 \left(\prod_{a=1}^qi_a\right)
 (S+1)^{\overline{q-2}}p_S
 \prod_{a=1}^q\frac{\partial}{\partial p_{i_a}},
 \qquad S=i_1+\cdots+i_q.
\end{equation}

\begin{theorem}\label{prop:direct-normal-nabla-complete}
The generating series of the operators \(\nabla_{h_k}\) has the
normally ordered form
\begin{equation}\label{eq:direct-normal-nabla-complete}
 \sum_{k\geq0}v^k\nabla_{h_k}
 =\operatorname{NExp}_{\diamond}\left(
   \sum_{q\geq2}v^{q-1}\mathsf K_q\right).
\end{equation}
Equivalently,
\[
 \nabla_{h_k}
 =[v^k]\operatorname{NExp}_{\diamond}\left(
   \sum_{q\geq2}v^{q-1}\mathsf K_q\right).
\]
\end{theorem}

\begin{proof}
Since
\[
 \sum_{k\geq0}v^kh_k
 =\exp\left(\sum_{d\geq1}\frac{v^d}{d}p_d\right),
\]
we have
\[
 \sum_{k\geq0}v^k\nabla_{h_k}
 =\exp_\circ\bigl(\Omega_h(v)\bigr),
 \qquad
 \Omega_h(v):=\sum_{d\geq1}\frac{v^d}{d}\nabla_{p_d}.
\]
On a coherent state, the scalar series replacing \(\Phi_v\) is
\begin{align*}
 \Psi_v(u)
 &:=\sum_{d\geq1}\frac{v^du^{d+1}}{d(d+1)}\\
 &=u+\frac{1-vu}{v}\log(1-vu),
 \qquad
 \Psi_v'(u)=-\log(1-vu).
\end{align*}
Thus, if
\[
 \exp_\circ(s\Omega_h(v))E_t
 =\exp\left(\sum_{n\geq1}T_n(s)p_n\right),
 \qquad
 T(s,z)=\sum_{n\geq1}nT_n(s)z^n,
\]
the coefficient calculation leading to
\eqref{eq:formal-characteristic-equation} now gives
\[
 \frac{\partial T}{\partial s}
 =-z\log(1-vT)\frac{\partial T}{\partial z}.
\]
In transport form this is
\[
 T_s+z\log(1-vT)T_z=0.
\]
Consequently \(T\) is constant along the characteristics satisfying
\[
 \frac{dz}{ds}=z\log(1-vT).
\]
For a characteristic starting at \(z(0)=z_0\), we have
\(T=t(z_0)\), and hence
\[
 z(s)=z_0(1-vt(z_0))^s.
\]
At \(s=1\), this gives
\[
 z=z_0(1-vT(z)),\qquad
 T(z)=t\left(\frac{z}{1-vT(z)}\right).
\]
Lagrange inversion yields
\begin{align}
 [z^n]T(z)
 &=\frac1n[Z^{n-1}]t'(Z)(1-vt(Z))^{-n}\notag\\
 &=\sum_{q=1}^n\frac1q
   \binom{n+q-2}{q-1}v^{q-1}[Z^n]t(Z)^q.
 \label{eq:normal-order-complete-Lagrange-coefficients}
\end{align}
After removing the term \(q=1\) and using
\[
 \frac1{nq}\binom{n+q-2}{ q-1}
 =\frac1{q!}(n+1)^{\uparrow{q-2}},
\]
the coefficient of \(v^{q-1}\) in the connected normal symbol is
\[
 \frac1{q!}\sum_{i_1,\ldots,i_q\geq1}
 (i_1\cdots i_q)(S+1)^{\uparrow{q-2}}p_S
 t_{i_1}\cdots t_{i_q}.
\]
This is precisely the normal symbol of \(\mathsf K_q\), proving
\eqref{eq:direct-normal-nabla-complete}.
\end{proof}

Thus the elementary and complete cases differ only by
\[
 (S-1)_{q-2}
 \quad\longleftrightarrow\quad
 (S+1)^{\uparrow{q-2}}.
\]
In particular, \(\mathsf K_2=\mathsf J_2\), whereas
\[
 \mathsf K_3
 =\frac16\sum_{i,j,k\geq1}
 ijk(i+j+k+1)p_{i+j+k}
 \frac{\partial^3}{\partial p_i\partial p_j\partial p_k};
\]
the corresponding coefficient in \(\mathsf J_3\) is \(i+j+k-1\).

\subsection{Recovering the Lehn--Sorger identification from Lehn's
commutator}
\label{subsec:recovering-Lehn-Sorger}

We now show that the normal-ordering calculation gives a short route
from Lehn's geometric commutator to the Farahat--Higman description of
the cup product.  

Let
\[
 \Gamma_{\mathrm{FH}}
 :=\sum_{k\geq0}(-1)^k\nabla_{e_k}.
\]
This is, for the moment, only the Farahat--Higman candidate for cup
multiplication by the total Chern class of the tautological bundle.  In
each fixed weight the sum is finite.  Put
\begin{equation}\label{eq:annihilation-series-Q}
 Q(z):=\sum_{r\geq1}r z^r\frac{\partial}{\partial p_r}.
\end{equation}

\begin{proposition}\label{prop:Chern-conjugated-creators}
For every \(m\geq1\),
\begin{equation}\label{eq:Chern-conjugated-creator-compact}
 \Gamma_{\mathrm{FH}}p_m\Gamma_{\mathrm{FH}}^{-1}
 =\sum_{n\geq m}p_n[z^{n-m}](1-Q(z))^m.
\end{equation}
Equivalently,
\begin{equation}\label{eq:Chern-conjugated-creator-expanded}
 \Gamma_{\mathrm{FH}}p_m\Gamma_{\mathrm{FH}}^{-1}
 =\sum_{q=0}^m(-1)^q\binom mq
   \sum_{i_1,\ldots,i_q\geq1}
   (i_1\cdots i_q)p_{m+i_1+\cdots+i_q}
   \prod_{a=1}^q\frac{\partial}{\partial p_{i_a}}.
\end{equation}
\end{proposition}

\begin{proof}
Apply \(\Gamma_{\mathrm{FH}}\) to the coherent state
\[
 E_t(p)=\exp\left(\sum_{r\geq1}t_rp_r\right).
\]
Equation \eqref{eq:normal-order-Lagrange-equation}, specialized at
\(v=-1\), gives
\[
 \Gamma_{\mathrm{FH}}E_t
 =\exp\left(\sum_{n\geq1}T_np_n\right),
 \qquad
 T(z)=t\bigl(z(1-T(z))\bigr),
\]
where \(T(z)=\sum_{n\geq1}nT_nz^n\).  Set
\(w=z(1-T(z))\).  Differentiating \(T=t(w)\) with respect to \(t_m\)
gives
\[
 \frac{\partial T}{\partial t_m}
 =m w^m-z t'(w)\frac{\partial T}{\partial t_m},
\]
and hence
\begin{equation}\label{eq:Chern-T-tm-first}
 \frac{\partial T}{\partial t_m}
 =\frac{m w^m}{1+zt'(w)}.
\end{equation}
Differentiating the same functional equation with respect to \(z\)
shows that
\[
 \frac1{1+zt'(w)}
 =\frac{1-T-zT'}{1-T}.
\]
Substitution in \eqref{eq:Chern-T-tm-first} yields
\begin{align}
 \frac{\partial T}{\partial t_m}
 &=m z^m(1-T)^{m-1}(1-T-zT')\notag\\
 &=z\frac{d}{dz}\left(z^m(1-T)^m\right).
 \label{eq:Chern-T-tm-total-derivative}
\end{align}

Since \(p_mE_t=\partial E_t/\partial t_m\), the normal symbol of
\(\Gamma_{\mathrm{FH}}p_m\Gamma_{\mathrm{FH}}^{-1}\), evaluated at the
annihilation variables \(T_1,T_2,\ldots\), is
\[
 \sum_{n\geq1}p_n\frac{\partial T_n}{\partial t_m}.
\]
The factor \(z\,d/dz\) in
\eqref{eq:Chern-T-tm-total-derivative} cancels the factor \(1/n\)
coming from \(T(z)=\sum_n nT_nz^n\).  The resulting symbol is
\[
 \sum_{n\geq m}p_n[z^{n-m}](1-T(z))^m.
\]
Replacing \(T(z)\) by the annihilation series \(Q(z)\) proves
\eqref{eq:Chern-conjugated-creator-compact}.  Expanding
\((1-Q(z))^m\) gives
\eqref{eq:Chern-conjugated-creator-expanded}.
\end{proof}

For \(m=1\), Proposition~\ref{prop:Chern-conjugated-creators} reads
\begin{equation}\label{eq:Chern-conjugated-p1}
 \Gamma_{\mathrm{FH}}p_1\Gamma_{\mathrm{FH}}^{-1}
 =p_1-\mathcal R,
 \qquad
 \mathcal R:=\sum_{r\geq1}r p_{r+1}
                  \frac{\partial}{\partial p_r}.
\end{equation}
On the other hand,
\[
 \nabla_{e_1}=\mathsf J_2
 =\frac12\sum_{i,j\geq1}
 ijp_{i+j}\frac{\partial^2}{\partial p_i\partial p_j},
\]
so that, for the geometric sign convention
\(\partial:=-\nabla_{e_1}\),
\begin{equation}\label{eq:boundary-p1-commutator}
 [\partial,p_1]=-\mathcal R.
\end{equation}
Equations \eqref{eq:Chern-conjugated-p1} and
\eqref{eq:boundary-p1-commutator} are therefore equivalent to
\begin{equation}\label{eq:FH-Lehn-commutator}
 [\Gamma_{\mathrm{FH}},p_1]
 =[\partial,p_1]\Gamma_{\mathrm{FH}}.
\end{equation}

We compare this with geometry.  Let
\[
 \Gamma_{\mathrm{geom}}\big|_{H^*(X_n)}
 :=\bigl(c({\mathcal O}^{[n]})\smile-\bigr).
\]
To see exactly what is being used, apply the total-Chern-class part of
Theorem~4.2 of Lehn \cite{LehnChern} to the trivial line bundle
\(u=\mathcal O_X\).  Here \(\operatorname{rk}(u)=1\) and
\(c_k(u)=0\) for \(k>0\), so only the terms \(\nu=0,1\) remain in
Lehn's formula.  In his notation it becomes
\[
 \Gamma_{\mathrm{geom}}\mathfrak q_1
 \Gamma_{\mathrm{geom}}^{-1}
 =\mathfrak q_1+\mathfrak q_1'
 =\mathfrak q_1+[\partial,\mathfrak q_1].
\]
Equivalently---and this is the form stated as Theorem~4.3 of
Lehn--Sorger \cite{LehnSorger}---one has
\begin{equation}\label{eq:geometric-Lehn-commutator}
 [\Gamma_{\mathrm{geom}},\mathfrak q_1]
 =[\partial,\mathfrak q_1]\Gamma_{\mathrm{geom}}.
\end{equation}
Under the bosonic identification \(\mathfrak q_1=p_1\).
Consequently \eqref{eq:FH-Lehn-commutator} and
\eqref{eq:geometric-Lehn-commutator} show that
\(\Gamma_{\mathrm{FH}}\) and \(\Gamma_{\mathrm{geom}}\) conjugate
\(p_1\) to the same operator \(p_1-\mathcal R\).

\begin{theorem}\label{thm:short-Lehn-Sorger}
Over \(\mathbb Q\),
\[
 \Gamma_{\mathrm{geom}}=\Gamma_{\mathrm{FH}}.
\]
In particular, on \(H^*(X_n)\),
\[
 c_k({\mathcal O}^{[n]})\smile-=(-1)^k\nabla_{e_k}.
\]
\end{theorem}

\begin{proof}
Both operators are invertible: in every fixed weight their
cohomological degree-zero component is the identity.  Set
\[
 H:=\Gamma_{\mathrm{FH}}^{-1}\Gamma_{\mathrm{geom}}.
\]
The equality of the two conjugates of \(p_1\) implies
\([H,p_1]=0\).

Moreover, \(H\) commutes with \(\partial\).  Indeed,
\(\Gamma_{\mathrm{geom}}\) and \(\partial\) are both cup-multiplication
operators, while \(\Gamma_{\mathrm{FH}}\) and
\(\partial=-\nabla_{e_1}\) are commuting Farahat--Higman
multiplication operators.

It remains to use one standard consequence of Lehn's boundary
formula.  If
\(\mathfrak q_n'=[\partial,\mathfrak q_n]\), then
\cite[Theorem~3.10]{LehnChern}
\[
 [\mathfrak q_n',\mathfrak q_m]
 =-nm\,\mathfrak q_{n+m}.
\]
Taking \(m=1\) gives the recursion
\begin{equation}\label{eq:Nakajima-generated-by-boundary-q1}
 \mathfrak q_{n+1}
 =-\frac1n
 \bigl[[\partial,\mathfrak q_n],\mathfrak q_1\bigr].
\end{equation}
Thus \(\partial\) and \(\mathfrak q_1\) generate all the creation
operators \(\mathfrak q_n\).  Since \(H\) commutes with the first two,
it commutes inductively with every \(\mathfrak q_n\).

Finally, \(H|0\rangle=|0\rangle\), and the vectors
\[
 \mathfrak q_{\lambda_1}\cdots
 \mathfrak q_{\lambda_\ell}|0\rangle
\]
span the Fock space.  Hence \(H\) is the identity.
\end{proof}

This argument replaces Proposition~4.2 and the induction on weight and
degree used in \cite{LehnSorger} by the generation statement
\eqref{eq:Nakajima-generated-by-boundary-q1}.  It proves the rational
ring identification once one uses the fact that the Chern classes of
the tautological bundle generate \(H^*(X_n;\mathbb Q)\).  The integral
generation statement, proved separately in \cite{LehnSorger}, is not
addressed by this argument.

\section{Stable Chern multiplication}
\label{sec:stable-Chern-multiplication}

We now describe the action of the \(\nabla_f\) defined in
 \eqref{eq:nabla-definition-before-Chern} in terms of the graded Farahat-Higman
product, and sketch an alternative derivation of their normally ordered form.

\begin{theorem}
For all \(k\geq0\),
\[
 \cT(h_k)=e_k,
 \qquad
 \nabla_{e_k}
 =\cL^\perp M_{e_k}(\cL^{-1})^\perp.
\]
On the weight-\(n\) cohomology of the Hilbert scheme, the operator of cup
multiplication by \(c_k(\mathcal O^{[n]})\) is
\((-1)^k\nabla_{e_k}\).
\end{theorem}

\begin{proof}
Jucys' identity shows that \(e_k(\Xi_n)\) is the sum of all permutation
classes of defect \(k\).  In the abstract monomial realization this sum is
\(\sum_{\lambda\vdash k}m_\lambda=h_k\), whereas in the dual Lagrange
realization it is \(e_k=\sum_{\lambda\vdash k}c_\lambda\).  Hence
\(\cT(h_k)=e_k\), and \eqref{eq:nabla-definition-before-Chern} gives
\[
 \nabla_{e_k}=\cT^{-1}M_{e_k}\cT
 =\cL^\perp M_{e_k}(\cL^{-1})^\perp.
\]
Independently, and more directly at the operator level, equations
\eqref{eq:direct-special-fibre-vertex} and
\eqref{eq:FH-elementary-content-limit} give respectively
\(\nabla_{p_d}\) and \(\nabla_{e_k}\) by coefficient extraction; the
fully expanded formulas are \eqref{eq:direct-nabla-power-sum} and
\eqref{eq:direct-nabla-elementary}.  The last assertion is the
Lehn--Sorger sign convention recalled above. 
\end{proof}

\subsection{Algebraic action on the power-sum basis}
\label{sec:normal}
We now compute algebraically the action of the classes
\(p_k(\Xi_n)\) and \(e_k(\Xi_n)\) on the power-sum basis.  This also
fixes a normalization which is easy to lose in a description by
permutations: the Nakajima vector is \(p_\lambda\), whereas the
Frobenius image of the class sum of type \(\lambda\) is
\(p_\lambda/z_\lambda\).

For a partition \(\lambda\vdash n\), write
\[
 \bar\lambda=(\lambda_1-1,\ldots,\lambda_{\ell(\lambda)}-1)
\]
with zero parts omitted, and set
\begin{equation}
 P_\lambda^{(n)}:=\operatorname{ev}_n(c_{\bar\lambda})
 =\Phi_n(C_{\bar\lambda}(n)).
 \label{eq:class-normalized-power-sum}
\end{equation}
Under the Frobenius characteristic,
\(P_\lambda^{(n)}=p_\lambda/z_\lambda\).  Thus the Nakajima vector
\(p_\lambda\) is \(z_\lambda P_\lambda^{(n)}\).  

If the parts of \(\lambda=(\lambda_1,\ldots,\lambda_\ell)\) are
temporarily labelled and \(B\subseteq[\ell]\), put
\[
 \lambda_B=\sum_{a\in B}\lambda_a.
\]
For \(I\subseteq[\ell]\) and a set partition \(\pi\) of \(I\), let
\(\lambda_{I,\pi}\) be the partition obtained from \(\lambda\) by
deleting the parts \(\lambda_a\), \(a\in I\), and adjoining one part
\(\lambda_B\) for every block \(B\in\pi\).  Finally, let
\(\Pi_{r,k}\) denote the set of set partitions of \([r]\) into
\(r-k\) blocks, all of size at least two.

\begin{lemma}[The connected top coefficient]
\label{lem:connected}
Let \(q\geq2\) and \(\alpha=(i_1,\ldots,i_q)=
(1^{a_1}2^{a_2}\cdots)\vdash n\), and let
\(\bar\alpha=((i_1-1),\ldots,(i_q-1))\) with its zero parts omitted.
Then the coefficient of the long-cycle class in
\(e_{q-1}c_{\bar\alpha}\) is
\[
 \left\langle e_{q-1}c_{\bar\alpha},g_{n-1}\right\rangle
 =\frac{i_1\cdots i_q}{(n-q+1)!}\,|C_\alpha|.
 \tag{\ref{lem:connected}a}
\]
Equivalently, if a fixed permutation with labelled cycles of lengths
\(i_1,\ldots,i_q\) is multiplied by an element of defect \(q-1\), the
coefficient of an \(n\)-cycle is
\[
 N(i_1,\ldots,i_q)
 =\left(\prod_{a=1}^q i_a\right)(n-1)_{q-2}.
 \tag{\ref{lem:connected}b}
\]
\end{lemma}

\begin{proof}
By Macdonald's formula and the coproduct calculation of
Section~\ref{sec:FH},
\begin{align}
 \frac{|C_\alpha|}{|C_n|}N(i_1,\ldots,i_q)
 &=\left\langle e_{q-1}c_{\bar\alpha},g_{n-1}\right\rangle \notag\\
 &=\frac1n
   \left\langle e_{q-1},h_{q-1}(nX)\right\rangle
   \left\langle c_{\bar\alpha},h_{n-q}(nX)\right\rangle \notag\\
 &=\frac1n e_{q-1}(n)\frac nq
   \left\langle c_{\bar\alpha},g_{n-q}^{(q)}\right\rangle \notag\\
 &=\frac1q\binom n{q-1}m_{\bar\alpha}(q).
 \label{eq:connected-top-algebraic}
\end{align}
Here \(m_\nu(q)=m_\nu(1^q)\), and
\(g_d^{(q)}=q(d+q)^{-1}h_d((d+q)X)\), as in
\eqref{eq:Abel-multiplicity-coefficient}.  Since
\(\ell(\bar\alpha)=q-a_1\),
\[
 m_{\bar\alpha}(q)
 =\frac{(q-a_1)!}{a_2!a_3!\cdots}
   \binom q{q-a_1}.
\]
Substitution in \eqref{eq:connected-top-algebraic} gives
\[
 \left\langle e_{q-1}c_{\bar\alpha},g_{n-1}\right\rangle
 =\frac{n!}{(n-q+1)!a_1!a_2!\cdots}
 =\frac{i_1\cdots i_q}{(n-q+1)!}|C_\alpha|.
\]
Finally \(|C_n|=(n-1)!\), so multiplication by
\(|C_n|/|C_\alpha|\) gives
\(N(i_1,\ldots,i_q)=(\prod_ai_a)(n-1)_{q-2}\).
\end{proof}

For \(q=2\), the formula reduces to \(i_1i_2\).  For \(q=3\), it is
\(i_1i_2i_3(n-1)\), the coefficient occurring in the first term of
\(\nabla_{e_2}\). 

\begin{proposition}[Multiplication by a power sum of contents]
\label{prop:power-content-on-power-sums}
Let \(\lambda\vdash n\).  If \([p_k(\Xi_n)]_{k}\) denotes the
principal defect-\(k\) component of \(p_k(\Xi_n)\), then
\begin{align}
 [p_k(\Xi_n)]_k\smile P_\lambda^{(n)}
 &=\operatorname{ev}_n(p_kc_{\bar\lambda}) \notag\\
 &=\sum_{\mu\vdash n}
   \left\langle p_kc_{\bar\lambda},g_{\bar\mu}\right\rangle
   P_\mu^{(n)}.
 \label{eq:power-content-scalar-product}
\end{align}
The scalar product in this formula is explicitly
\begin{equation}
 \left\langle p_kc_{\bar\lambda},g_{\bar\mu}\right\rangle
 =\frac{z_\mu}{z_\lambda}
 \sum_{\substack{I\subseteq[\ell(\lambda)],\ |I|=k+1\\
                   \lambda_{I,\{I\}}=\mu}}
 k!\prod_{a\in I}\lambda_a.
 \label{eq:power-content-coefficient-pairing}
\end{equation}
Consequently, on Nakajima vectors,
\[
 [p_k(\Xi_n)]_k\smile p_\lambda
 =\sum_{\substack{I\subseteq[\ell(\lambda)]\\|I|=k+1}}
   k!\left(\prod_{a\in I}\lambda_a\right)
   p_{\lambda_{I,\{I\}}}.
 \label{eq:power-content-action-p}
\]
Thus,we recover the normally ordered differential operator \eqref{eq:direct-nabla-power-sum} 
\[
 \nabla_{p_k}
 =\frac1{k+1}\sum_{i_1,\ldots,i_{k+1}\geq1}
 \left(\prod_{a=1}^{k+1}i_a\right)
 p_S
 \prod_{a=1}^{k+1}\frac{\partial}{\partial p_{i_a}},
 \quad S=\sum_ai_a.
 \label{eq:power-content-normal-order}
\]
\end{proposition}

\begin{proof}
Proposition~\ref{prop:JM-principal-symbol} gives
\([p_k(\Xi_n)]_k=\operatorname{ev}_n(p_k)\).  Since
\(\operatorname{ev}_n\) is an algebra morphism,
\[
 [p_k(\Xi_n)]_k\smile P_\lambda^{(n)}
 =\operatorname{ev}_n(p_k)\smile
  \operatorname{ev}_n(c_{\bar\lambda})
 =\operatorname{ev}_n(p_kc_{\bar\lambda}).
\]
Expanding in the basis \((c_{\bar\mu})\), dual to
\((g_{\bar\mu})\), gives the second line of
\eqref{eq:power-content-scalar-product}.

We now apply Proposition~\ref{prop:one-part-class-product} to
\(c_kc_{\bar\lambda}\) and verify explicitly that it gives
\eqref{eq:power-content-coefficient-pairing}.  Let
\(\delta\subseteq\bar\lambda\), and put
\[
 r=\ell(\delta),\qquad s=k+1-r,\qquad
 b=k+|\delta|,\qquad
 \bar\mu=(\bar\lambda\setminus\delta)\sqcup(b).
\]
If \(M=m_b(\bar\mu)\), the coefficient supplied by
\eqref{eq:one-part-class-pairing} is
\begin{equation}
 M\frac{(b+1)k!}{s!\operatorname{Aut}(\delta)}.
 \label{eq:stable-one-part-coefficient-specialized}
\end{equation}

On the other hand, let \(f=m_1(\lambda)\).  A labelled subset
\(I\subseteq[\ell(\lambda)]\) corresponding to \(\delta\) contains
the nontrivial cycles whose reduced parts form \(\delta\), together
with \(s\) fixed points.  The number of such subsets is
\[
 \binom fs
 \prod_{j\geq1}\binom{m_j(\bar\lambda)}{m_j(\delta)},
\]
and each contributes
\[
 k!\prod_{j\geq1}(j+1)^{m_j(\delta)}
\]
to the sum in
\eqref{eq:power-content-coefficient-pairing}.  Using
\[
 z_\lambda
 =f!\prod_{j\geq1}(j+1)^{m_j(\bar\lambda)}
                m_j(\bar\lambda)!,
\]
and the analogous expression for \(z_\mu\), direct cancellation gives
\begin{align}
 \frac{z_\mu}{z_\lambda}
 \binom fs
 \prod_{j\geq1}\binom{m_j(\bar\lambda)}{m_j(\delta)}
 k!\prod_{j\geq1}(j+1)^{m_j(\delta)}
 =M\frac{(b+1)k!}{s!\operatorname{Aut}(\delta)}.
 \label{eq:stable-fixed-weight-compatibility}
\end{align}
This is exactly
\eqref{eq:stable-one-part-coefficient-specialized}.  Grouping the
labelled subsets \(I\) according to their reduced subpartition
\(\delta\) proves
\eqref{eq:power-content-coefficient-pairing}, including the cases in
which some of the selected cycles are fixed points.
Finally, multiply
\eqref{eq:power-content-scalar-product} by \(z_\lambda\) and use
\(p_\mu=z_\mu P_\mu^{(n)}\); the factors \(z_\mu/z_\lambda\)
cancel and give \eqref{eq:power-content-action-p}.

The derivatives in
\eqref{eq:power-content-normal-order} select an ordered list of
\(k+1\) labelled factors of \(p_\lambda\).  Each subset occurs
\((k+1)!\) times in the ordered sum, and the coefficient \(1/(k+1)\)
therefore leaves the factor \(k!\) in
\eqref{eq:power-content-action-p}.
\end{proof}

\begin{theorem}[Multiplication by an elementary function of contents]
\label{thm:elementary-content-on-power-sums}
For every \(k\geq1\), one has first the class-basis identity
\begin{align}
 e_k(\Xi_n)\smile P_\lambda^{(n)}
 &=\operatorname{ev}_n(e_kc_{\bar\lambda}) \notag\\
 &=\sum_{\mu\vdash n}
   \left\langle e_kc_{\bar\lambda},g_{\bar\mu}\right\rangle
   P_\mu^{(n)},
 \label{eq:elementary-content-scalar-product}
\end{align}
where
\begin{align}
 \left\langle e_kc_{\bar\lambda},g_{\bar\mu}\right\rangle
 ={}&\frac{z_\mu}{z_\lambda}
 \sum_{r=k+1}^{2k}
 \sum_{\substack{I\subseteq[\ell(\lambda)],\ |I|=r}}
 \sum_{\substack{\pi\in\Pi(I),\ |\pi|=r-k,\ |B|\geq2\\
                   \lambda_{I,\pi}=\mu}}
 \prod_{B\in\pi}
 \left[
   \left(\prod_{a\in B}\lambda_a\right)
   (\lambda_B-1)_{|B|-2}
 \right].
 \label{eq:elementary-content-coefficient-pairing}
\end{align}
Equivalently, on Nakajima vectors,
\begin{align}
 e_k(\Xi_n)\smile p_\lambda
 ={}&\sum_{r=k+1}^{2k}
 \sum_{\substack{I\subseteq[\ell(\lambda)]\\|I|=r}}
 \sum_{\substack{\pi\in\Pi(I)\\|\pi|=r-k\\|B|\geq2}}
 \prod_{B\in\pi}
 \left[
   \left(\prod_{a\in B}\lambda_a\right)
   (\lambda_B-1)_{|B|-2}
 \right]
 p_{\lambda_{I,\pi}}.
 \label{eq:elementary-content-action-p}
\end{align}
We recover the corresponding normally ordered operator\eqref{eq:direct-normal-nabla-elementary}, 
with \(S_B=\sum_{a\in B}i_a\),
\[
 \nabla_{e_k}
 =\sum_{r=k+1}^{2k}\frac1{r!}
 \sum_{i_1,\ldots,i_r\geq1}\left(\prod_{a=1}^r i_a\right)
 \sum_{\pi\in\Pi_{r,k}}
 \left(\prod_{B\in\pi}(S_B-1)_{|B|-2}p_{S_B}\right)
 \prod_{a=1}^r\partial_{p_{i_a}}.
\]
Here \((x)_m=x(x-1)\cdots(x-m+1)\), with \((x)_0=1\).
\end{theorem}

\begin{proof}
Jucys' identity gives
\(e_k(\Xi_n)=\operatorname{ev}_n(e_k)\), with no lower-defect terms.
Therefore
\[
 e_k(\Xi_n)\smile P_\lambda^{(n)}
 =\operatorname{ev}_n(e_k)\smile
  \operatorname{ev}_n(c_{\bar\lambda})
 =\operatorname{ev}_n(e_kc_{\bar\lambda}).
\]
Expansion in the dual bases \((c_{\bar\mu})\) and
\((g_{\bar\mu})\) gives
\eqref{eq:elementary-content-scalar-product}.

Apply Proposition~\ref{prop:elementary-class-Pieri} to
\(\mu=\bar\lambda\).  The ordered decomposition in
\eqref{eq:elementary-class-Pieri} distributes the reduced input parts
among the indexed output parts.  To translate this allocation formula
into full cycle lengths, it is enough to examine one output cycle.

Suppose that a block \(B\) contains \(q\) input cycles of lengths
\(i_1,\ldots,i_q\), and set \(S_B=i_1+\cdots+i_q\).  The corresponding
output is one cycle of length \(S_B\), hence the relevant one-factor
coefficient in \eqref{eq:single-g-negative-shift-expanded} is
\begin{equation}\label{eq:one-output-translation-coefficient}
 \left\langle e_{q-1}c_{\bar\alpha_B},g_{S_B-1}\right\rangle
 =\frac1q\binom{S_B}{q-1}
    m_{\bar\alpha_B}(q),
\end{equation}
where
\(\alpha_B=(i_a:a\in B)\) and zeros are omitted from
\(\bar\alpha_B=(i_a-1:a\in B)\).  Direct substitution of
\(\mathfrak m_{\bar\alpha_B}(q)\) gives the local simplification
\begin{equation}\label{eq:translation-block-simplification}
 \frac1q\binom{S_B}{q-1}
    m_{\bar\alpha_B}(q)
 =\frac{S_B}{z_{\alpha_B}}
   \left(\prod_{a\in B}i_a\right)
   (S_B-1)_{q-2}.
\end{equation}
The prefactor is
\(S_B/z_{\alpha_B}=z_{(S_B)}/z_{\alpha_B}\): it is exactly the
change from the input class-sum normalization to the output class-sum
normalization.  Thus, after passage to labelled Nakajima cycles, the
contribution of the block is simply
\begin{equation}\label{eq:translation-labelled-block-weight}
 \left(\prod_{a\in B}i_a\right)(S_B-1)_{|B|-2}.
\end{equation}

For several output cycles, the product in
\eqref{eq:elementary-class-Pieri} says that the input cycles are
partitioned into blocks, one for each nontrivial output cycle.  Let
\(I\) be the set of input cycles which are changed and let \(\pi\) be
its block partition.  Formula
\eqref{eq:translation-labelled-block-weight} multiplies over the blocks.
Moreover,
\[
 k=\sum_{B\in\pi}(|B|-1)=|I|-|\pi|.
\]
Writing \(r=|I|\) gives \(|\pi|=r-k\); since every changed block has
at least two elements, \(k+1\leq r\leq2k\).  Restoring the class-sum
normalizations globally gives the factor \(z_\mu/z_\lambda\), and
hence exactly \eqref{eq:elementary-content-coefficient-pairing}.

Multiplication by \(z_\lambda\), followed by
\(z_\mu P_\mu^{(n)}=p_\mu\), cancels the ratio of the \(z\)'s and
gives \eqref{eq:elementary-content-action-p}.

This independently recovers the differential formula.  Expand the action on
\(p_\lambda\).  The derivatives select an ordered list of \(r\)
labelled factors; the factor \(1/r!\) replaces it by a subset \(I\).
The set partition of these indices is precisely \(\pi\), and the
creation factor attached to a block is \(p_{S_B}\).  The resulting
formula is therefore exactly the displayed normally ordered operator.
\end{proof}

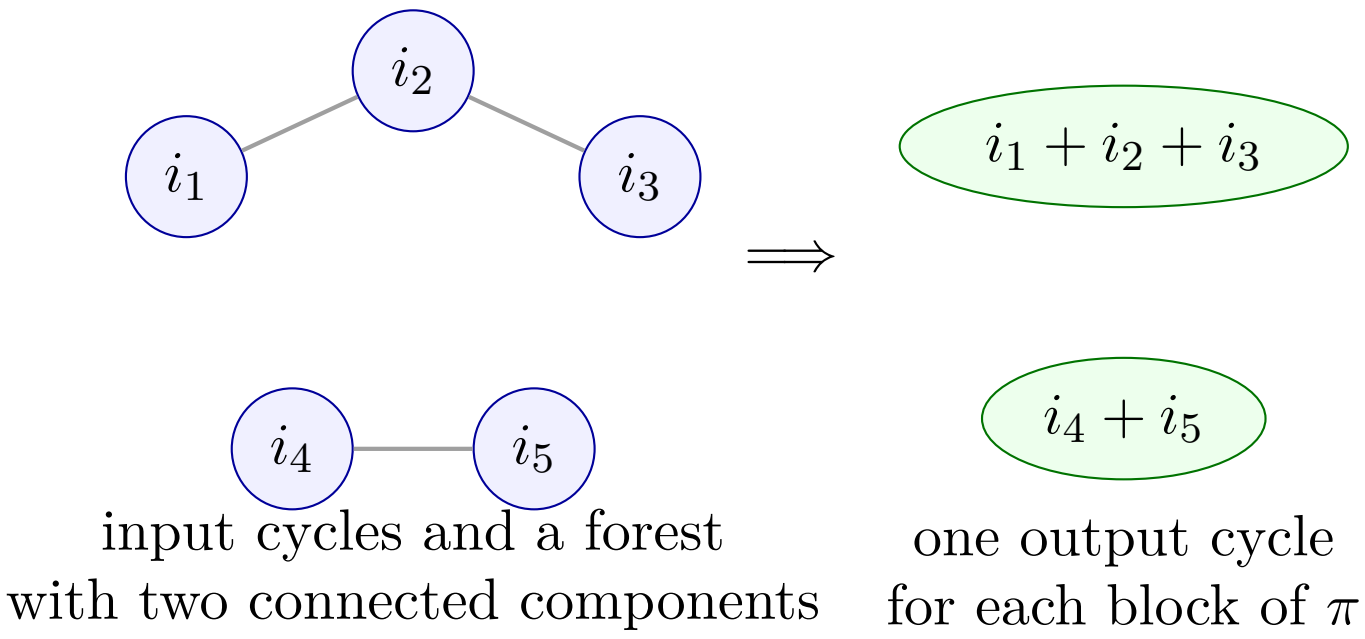
\begin{figure}[ht]
\centering
\begin{tikzpicture}[
 input/.style={circle,draw=blue!60!black,fill=blue!6,minimum size=8mm},
 output/.style={ellipse,draw=green!45!black,fill=green!7,minimum height=8mm},
 edge/.style={thick,gray!75}
]
 \node[input] (a1) at (0,1.3) {$i_1$};
 \node[input] (a2) at (1.5,2.0) {$i_2$};
 \node[input] (a3) at (3.0,1.3) {$i_3$};
 \draw[edge] (a1)--(a2)--(a3);
 \node[input] (a4) at (0.7,-0.5) {$i_4$};
 \node[input] (a5) at (2.3,-0.5) {$i_5$};
 \draw[edge] (a4)--(a5);
 \node at (4.0,0.75) {$\Longrightarrow$};
 \node[output] at (6.2,1.5) {$i_1+i_2+i_3$};
 \node[output] at (6.2,-0.3) {$i_4+i_5$};
 \node[align=center] at (1.5,-1.3)
   {input cycles and a forest\\with two connected components};
 \node[align=center] at (6.2,-1.3)
   {one output cycle\\for each block of $\pi$};
\end{tikzpicture}
\caption{A forest term in the stable Chern operator.  The component
partition is \(\pi=\{\{1,2,3\},\{4,5\}\}\), and the defect added is the
number of forest edges.}
\label{fig:forest}
\end{figure}

Formula~\eqref{eq:elementary-content-action-p} admits the following
visual mnemonic.  Figure~\ref{fig:forest}
illustrates the summand with
\(r=5\), \(k=3\), and
\(\pi=\{\{1,2,3\},\{4,5\}\}\).  The first component requires two joins
and produces \(p_{i_1+i_2+i_3}\); the second requires one join and
produces \(p_{i_4+i_5}\).  Thus the number of edges is
\((3-1)+(2-1)=3=k\).  Connectedness produces one output cycle per block,
whereas the absence of a graph cycle is exactly the equality case for
the defect.

The first operator is the join half of Goulden's operator:
\[
 \nabla_{e_1}
 =\frac12\sum_{i,j\geq1}ij p_{i+j}
 \frac{\partial^2}{\partial p_i\partial p_j}.
\]
It joins two cycles and increases the defect by one.  The cut half lowers
the defect and therefore disappears in the associated graded algebra.

For the next two classes one obtains from
Subsection~\ref{sec:normal}
\[
\begin{aligned}
 \nabla_{e_2}
={}&\frac16\sum_{i,j,k\geq1}ijk(i+j+k-1)p_{i+j+k}
 \partial_i\partial_j\partial_k\\
 &+\frac18\sum_{i,j,k,l\geq1}ijkl\,p_{i+j}p_{k+l}
 \partial_i\partial_j\partial_k\partial_l,
\end{aligned}
\]
and
\[
\begin{aligned}
 \nabla_{e_3}
={}&\frac1{24}\sum_{i,j,k,l\geq1}
 ijkl(S-1)(S-2)p_S\partial_i\partial_j\partial_k\partial_l\\
 &+\frac1{12}\sum_{i,j,k,l,m\geq1}
 ijklm(i+j+k-1)p_{i+j+k}p_{l+m}
 \partial_i\partial_j\partial_k\partial_l\partial_m\\
 &+\frac1{48}\sum_{i,j,k,l,m,r\geq1}
 ijklmr\,p_{i+j}p_{k+l}p_{m+r}
 \partial_i\partial_j\partial_k\partial_l\partial_m\partial_r,
\end{aligned}
\]
where \(\partial_i=\partial/\partial p_i\) and \(S=i+j+k+l\).

Here is a numerical example in which both kinds of terms in
\(\nabla_{e_2}\) occur.  Apply it to four distinct input cycles of
lengths \(2,3,4,5\).  A block of size three contributes
\(\prod_{a\in B}i_a(S_B-1)\), leaving the fourth cycle unchanged:
\[
 \begin{array}{c|c}
 B&\text{contribution}\\ \hline
 \{2,3,4\}&2\cdot3\cdot4\cdot8\,p_9p_5=192p_5p_9\\
 \{2,3,5\}&2\cdot3\cdot5\cdot9\,p_{10}p_4=270p_4p_{10}\\
 \{2,4,5\}&2\cdot4\cdot5\cdot10\,p_{11}p_3=400p_3p_{11}\\
 \{3,4,5\}&3\cdot4\cdot5\cdot11\,p_{12}p_2=660p_2p_{12}.
 \end{array}
\]
There are also the three partitions of the four cycles into two pairs.
Each has weight \(2\cdot3\cdot4\cdot5=120\), and gives respectively
\(p_5p_9\), \(p_6p_8\), and \(p_7^2\).  Therefore
\begin{align}
 \nabla_{e_2}(p_2p_3p_4p_5)
 ={}&312p_5p_9+270p_4p_{10}+400p_3p_{11}+660p_2p_{12}\notag\\
 &+120p_6p_8+120p_7^2.
 \label{eq:e2-four-distinct-cycles-example}
\end{align}
The coefficient \(312=192+120\) records the two different forests
having output cycle lengths \(5\) and \(9\): a connected three-vertex
component with one untouched cycle, or two components of size two.
The same answer follows from Newton's formula
\(\nabla_{e_2}=\tfrac12(P_1^2-P_2)\), but only after normally ordering
the composition \(P_1^2\).

It is important not to confuse this Nakajima coefficient with the
coefficient in the stable class basis.  The full input and output cycle
types are
\[
 \lambda=(5,4,3,2),\qquad \mu=(9,5),
\]
so their reduced types are respectively \((4,3,2,1)\) and \((8,4)\).
Formula \eqref{eq:elementary-content-coefficient-pairing} gives
\[
 [c_{84}]\,e_2c_{4321}
 =\left\langle e_2c_{4321},g_{84}\right\rangle
 =\frac{z_{(9,5)}}{z_{(5,4,3,2)}}
   [p_5p_9],\nabla_{e_2}(p_2p_3p_4p_5).
\]
Since
\[
 z_{(5,4,3,2)}=5\cdot4\cdot3\cdot2=120,
 \qquad z_{(9,5)}=9\cdot5=45,
\]
we recover
\begin{equation}\label{eq:e2-class-versus-Nakajima-example}
 [c_{84}]\,e_2c_{4321}
 =\frac{45}{120}\,312=117.
\end{equation}
The two forest contributions become
\[
 192\frac{45}{120}=72,
 \qquad
 120\frac{45}{120}=45,
\]
so that the class coefficient decomposes as \(117=72+45\).
The complete result in weight 12 for $\Sn_{14}$ is
$$e_2 c_{4321}=  132c_{11,1}+110 c_{10,2}+90 c_{9,3}+117 c_{8,4}+ 48 c_{7,5} + 98 c_{6,6}.$$

\subsection{Geometric Chern characters}

Every normally ordered summand in \(\nabla_f\) has the same Fock
weight before and after its application.  Hence \(\nabla_f\) preserves
each \(\Sym_n\), and the fixed-weight cup-product operators are simply
its homogeneous restrictions.

Let \(x_1,\ldots,x_n\) be the formal Chern roots of
\(\mathcal O^{[n]}\).  Then
\[
 c_k(\mathcal O^{[n]})=e_k(x_1,\ldots,x_n),
 \qquad
 \operatorname{ch}_d(\mathcal O^{[n]})
 =\frac1{d!}\sum_i x_i^d.
\]
Our algebraic alphabet corresponds to the roots \(-x_i\), since
\(e_k\) represents \((-1)^kc_k(\mathcal O^{[n]})\).  Consequently cup
multiplication by the degree-\(d\) Chern character is
\[
 M_{\operatorname{ch}_d(\mathcal O^{[n]})}
 =\left.\frac{(-1)^d}{d!}\nabla_{p_d}\right|_{\Sym_n}
 .
\]
Using the power-sum join formula, this becomes
\[
 M_{\operatorname{ch}_d(\mathcal O^{[n]})}
 =\left.\frac{(-1)^d}{(d+1)!}
 \sum_{i_0,\ldots,i_d\geq1}
 \left(\prod_{a=0}^di_a\right)
 p_{i_0+\cdots+i_d}
 \prod_{a=0}^d\partial_{p_{i_a}}
 \right|_{\Sym_n}.
\]
This is exactly Lehn's Chern-character operator
\cite[Theorem~4.10]{LehnChern}, restated as Theorem~4.1 of
\cite{LehnSorger}.
The composition exponential reflects the additivity of Chern
characters, while its normal reordering produces the connected forest
expansion of the total Chern class.

The equivariant refinement, in which the roots themselves become the
Jucys--Murphy contents, is recalled in
Subsection~\ref{subsec:equivariant-content-Chern}.

\subsection{Action on rational stable series and normalization}
\label{subsec:rational-stable-series}

The operators \(\nabla_f\) act not only on polynomials but also
on the localization and completion in which the rational stable series
of \cite{LascouxThibon} live.  We use the two normalizations
\(\widehat p_\mu\) and \(\widehat C_\mu\) defined in
\eqref{eq:hat-p-mu-recall} and \eqref{eq:hat-C-mu-recall}.  Their
weight-\(n\) components and their relation to the Frobenius image of a
class sum were recorded in \eqref{eq:hat-p-component-recall}.  We now
compute the action of the top-defect operators on these series.

Write \(\bar\mu=(\mu_1-1,\ldots,\mu_{\ell(\mu)}-1)\) for the associated
reduced type.  If
\[
 c_\kappa c_{\bar\mu}
 =\sum_\nu a_{\kappa,\bar\mu}^{\bar\nu}c_{\bar\nu},
\]
then
\begin{equation}\label{eq:Delta-on-hat-C}
 \nabla_{c_\kappa}\widehat C_\mu
 =\sum_\nu a_{\kappa,\bar\mu}^{\bar\nu}\widehat C_\nu.
\end{equation}
Thus the coefficients in the \((\widehat C_\mu)\)-basis are precisely
the nonnegative integral top connection coefficients.  In the unscaled
\((\widehat p_\mu)\)-basis, however,
\begin{equation}\label{eq:Delta-on-hat-p}
 \nabla_{c_\kappa}\widehat p_\mu
 =\sum_\nu a_{\kappa,_bar\mu}^{\bar\nu}
 \frac{z_\mu}{z_\nu}\widehat p_\nu.
\end{equation}
These coefficients remain nonnegative, but they need not be integers.
This distinction is already visible for the transposition operator
\(\nabla_{c_1}=\nabla_{e_1}\).  With
\(D=1-p_1\),
\[
 \widehat C_\varnothing=D^{-1},\qquad
 \widehat C_{(2)}=p_2D^{-3},\qquad
 \widehat C_{(3)}=2p_3D^{-4},\qquad
 \widehat C_{(2,2)}=3p_2^2D^{-5},
\]
and direct differentiation gives
\begin{align}
 \nabla_{c_1}\widehat C_\varnothing
  &=\widehat C_{(2)},\label{eq:hat-example-vacuum}\\
 \nabla_{c_1}\widehat C_{(2)}
  &=3\widehat C_{(3)}+2\widehat C_{(2,2)}.
  \label{eq:hat-example-two}
\end{align}
By contrast,
\[
 \nabla_{c_1}\widehat p_\varnothing
 =\frac12\widehat p_{(2)},
 \qquad
 \nabla_{c_1}\widehat p_{(2)}
 =2\widehat p_{(3)}+\frac12\widehat p_{(2,2)}.
\]
The denominators are entirely due to the change from class sums to the
\(z_\mu\)-multiple normalization.

\subsection{Defect symbols and the classical Block algebra}
\label{sec:Wsymbols}

The operators \(\nabla_{p_d}\) are not themselves modes of
\(\W_{1+\infty}\).  Their commutators with the Heisenberg generators
nevertheless close on a familiar Lie algebra.

Let \(\widehat{\mathscr D}\) denote the completed algebra of
weight-preserving differential operators on \(\Sym\).  A normally
ordered monomial
\[
 p_{s_1}\cdots p_{s_a}
 \frac{\partial^b}{\partial p_{i_1}\cdots\partial p_{i_b}},
 \qquad \sum_us_u=\sum_vi_v,
\]
replaces \(b\) input cycles by \(a\) output cycles.  It therefore raises
the defect \(|\lambda|-\ell(\lambda)\) by
\[
 b-a.
\]
This defines an increasing filtration \(F_\bullet\widehat{\mathscr D}\):
an operator belongs to \(F_d\) if it raises the defect by at most \(d\).
Write \(\sigma_d(A)\) for the degree-\(d\) symbol of
\(A\in F_d\).

Let \(\mathscr P_d\) be the simultaneous content operator of
\cite{LascouxThibon} which represents multiplication by $p_d(\Xi)$. 
We have already seen that
\[
 \sigma_d(\mathscr P_d)
 =\nabla_{p_d}.
\]

Put
\begin{equation}\label{eq:Heisenberg-modes-for-Block}
 a_{-m}=p_m,
 \qquad
 a_m=m\frac{\partial}{\partial p_m}
 \qquad(m\geq1),
\end{equation}
so that \([a_m,a_{-n}]=m\delta_{mn}\).  Formula
\eqref{eq:direct-nabla-power-sum} becomes
\begin{equation}\label{eq:nabla-p-as-Block-zero-mode}
 \nabla_{p_d}
 =\frac1{d+1}
 \sum_{i_0,\ldots,i_d\geq1}
 a_{-(i_0+\cdots+i_d)}a_{i_0}\cdots a_{i_d}.
\end{equation}
For \(r,m\geq0\), with \((r,m)\ne(0,0)\), define
\begin{equation}\label{eq:positive-Block-operator}
 \mathsf B_r(m)
 :=\sum_{i_1,\ldots,i_r\geq1}
 a_{-(m+i_1+\cdots+i_r)}a_{i_1}\cdots a_{i_r},
\end{equation}
where the empty-sum convention gives
\(\mathsf B_0(m)=a_{-m}\) for \(m\geq1\).  Thus
\begin{equation}\label{eq:nabla-p-Block-mode}
 \nabla_{p_d}=\frac1{d+1}\mathsf B_{d+1}(0).
\end{equation}

\begin{theorem}[Positive Block relations]
\label{thm:positive-Block-relations}
For \(r,s,m,n\geq0\), whenever all the displayed operators are
defined,
\begin{equation}\label{eq:positive-Block-bracket}
 [\mathsf B_r(m),\mathsf B_s(n)]
 =(rn-sm)\mathsf B_{r+s-1}(m+n).
\end{equation}
In particular,
\begin{align}
 [\nabla_{p_d},a_{-m}]&=m\mathsf B_d(m),
 \label{eq:nabla-p-negative-Heisenberg-bracket}\\
 [\nabla_{p_d},a_m]
 &=-\frac{m}{d+1}
 \sum_{\substack{i_0+\cdots+i_d=m\\i_j\geq1}}
 a_{i_0}\cdots a_{i_d}.
 \label{eq:nabla-p-positive-Heisenberg-bracket}
\end{align}
The last sum is empty when \(m\leq d\); in particular
\([\nabla_{p_d},a_1]=0\) for \(d\geq1\).
\end{theorem}

\begin{proof}
The two Heisenberg commutators follow directly from
\eqref{eq:nabla-p-as-Block-zero-mode}.  In the first one, any of the
\(d+1\) annihilators may contract with \(a_{-m}\); its commutator is
\(m\), and the number of choices cancels the denominator \(d+1\).  In
the second one, \(a_m\) can contract only with the unique creator, and
the contraction forces \(i_0+\cdots+i_d=m\).

When \(r=0\) or \(s=0\), formula
\eqref{eq:positive-Block-bracket} is the first Heisenberg contraction
just computed.  Assume therefore that \(r,s\geq1\).  We prove the
formula by the same calculation.  In
the product \(\mathsf B_r(m)\mathsf B_s(n)\), the terms without a
contraction cancel against those in the reverse product.  There can be
only one contraction, since each factor contains only one creator.
After it, one creator and \(r+s-1\) annihilators remain.

Fix their indices \(j_1,\ldots,j_{r+s-1}\).  If
\(A\subseteq\{1,\ldots,r+s-1\}\) records the \(s\) annihilators
originally belonging to the second factor, contractions in the first
direction contribute
\[
 \sum_{|A|=s}\left(n+\sum_{i\in A}j_i\right).
\]
The reverse contractions give the analogous sum over subsets of size
\(r\), with \(n\) replaced by \(m\).  The coefficients of
\(j_1+\cdots+j_{r+s-1}\) cancel because
\[
 \binom{r+s-2}{s-1}=\binom{r+s-2}{r-1}.
\]
Taking account of the orderings of the annihilators leaves the
coefficient \(rn-sm\), proving
\eqref{eq:positive-Block-bracket}.
\end{proof}

For example,
\begin{align*}
 \mathsf B_1(m)
 &=\sum_{i\geq1}i p_{m+i}\frac{\partial}{\partial p_i},\\
 [\mathsf B_1(m),\mathsf B_1(n)]
 &=(n-m)\mathsf B_1(m+n),\\
 [\mathsf B_1(m),\mathsf B_2(n)]
 &=(n-2m)\mathsf B_2(m+n).
\end{align*}
Thus the \(\mathsf B_1(m)\) form the positive Witt algebra.  More
generally, the Poisson algebra with basis \(x^m\xi^r\) and bracket
\begin{equation}\label{eq:classical-Block-Poisson-bracket}
 \{x^m\xi^r,x^n\xi^s\}
 =(rn-sm)x^{m+n}\xi^{r+s-1}
\end{equation}
is the classical Block algebra, also denoted
\(w_{1+\infty}^{\mathrm{cl}}\).  The assignment
\begin{equation}\label{eq:Block-representation}
 x^m\xi^r\longmapsto\mathsf B_r(m)
\end{equation}
therefore realizes its positive part on \(\Sym\).  Equation
\eqref{eq:nabla-p-Block-mode} says that the commuting operators
\(\nabla_{p_d}\) are precisely its zero modes.  Their commutativity is
also immediate from \eqref{eq:positive-Block-bracket}.

This is the shadow of the
\(\W_{1+\infty}\) structure on the stable cohomological operators.  
A quantum \(\W_{1+\infty}\) mode has,
after bosonization, terms with several possible numbers of creators.
The operator \(\mathsf B_r(m)\) retains only the term with one creator
and \(r\) annihilators.  Multiple contractions, lower-defect terms and
the central extension disappear in the associated graded; the quantum
commutator becomes the Poisson bracket
\eqref{eq:classical-Block-Poisson-bracket}.  Thus the algebra above is
the positive classical, or dispersionless, symbol algebra of the
corresponding \(\W_{1+\infty}\) action.

The same observation can be expressed in Yangian language.  The
algebra \(\mathrm{SH}^c\) of Schiffmann and Vasserot is a deformation
acting on the equivariant cohomology of Hilbert schemes and, at level
one, recovers the relevant \(\W_{1+\infty}\) action
\cite{SchiffmannVasserot}.  Its top-defect symbol gives the positive
Block algebra above.  This is a triangular contraction, not the whole
affine Yangian: equation
\eqref{eq:nabla-p-positive-Heisenberg-bracket} shows that the elementary
lowering generator \(a_1\) disappears, whereas
\([\nabla_{p_d},a_{-1}]=\mathsf B_d(1)\) survives.  Restoring the
lower-defect terms through the Rees vertex restores the missing quantum
contractions.

\begin{corollary}
The associated-graded symbols of the content operators of
\cite{LascouxThibon}
generate all stable Farahat--Higman multiplication operators.  More
precisely, every \(\nabla_{c_\rho}\) is a polynomial in the symbols
\(\sigma_d(\mathscr P_d)\) inside
\(\operatorname{gr}_F\widehat{\mathscr D}\).
\end{corollary}

\subsection{Integral reconstruction}
\label{sec:integral-reconstruction}

The preceding sections give explicit operators for the elementary
functions and the one-part classes.  We now show that these suffice
integrally: every \(\nabla_{c_\rho}\) can be reconstructed recursively
as a polynomial in the stable Chern operators.

For a partition \(\pi\), define
\[
 b_\pi=c_{\bar\pi}e_{\ell(\pi)},
 \qquad
 \bar\pi=(\pi_1-1,\ldots,\pi_{\ell(\pi)}-1),
\]
with zero parts omitted.

\begin{theorem}[Ben Dali]
For every \(r\), the family
\[
 \{b_\pi:\pi\vdash r\}
\]
is a \(\Z\)-basis of the degree-\(r\) component of the graded
Farahat--Higman algebra \cite[Theorem~4.5]{BenDali}.
\end{theorem}

\begin{proof}
We give the block-triangular argument in our notation.  Fix a total
order \(\preceq\) on the partitions of \(r\) which refines dominance and
has the additional property
\[
 \ell(\lambda)<\ell(\mu)\quad\Longrightarrow\quad
 \mu\preceq\lambda.
\]
Use the dual order for row indices.  Two integral unitriangularities are
needed.  First, the classical transition from monomial to elementary
functions is upper unitriangular:
\[
 m_\mu=\sum_{\lambda\vdash r}U_{\lambda\mu}e_\lambda,
 \qquad U_{\mu'\!,\mu}=1.
\]
Second, the inverse Lagrange transform gives
 a lower unitriangular transition
\[
 c_\rho=\sum_{\mu\vdash r}L_{\mu\rho}m_\mu,
 \qquad L_{\rho\rho}=1.
\]
Indeed,
\[
L_{\mu\rho}=\<c_\rho,h_\mu\>=\<m_\rho,g_\mu^{(-1)}\>.
\]
Thus the matrix
\[
 M^{(r)}=UL=\bigl([e_\lambda]c_\rho\bigr)_{\lambda,\rho\vdash r}
\]
is integral and unimodular.  More is true.  If \(M^{(r,i)}\) is obtained
by retaining the rows with \(\lambda_1\leq i\) and the columns with
\(\ell(\rho)\leq i\), then the triangular shapes of \(U\) and \(L\)
give
\[
 M^{(r,i)}=U^{(r,i)}L^{(r,i)},
 \qquad \det M^{(r,i)}=1.
\]
Indeed, both restricted factors are square triangular matrices with
diagonal entries one.  This is the only point for which unimodularity of
the full matrix would not by itself suffice.

Let
\[
 N^{(r)}=\bigl([e_\lambda]b_\pi\bigr)_{\lambda,\pi\vdash r}.
\]
Put \(i=\ell(\pi)\).  Expanding \(c_{\bar\pi}\) in the elementary
basis and then multiplying by \(e_i\) gives
\[
 [e_\lambda]b_\pi=
 \begin{cases}
 [e_{\lambda\setminus(i)}]c_{\bar\pi},
   &\text{if }i\text{ is a part of }\lambda,\\
 0,&\text{otherwise},
 \end{cases}
\]
where \(\lambda\setminus(i)\) means that one part \(i\) is deleted.
In particular, a nonzero coefficient requires \(\lambda_1\geq i\).
Ordering the columns by \(\ell(\pi)\) and the rows by \(\lambda_1\)
therefore makes \(N^{(r)}\) block triangular.

Its diagonal block indexed by
\(\lambda_1=\ell(\pi)=i\) is, under the bijection
\[
 (\lambda,\pi)\longmapsto
 (\lambda\setminus(i),\pi-\mathbf1),
\]
exactly \(M^{(r-i,i)}\): the first partition has largest part at most
\(i\), and the second has length at most \(i\).  Hence every diagonal
block has determinant one, and therefore
\(\det N^{(r)}=1\).  The family \((b_\pi)_{\pi\vdash r}\) is thus a
\(\Z\)-basis.
\end{proof}

The operator consequence of the theorem is a recursive reconstruction:
if
\[
 c_\rho=\sum_{\pi\vdash r}R^{(r)}_{\rho\pi}
 c_{\bar\pi}e_{\ell(\pi)},
\]
then \(R^{(r)}_{\rho\pi}\in\Z\) and
\[
 \nabla_{c_\rho}
 =\sum_{\pi\vdash r}R^{(r)}_{\rho\pi}
 \nabla_{c_{\bar\pi}}
 \nabla_{e_{\ell(\pi)}}.
\]
Since \(|\pi-\mathbf1|<r\), this is a genuine induction on degree.

\subsubsection{The first reconstruction matrices}

The point of the basis \((b_\pi)\) is not merely integrality: its inverse
transition matrix turns the Chern operators into a reconstruction
algorithm.  In degree three, ordering partitions as
\((3),(21),(111)\), one has
\[
 \begin{pmatrix}b_3\\ b_{21}\\ b_{111}\end{pmatrix}
 =
 \begin{pmatrix}
 4&1&0\\
 6&4&3\\
 1&1&1
 \end{pmatrix}
 \begin{pmatrix}c_3\\c_{21}\\c_{111}\end{pmatrix},
 \qquad
 \begin{pmatrix}c_3\\c_{21}\\c_{111}\end{pmatrix}
 =
 \begin{pmatrix}
 1&-1&3\\
 -3&4&-12\\
 2&-3&10
 \end{pmatrix}
 \begin{pmatrix}b_3\\ b_{21}\\ b_{111}\end{pmatrix}.
\]
Here
\[
 b_3=c_2e_1,\qquad b_{21}=c_1e_2,
 \qquad b_{111}=e_3.
\]
Consequently,
\[
\begin{aligned}
 \nabla_{c_3}
 &=\nabla_{c_2}\nabla_{e_1}
   -\nabla_{c_1}\nabla_{e_2}
   +3\nabla_{e_3},\\
 \nabla_{c_{21}}
 &=-3\nabla_{c_2}\nabla_{e_1}
   +4\nabla_{c_1}\nabla_{e_2}
   -12\nabla_{e_3},\\
 \nabla_{c_{111}}
 &=2\nabla_{c_2}\nabla_{e_1}
   -3\nabla_{c_1}\nabla_{e_2}
   +10\nabla_{e_3}.
\end{aligned}
\]

In degree four, use the order
\((4),(31),(22),(211),(1111)\) for both rows and columns.  Exact
calculation gives
\[
Q^{(4)}=
\begin{pmatrix}
5&1&0&0&0\\
10&4&2&1&0\\
10&8&9&7&6\\
10&7&6&5&4\\
1&1&1&1&1
\end{pmatrix},
\qquad
(Q^{(4)})^{-1}=
\begin{pmatrix}
1&-1&0&1&-4\\
-4&5&0&-5&20\\
-2&3&1&-4&10\\
10&-15&-2&18&-60\\
-5&8&1&-10&35
\end{pmatrix}.
\]
For example, its first row gives
\[
 c_4=c_3e_1-c_2e_2+c_1e_3-4e_4.
\]
Since \(c_r=p_r\) for a one-part partition, this is Newton's identity.
More generally, the first row in degree \(r\) reads
\[
 c_r=\sum_{i=1}^{r-1}(-1)^{i-1}c_{r-i}e_i
       +(-1)^{r-1}r e_r.
\]
Thus the Ben Dali reconstruction simultaneously extends Newton's
recursion from one-part classes to all reduced cycle types.

\begin{theorem}[Chern reconstruction]
Every stable multiplication operator \(\nabla_{c_\rho}\) is an
integral polynomial in the Chern multiplication operators
\(\nabla_{e_1},\ldots,\nabla_{e_{|\rho|}}\).  Equivalently,
the latter generate the regular representation of the graded
Farahat--Higman algebra over \(\Z\).
\end{theorem}

\begin{proof}
The assertion is clear in degree zero.  Assume it in degrees smaller
than \(r\).  In the reconstruction formula for \(c_\rho\), every factor
\(c_{\pi-\mathbf1}\) has degree \(r-\ell(\pi)<r\), so its multiplication
operator is an integral polynomial in the Chern operators by induction.
The coefficients of \((Q^{(r)})^{-1}\) are integers because the Ben Dali
basis is unimodular.  Substitution proves the assertion in degree \(r\).
\end{proof}

\section{The tangent bundle}
\label{sec:tangent}
The preceding formalism applies just as directly to the tangent bundle
of the Hilbert scheme.  It explains in particular why Catalan and other combinatorial numbers
occur in Boissière's formulas for its characteristic classes.

\subsection{The geometric input}
The characteristic classes of the tangent bundle $TX_n$ of $X_n={\Hilb^n}({\mathbb C}^2)$
can be computed from those of its tautological bundle ${\mathcal O}{[n]}$, thanks to
the equality in $K$-theory
\begin{equation}
 [TX_n]=[{\mathcal O}^{[n]}]+[{\mathcal O}^{[n]\vee}]
 \qquad\text{in }K(X_n),
\end{equation}
We give a direct proof of this equality; it can of course be deduced from
Boissi\`ere's results, or from more general equivariant versions.
As a matter of fact, it admits a rather elementary proof using essentially
linear algebra. We include it for the sake of completeness.
\subsubsection{A finite-dimensional model.}
Let \(X_n=\Hilb^n(\A^2)\).  
Section~\ref{subsec:commuting-matrix-Hilbert} described \(X_n\) by
cyclic commuting triples \((X,Y,v)\).  For the tangent calculation it
is convenient to use the symmetric enlargement of that model.
Fix vector spaces \(V=\C^n\) and \(W=\C\).  An \emph{ADHM datum} is a
quadruple
\begin{equation}\label{eq:ADHM-datum}
 (X,Y,i,j)\in
 \End(V)\oplus\End(V)\oplus\Hom(W,V)\oplus\Hom(V,W)
\end{equation}
satisfying
\begin{equation}\label{eq:ADHM-equation}
 [X,Y]+ij=0,\qquad [X,Y]=XY-YX.
\end{equation}
Since \(W\) is one-dimensional, \(i\) may be viewed as a vector of
\(V\), and \(j\) as a linear form on \(V\).  The datum is
\emph{stable} when no proper subspace of \(V\) contains \(i(W)\) and is
stable under both \(X\) and \(Y\).  Equivalently, \(i(1)\) is cyclic:
\begin{equation}\label{eq:ADHM-cyclic}
 V=\operatorname{span}\{P(X,Y)i(1):
                  P\in\C\langle x,y\rangle\}.
\end{equation}

The group \(G=GL(V)\) acts by change of basis,
\[
 g\cdot(X,Y,i,j)
 =(gXg^{-1},gYg^{-1},gi,jg^{-1}),
\]
and the rank-one ADHM description is
\begin{equation}\label{eq:ADHM-Hilbert-quotient}
 X_n\simeq
 \{(X,Y,i,j):[X,Y]+ij=0,\ \text{stable}\}/G
 \qquad\text{\cite[Chapter~2]{Nakajima}}.
\end{equation}
Here is the relation with ideals.  If
\(I\subset\C[x,y]\) has colength \(n\), take
\[
 V_I=\C[x,y]/I,\qquad
 X(f)=xf,\quad Y(f)=yf,\quad i(1)=1\bmod I,\quad j=0.
\]
Then \(X,Y\) commute and \(i(1)\) is cyclic.  Conversely, the quotient
in \eqref{eq:ADHM-Hilbert-quotient} recovers the same length-\(n\)
subscheme.  The auxiliary variable \(j\) gives a symmetric presentation
of the equations and their relations.

Let \(\mathcal P\) be the space of stable solutions of
\eqref{eq:ADHM-equation}.  Its quotient map
\(\mathcal P\to X_n\) is a principal \(G\)-bundle.  The vector bundle
associated with the defining \(G\)-module \(V\) is
\[
 \mathcal P\times_GV={\mathcal O}^{[n]}.
\]
Indeed, its fibre at \(I\) is \(V_I=\C[x,y]/I\), the fibre of the
tautological bundle.  The bundles associated with \(V^\vee\) and
\(\End(V)\) are therefore \({\mathcal O}^{[n]\vee}\) and
\(\End({\mathcal O}^{[n]})={\mathcal O}^{[n]\vee}\otimes{\mathcal O}^{[n]}\).

\subsubsection{The tangent complex.}
An infinitesimal change of basis \(a\in\End(V)\) gives
\[
 d_0(a)=([a,X],[a,Y],ai,-ja).
\]
An arbitrary infinitesimal deformation is a quadruple
\((\dot X,\dot Y,\dot i,\dot j)\).  Differentiating
\eqref{eq:ADHM-equation} gives
\[
 d_1(\dot X,\dot Y,\dot i,\dot j)
 =[\dot X,Y]+[X,\dot Y]+\dot i\,j+i\,\dot j.
\]
Introduce the polynomial map
\[
 \mu:\End(V)^{\oplus2}\oplus V\oplus V^\vee
       \longrightarrow\End(V),
 \qquad
 \mu(X,Y,i,j)=[X,Y]+ij.
\]
The stable ADHM space before quotienting is
\(\mu^{-1}(0)^{\mathrm{st}}\).  Since its ambient space is a vector
space, the differential of \(\mu\) at
\(q=(X,Y,i,j)\) is precisely \(d_1\).  We shall verify below that
\(d_1\) is surjective.  It follows that \(0\) is a regular value along
the stable locus and hence
\[
 T_q\mu^{-1}(0)^{\mathrm{st}}=\ker d_1.
\]
On the other hand, \(d_0\) is the differential at the identity of the
\(GL(V)\)-action.  Therefore
\[
 T_q\bigl(GL(V)\cdot q\bigr)=\operatorname{im}d_0.
\]
Since the action is free on the stable locus, taking the tangent space
of the quotient gives
\begin{equation}\label{eq:ADHM-tangent-quotient}
 T_{[q]}X_n
 =\frac{T_q\mu^{-1}(0)^{\mathrm{st}}}
        {T_q(GL(V)\cdot q)}
 =\frac{\ker d_1}{\operatorname{im}d_0}.
\end{equation}
This is the middle cohomology of
\begin{equation}\label{eq:ADHM-tangent-complex}
 \End(V)\xrightarrow{d_0}
 \End(V)^{\oplus2}\oplus V\oplus V^\vee
 \xrightarrow{d_1}\End(V).
\end{equation}
Indeed, \(d_1d_0=0\): this follows either by direct calculation or by
differentiating
\(\mu(g\cdot q)=g\mu(q)g^{-1}\) at a point where \(\mu(q)=0\).

Actually, both exactness assertions follow directly from
cyclicity.  If \(d_0(a)=0\), then \(a\) commutes with \(X,Y\) and
\(ai=0\).  Hence \(aP(X,Y)i(1)=0\) for every noncommutative polynomial
\(P\); these vectors span \(V\), so \(a=0\).  Thus \(d_0\) is
injective.

To prove that \(d_1\) is surjective, use the nondegenerate trace pairing
\[
 \langle a,b\rangle=\operatorname{tr}(ab)
 \qquad(a,b\in\End(V)).
\]
Suppose that \(a\) is orthogonal to the image of \(d_1\).  Varying
\(\dot X,\dot Y,\dot i,\dot j\) separately in
\[
 \operatorname{tr}\!
 \left(a\bigl([\dot X,Y]+[X,\dot Y]
                    +\dot i\,j+i\,\dot j\bigr)\right)=0
\]
gives
\[
 [Y,a]=0,\qquad [a,X]=0,\qquad ja=0,\qquad ai=0.
\]
In particular \(a\) commutes with \(X,Y\) and kills the cyclic vector,
so the same argument gives \(a=0\).  The orthogonal complement of
\(\operatorname{im}d_1\) is therefore zero, and nondegeneracy of the
trace pairing implies
\(\operatorname{im}d_1=\End(V)\).  Consequently
\eqref{eq:ADHM-tangent-complex} has cohomology only in its middle term,
and that cohomology is the tangent space described in
\eqref{eq:ADHM-tangent-quotient}.

In a Grothendieck group, the class of this middle cohomology is the
class of the middle term minus the classes of the two end terms.
Globalizing \eqref{eq:ADHM-tangent-complex} therefore gives
\begin{align}
 [TX_n]
 &=2[\End({\mathcal O}^{[n]})]+[{\mathcal O}^{[n]}]+[{\mathcal O}^{[n]\vee}]
   -[\End({\mathcal O}^{[n]})]-[\End({\mathcal O}^{[n]})]\notag\\
 &= {[{\mathcal O}^{[n]}]+[{\mathcal O}^{[n]\vee}]}.
 \label{eq:tangent-ordinary-K}
\end{align}
This is an equality of \(K\)-classes, not a canonical splitting of
vector bundles.  Both sides have rank \(2n\).

\subsubsection{The Chern roots}

If \(x_1,\ldots,x_n\) are the formal Chern roots of \({\mathcal O}^{[n]}\),
the splitting principle and \eqref{eq:tangent-ordinary-K} give
\begin{equation}\label{eq:tangent-roots}
 c(TX_n)=\prod_{i=1}^n(1+x_i)(1-x_i)
          =\prod_{i=1}^n(1-x_i^2).
\end{equation}
Thus the formal roots of the tangent \(K\)-class occur in opposite
pairs.  In particular,
\begin{equation}\label{eq:tangent-Chern-monomial}
 c_{2r}(TX_n)=(-1)^re_r(x_1^2,\ldots,x_n^2),
 \qquad c_{2r+1}(TX_n)=0.
\end{equation}

\section{Characteristic classes and explicit cup products}
\label{sec:characteristic-class-calculus}

\subsection{Tautological Chern and Segre classes}
\subsubsection{Chern classes}
Proposition~\ref{prop:elementary-class-Pieri} has an immediate
application to Hilbert schemes.  It is a universal Pieri rule for the
tautological Chern classes in the Lehn--Sorger class-sum basis.
Indeed, Section~\ref{subsec:geometric-normalization} identifies
\((-1)^k e_k\)  with
\(c_k(\mathcal O^{[n]})\).  Therefore
\begin{equation}\label{eq:tautological-Chern-Pieri}
 c_k(\mathcal O^{[n]})\smile\operatorname{ev}_n(c_\mu)
 =(-1)^k
 \sum_{\substack{\lambda\vdash|\mu|+k\\
                 |\lambda|+\ell(\lambda)\leq n}}
 E_{\mu,k}^{\lambda}\operatorname{ev}_n(c_\lambda).
\end{equation}
Thus one computes the product stably by
\eqref{eq:elementary-class-Pieri}, and then merely deletes the terms
whose minimal support exceeds \(n\).  For instance,
\eqref{eq:second-elementary-Pieri-example} gives
\[
 c_2(\mathcal O^{[n]})\smile\operatorname{ev}_n(c_1)
 =
 \begin{cases}
  6\operatorname{ev}_4(c_3),&n=4,\\
  4\operatorname{ev}_5(c_{21})+6\operatorname{ev}_5(c_3),&n=5,\\
  3\operatorname{ev}_n(c_{111})
   +4\operatorname{ev}_n(c_{21})
   +6\operatorname{ev}_n(c_3),&n\geq6.
 \end{cases}
\]
The coefficients are positive before the universal geometric sign.
Equivalently, they enumerate all defect-additive factorizations in
which the first factor is allowed to have any reduced type of total
defect \(k\).  This gives a finite, positive algorithm for cup
multiplication by every tautological Chern class, without first
expanding the individual products \(c_\nu c_\mu\).

\subsubsection{Segre classes.}

Recall that
\[
 c_k(\mathcal O^{[n]})\longleftrightarrow(-1)^ke_k(X).
\]
Hence the total Chern and Segre classes correspond respectively to
\[
 E_X(-t)=\sum_{k\geq0}(-t)^ke_k(X),
 \qquad
 E_X(-t)^{-1}=H_X(t)=\sum_{k\geq0}t^kh_k(X).
\]
Consequently Proposition~\ref{prop:complete-class-Pieri} is a positive
Pieri rule for the tautological Segre classes:
\begin{equation}\label{eq:tautological-Segre-Pieri}
 s_k(\mathcal O^{[n]})\smile\operatorname{ev}_n(c_\mu)
 =
 \sum_{\substack{\lambda\vdash|\mu|+k\\
                 |\lambda|+\ell(\lambda)\leq n}}
 S_{\mu,k}^{\lambda}\operatorname{ev}_n(c_\lambda).
\end{equation}
There is no geometric sign in this formula.  As before, the only
weight-dependent operation is the deletion of the classes whose
minimal support exceeds \(n\).

\subsection{Chern and Segre classes of the tangent bundle}

The tangent roots occur in opposite pairs, and the dictionary
established in Section~\ref{sec:tangent} reads
\[
 c_{2r}(TX_n)\longleftrightarrow(-1)^re_r(X^2),
 \qquad c_{2r+1}(TX_n)=0,
\]
where we have set $X^2=\{x_1^2,\ldots,x_n^2\}$.
The elementary factorization
\begin{equation}\label{eq:tangent-Chern-two-Pieri-series}
 E_X(t)E_X(-t)
 =\prod_i(1-t^2x_i^2)
 =\sum_{r\geq0}(-1)^re_r(X^2)t^{2r}
\end{equation}
shows that multiplication by a tangent Chern class is the alternating
convolution of two elementary Pieri rules.  More precisely, define
\begin{equation}\label{eq:tangent-Chern-Pieri-coefficient}
 {\mathsf C}_{\mu,r}^{\lambda}
 :=
 \sum_{a+b=2r}(-1)^b
 \sum_\nu E_{\mu,b}^{\nu}E_{\nu,a}^{\lambda}.
\end{equation}
Then
\begin{equation}\label{eq:tangent-Chern-class-sum-Pieri}
 c_{2r}(TX_n)\smile\operatorname{ev}_n(c_\mu)
 =
 \sum_{\substack{\lambda\vdash|\mu|+2r\\
                 |\lambda|+\ell(\lambda)\leq n}}
 {\mathsf C}_{\mu,r}^{\lambda}
 \operatorname{ev}_n(c_\lambda).
\end{equation}
The coefficient of every odd power of \(t\) in
\eqref{eq:tangent-Chern-two-Pieri-series} vanishes identically; this
recovers the vanishing of the odd tangent Chern classes directly at
the level of the Pieri operators.

Inverting \eqref{eq:tangent-Chern-two-Pieri-series} gives
\begin{equation}\label{eq:tangent-Segre-two-Pieri-series}
 H_X(t)H_X(-t)
 =\prod_i(1-t^2x_i^2)^{-1}
 =\sum_{r\geq0}h_r(X^2)t^{2r}.
\end{equation}
Thus
\[
 s_{2r}(TX_n)\longleftrightarrow h_r(X^2),
 \qquad s_{2r+1}(TX_n)=0.
\]
If
\begin{equation}\label{eq:tangent-Segre-Pieri-coefficient}
 {\mathsf S}_{\mu,r}^{\lambda}
 :=
 \sum_{a+b=2r}(-1)^b
 \sum_\nu S_{\mu,b}^{\nu}S_{\nu,a}^{\lambda},
\end{equation}
then
\begin{equation}\label{eq:tangent-Segre-class-sum-Pieri}
 s_{2r}(TX_n)\smile\operatorname{ev}_n(c_\mu)
 =
 \sum_{\substack{\lambda\vdash|\mu|+2r\\
                 |\lambda|+\ell(\lambda)\leq n}}
 {\mathsf S}_{\mu,r}^{\lambda}
 \operatorname{ev}_n(c_\lambda).
\end{equation}

For reference, the four universal multiplication rules may be
summarized at the level of total classes as follows:
\begin{equation}\label{eq:four-characteristic-Pieri-series}
 \begin{array}{c|c}
 \text{geometric class}&\text{symmetric-function series}\\ \hline
 c_t(\mathcal O^{[n]})&E_X(-t)\\
 s_t(\mathcal O^{[n]})&H_X(t)\\
 c_t(TX_n)&E_X(t)E_X(-t)\\
 s_t(TX_n)&H_X(t)H_X(-t).
 \end{array}
\end{equation}
The first two rows are single positive Pieri rules.  The last two are
finite alternating convolutions of two such rules.  Together they give
an explicit stable algorithm for multiplying any class-sum basis
element by every Chern or Segre class of the tautological and tangent
bundles.

\subsection{Catalan coefficients and Boissi\`ere's formula}
Since \(e_r(X^2)=m_{2^r}(X)\), Proposition
\ref{prop:JM-principal-symbol} and the Lehn--Sorger dictionary turn
\eqref{eq:tangent-Chern-monomial} into
\begin{equation}\label{eq:tangent-stable-specialization}
 c_{2r}(TX_n)=(-1)^r
 \operatorname{ev}_n\bigl(m_{2^r}(\bXi)\bigr).
\end{equation}
Formula \eqref{eq:MN-refinement}, in the special case
\(\lambda=2^r\), gives
\begin{equation}\label{eq:MN-Catalan}
 m_{2^r}(\bXi)=
 \sum_{\kappa\vdash r}
 \left(\prod_{i=1}^{\ell(\kappa)}C_{\kappa_i}\right)c_{2\kappa},
 \qquad
 C_j=\frac1{j+1}\binom{2j}{j},
\end{equation}
because \(\operatorname{RC}(2^j)=C_j\).  The Catalan numbers in the
tangent Chern classes are therefore the one-block refined Catalan
coefficients of the Lagrange basis.

Under the Fock-space suspension of stable reduced types,
\eqref{eq:MN-Catalan} is equivalent to Boissi\`ere's formula
\cite[Theorem~1.1]{Boissiere}
\begin{equation}\label{eq:Boissiere-total-Chern}
 \sum_{n\geq0}c(TX_n)=
 \exp\left(\sum_{j\geq0}
 (-1)^j C_j\frac{p_{2j+1}}{2j+1}\right).
\end{equation}
Here the component of Fock weight \(n\) is understood on the left-hand
side.  Thus Boissi\`ere's creation-operator exponential is the suspended
form of the single stable identity \eqref{eq:MN-Catalan}.

\subsection{The stable tangent operator}

Introduce the symmetric-function series
\[
 \Theta(u;X)=\sum_{r\geq0}(-1)^ru^{2r}m_{2^r}(X)
 =\prod_i(1-u^2x_i^2).
\]
In the abstract symmetric-function copy of the Farahat--Higman algebra,
stable cup multiplication by the total Chern class of the tangent bundle
is represented by the single operator
\begin{equation}\label{eq:stable-tangent-operator}
 \Delta_{\mathrm{tan}}(u)
 =\nabla_{\Theta(u)}
 =\cT^{-1}M_{\cT(\Theta(u))}\cT.
\end{equation}
Its restriction to Fock weight \(n\) is multiplication by
\(c_u(TX_n)=\sum_kc_k(TX_n)u^k\).  Formula
\eqref{eq:stable-tangent-operator} is the stable-operator counterpart of
\eqref{eq:Boissiere-total-Chern}: the former preserves each weight,
whereas the latter packages the classes themselves by creation
operators.

\subsection{The Chern character follows formally}

The paired roots make the Chern-character calculation immediate:
\[
 \ch(TX_n)=\sum_{i=1}^n(e^{x_i}+e^{-x_i})
 =2\sum_{j\geq0}\frac{p_{2j}(x_1,\ldots,x_n)}{(2j)!}.
\]
Consequently,
\begin{equation}\label{eq:tangent-ch-components}
 \begin{aligned}
  \ch_0(TX_n)&=2n,&
  \ch_{2j+1}(TX_n)&=0,\\
  \ch_{2j}(TX_n)&=
  \frac{2}{(2j)!}\operatorname{ev}_n(c_{2j})&& (j\geq1).
 \end{aligned}
\end{equation}
After Fock suspension this reads
\begin{equation}\label{eq:Boissiere-ch}
 \sum_{n\geq0}\ch(TX_n)
 =2e^{p_1}\sum_{j\geq0}\frac{p_{2j+1}}{(2j+1)!}.
\end{equation}
Thus the tangent Chern-character formula requires no independent
calculation: it follows from the total Chern class, or equivalently from
\eqref{eq:tangent-ordinary-K}, by Newton's identities.

\subsection{Other multiplicative characteristic classes}

The same argument applies without change to every multiplicative
characteristic class.  Let
\(\varphi(z)\in1+z\Q[[z]]\), and, for a vector bundle \(E\) with formal
Chern roots \(y_j\), put
\[
 \Phi(E)=\prod_j\varphi(y_j).
\]
Since the roots of the tangent \(K\)-class occur in pairs \(x_i,-x_i\),
we have
\begin{equation}\label{eq:general-multiplicative-class}
 \Phi(TX_n)=\prod_{i=1}^n\varphi(x_i)\varphi(-x_i).
\end{equation}
Introduce the symmetric series
\[
 F_\varphi(X)=\prod_i\varphi(x_i)\varphi(-x_i).
\]
The universal multiplication operator attached to this class is
\begin{equation}\label{eq:general-multiplicative-operator}
 \Delta_\varphi
 =\nabla_{F_\varphi}
 =\cT^{-1}M_{\cT(F_\varphi)}\cT.
\end{equation}
Its restriction to Fock weight \(n\) is cup multiplication by
\(\Phi(TX_n)\).  This is the stable-operator version of the universal
formulas for characteristic classes developed by Boissi\`ere and
Nieper-Wi\ss kirchen \cite{BoissiereNieper}.

For the total Segre class,
\(\varphi(z)=(1+z)^{-1}\), and hence
\begin{equation}\label{eq:tangent-Segre}
 s(TX_n)=c(TX_n)^{-1}
 =\prod_i(1-x_i^2)^{-1}
 =\sum_{r\geq0}h_r(X^2).
\end{equation}
Thus
\[
 s_{2r}(TX_n)=h_r(X^2),\qquad s_{2r+1}(TX_n)=0.
\]
If
\[
 \Sigma(u;X)=\sum_{r\geq0}u^{2r}h_r(X^2)
             =\prod_i(1-u^2x_i^2)^{-1},
\]
then stable multiplication by the total Segre class is
\begin{equation}\label{eq:stable-Segre-operator}
 \Delta_{\mathrm{Segre}}(u)
 =\cT^{-1}M_{\cT(\Sigma(u))}\cT.
\end{equation}

\subsection{Verschiebung and two Fuss--Catalan families}

The Segre class admits a more explicit expansion than the last
operator formula suggests.  The argument also produces a family of
similar closed formulas.  For \(d\geq1\), let
\(\phi_d:\Sym\to\Sym\) be the Verschiebung determined on the complete
generators by
\begin{equation}\label{eq:Verschiebung-complete}
 \phi_d(h_n)=
 \begin{cases}
  h_{n/d},&d\mid n,\\
  0,&d\nmid n.
 \end{cases}
\end{equation}
Recall that
\[
 g_n=\frac1{n+1}h_n[(n+1)X].
\]
Recall the $d$-Lagrange series
\begin{equation}\label{eq:Verschiebung-Lagrange}
 g_m^{(d)}:=\phi_d(g_{dm}),\qquad
 g_\mu^{(d)}:=\prod_i g_{\mu_i}^{(d)}.
\end{equation}
The adjointness defining \(\phi_d\) gives
\begin{equation}\label{eq:power-substitution-pairing}
 \langle f(X^d),g_{d\mu}(X)\rangle
 =\langle f(X),g_\mu^{(d)}(X)\rangle.
\end{equation}

The one-part pairing is a standard Lagrange-inversion coefficient.  If
\[
 A_d(t)=\sum_{m\geq0}
       \left\langle h_m,g_m^{(d)}\right\rangle t^m,
\]
then the defining equation \(g(t)=H(tg(t))\), after applying
\(\phi_d\) and retaining the one-row component, becomes
\[
 A_d(t)=1+tA_d(t)^{d+1}.
\]
Lagrange inversion therefore gives
\begin{equation}\label{eq:Fuss-complete-one-block}
 \left\langle h_m,g_m^{(d)}\right\rangle
 =\frac1{dm+1}\binom{(d+1)m}{m}.
\end{equation}
For clarity, the right-hand side is the Fuss--Catalan number counting
\((d+1)\)-ary plane trees with \(m\) internal vertices.  To pass from
one part to an arbitrary partition, use
\[
 \Delta^{\ell-1}h_r
 =\sum_{r_1+\cdots+r_\ell=r}
      h_{r_1}\otimes\cdots\otimes h_{r_\ell}.
\]
Since \(g_{\mu_i}^{(d)}\) is homogeneous of degree \(\mu_i\), only
the summand \((r_1,\ldots,r_\ell)=(\mu_1,\ldots,\mu_\ell)\) can
contribute.  Hence
\begin{equation}\label{eq:Fuss-complete-product}
 \left\langle h_r,g_\mu^{(d)}\right\rangle
 =\prod_{i=1}^{\ell(\mu)}
   \frac1{d\mu_i+1}\binom{(d+1)\mu_i}{\mu_i}
 \qquad(\mu\vdash r).
\end{equation}

Now
\[
 h_r(X^d)=\sum_{\lambda\vdash r}m_{d\lambda}(X).
\]
Combining \eqref{eq:MN-duality},
\eqref{eq:power-substitution-pairing}, and
\eqref{eq:Fuss-complete-product} gives the closed expansion
\begin{equation}\label{eq:complete-power-Fuss}
  {
 h_r(\bXi^d)=
 \sum_{\mu\vdash r}
 \left(
  \prod_{i=1}^{\ell(\mu)}
  \frac1{d\mu_i+1}\binom{(d+1)\mu_i}{\mu_i}
 \right)c_{d\mu}.}
\end{equation}
Here \(d\mu=(d\mu_1,\ldots,d\mu_{\ell(\mu)})\).  In particular,
for \(d=2\),
\begin{equation}\label{eq:Segre-ternary-Catalan}
 h_r(\bXi^2)=
 \sum_{\mu\vdash r}
 \left(
  \prod_i\frac1{2\mu_i+1}\binom{3\mu_i}{\mu_i}
 \right)c_{2\mu}.
\end{equation}
For instance,
\[
 h_1(\bXi^2)=c_2,\qquad
 h_2(\bXi^2)=c_{2,2}+3c_4,\qquad
 h_3(\bXi^2)=c_{2,2,2}+3c_{4,2}+12c_6.
\]

Under Fock suspension, a stable reduced part \(2m\) becomes a creation
operator of index \(2m+1\), with the usual factor \(1/(2m+1)\).
The product over the parts of \(\mu\) therefore exponentiates, and
\eqref{eq:Segre-ternary-Catalan} becomes
\begin{equation}\label{eq:Boissiere-Nieper-Segre}
 \sum_{n\geq0}s(TX_n)
 =\exp\left(
   \sum_{m\geq0}
   \frac1{(2m+1)^2}\binom{3m}{m}p_{2m+1}
          \right).
\end{equation}
This is precisely Formula~9.3 of Boissi\`ere--Nieper-Wi\ss kirchen
\cite{BoissiereNieper}.  Thus their closed Segre series is not an
isolated identity: it is the \(d=2\) member of
\eqref{eq:complete-power-Fuss}.

There is a parallel elementary family.  Since
\(e_r(X^d)=m_{d^r}(X)\), formula \eqref{eq:MN-refinement} can be
applied directly.  If a part \(d\mu_i\) of the reduced cycle type is
formed from \(\mu_i\) copies of \(d\), its one-block coefficient is
\begin{equation}\label{eq:Fuss-elementary-one-block}
 \operatorname{RC}(d^{\mu_i})
 =\frac1{(d-1)\mu_i+1}\binom{d\mu_i}{\mu_i}.
\end{equation}
Distributing the \(r\) copies of \(d\) among the blocks consequently
gives
\begin{equation}\label{eq:elementary-power-Fuss}
  {
 e_r(\bXi^d)=
 \sum_{\mu\vdash r}
 \left(
  \prod_{i=1}^{\ell(\mu)}
  \frac1{(d-1)\mu_i+1}\binom{d\mu_i}{\mu_i}
 \right)c_{d\mu}.}
\end{equation}
For \(d=2\), the factors in
\eqref{eq:elementary-power-Fuss} are the ordinary Catalan numbers.
After multiplication by the sign \((-1)^r\) coming from
\(c_{2r}(TX_n)=(-1)^re_r(\bXi^2)\), this recovers
\eqref{eq:MN-Catalan} and Boissi\`ere's total Chern-class formula.

Finally, power sums give the degenerate, linear member of the same
circle of examples:
\begin{equation}\label{eq:power-power-family}
 p_r(\bXi^d)=p_{dr}(\bXi)=c_{dr}.
\end{equation}
This explains why logarithms of multiplicative characteristic classes,
which are linear combinations of power sums, involve only one-part
creation operators.  Complete, elementary, and power-sum functions
therefore give respectively the \(d\)-Fuss--Catalan, the
\((d-1)\)-Fuss--Catalan, and the linear families.  Schur functions
\(s_\lambda(\bXi^d)\) provide further explicit examples through
Jacobi--Trudi determinants, although their coefficients no longer
factor independently over the parts.

\subsection{Monomial characteristic classes}
\label{subsec:monomial-characteristic-classes}

The monomial basis gives a natural intermediate basis between Chern
roots and geometric class sums.  Let \(y_1,\ldots,y_n\) be the formal
Chern roots of the tautological bundle \({\mathcal O}^{[n]}\), and define
\begin{equation}\label{eq:monomial-characteristic-class}
 \mathsf M_\lambda^{(n)}
 :=m_\lambda(y_1,\ldots,y_n)
 \in H^{2|\lambda|}(X_n).
\end{equation}
The Jucys--Murphy alphabet corresponds to the opposite of the
tautological Chern-root alphabet.  Therefore
\begin{equation}\label{eq:monomial-class-JM}
 \mathsf M_\lambda^{(n)}
 =(-1)^{|\lambda|}
   \operatorname{ev}_n\bigl(m_\lambda(\bXi)\bigr).
\end{equation}
Equations \eqref{eq:MN-duality} and \eqref{eq:MN-refinement} now give
the explicit change of basis
\begin{equation}\label{eq:monomial-class-geometric-expansion}
 \quad
 \mathsf M_\lambda^{(n)}
 =(-1)^{|\lambda|}
 \sum_{\mu\vdash|\lambda|}
 L_\mu^\lambda\,\gamma_{\mu+\mathbf1}^{(n)}.
 \quad
\end{equation}
As usual, terms whose minimal support exceeds \(n\) are omitted.

The coefficient \(L_\mu^\lambda\) can be nonzero only if \(\mu\) is
obtained by partitioning the multiset of parts of \(\lambda\) into
blocks and replacing every block by the sum of its parts.  In
particular \(\ell(\mu)\leq\ell(\lambda)\), and
\(L_\lambda^\lambda=1\).  Thus
\eqref{eq:monomial-class-geometric-expansion} is unitriangular for the
refinement order.  Before the global sign dictated by the Chern-root
convention, all its coefficients are nonnegative integers.

This single family contains the characteristic classes used above.
Indeed,
\begin{equation}\label{eq:monomial-special-classes}
 \mathsf M_{1^k}^{(n)}=c_k({\mathcal O}^{[n]}),\qquad
 \mathsf M_{(r)}^{(n)}
 =p_r(y_1,\ldots,y_n)=r!\,\operatorname{ch}_r({\mathcal O}^{[n]}),
\end{equation}
whereas \eqref{eq:tangent-Chern-monomial} becomes
\begin{equation}\label{eq:tangent-as-monomial-class}
 c_{2r}(TX_n)=(-1)^r\mathsf M_{2^r}^{(n)},\qquad
 c_{2r+1}(TX_n)=0.
\end{equation}
Thus the partitions \(1^k\), \((r)\), and \(2^r\) give respectively
the tautological Chern classes, the tautological Chern characters, and
the tangent Chern classes.

There is also a useful inclusion--exclusion interpretation.  Put
\[
 \widetilde m_\lambda
 :=\left(\prod_{r\geq1}m_r(\lambda)!\right)m_\lambda.
\]
For a labelled list
\(\lambda=(\lambda_1,\ldots,\lambda_\ell)\), this is the sum
\[
 \widetilde m_\lambda(Y)
 =\sum_{\substack{i_1,\ldots,i_\ell\\\mathrm{distinct}}}
 y_{i_1}^{\lambda_1}\cdots y_{i_\ell}^{\lambda_\ell}.
\]
M\"obius inversion on the lattice \(\Pi_\ell\) of set partitions gives
\begin{equation}\label{eq:augmented-monomial-cumulant}
 \widetilde m_\lambda(Y)
 =\sum_{\pi\in\Pi_\ell}
 \prod_{B\in\pi}
 (-1)^{|B|-1}(|B|-1)!\,
 p_{\sum_{i\in B}\lambda_i}(Y).
\end{equation}
Since \(p_d(Y)=d!\operatorname{ch}_d({\mathcal O}^{[n]})\), the augmented
monomial class is consequently
\begin{equation}\label{eq:augmented-monomial-chern-character}
 \widetilde{\mathsf M}_\lambda^{(n)}
 =\sum_{\pi\in\Pi_\ell}
 \prod_{B\in\pi}
 (-1)^{|B|-1}(|B|-1)!
 \left(\sum_{i\in B}\lambda_i\right)!
 \operatorname{ch}_{\sum_{i\in B}\lambda_i}({\mathcal O}^{[n]}).
\end{equation}
This is the usual moments--cumulants inclusion--exclusion: it removes
the terms in which two labelled powers use the same Chern root.  For
example,
\begin{equation}\label{eq:two-part-monomial-chern-character}
 \widetilde{\mathsf M}_{(r,s)}^{(n)}
 =r!s!\operatorname{ch}_r({\mathcal O}^{[n]})
       \operatorname{ch}_s({\mathcal O}^{[n]})
  -(r+s)!\operatorname{ch}_{r+s}({\mathcal O}^{[n]}).
\end{equation}

Finally, cup product is especially elementary in this basis.  It is
the commutative quasi-shuffle product obtained by superposing the
sets of Chern roots: parts assigned to the same root are replaced by
their sum.  For example,
\begin{equation}\label{eq:two-monomial-product}
 \mathsf M_{(r)}^{(n)}\mathsf M_{(s)}^{(n)}
 =
 \begin{cases}
  \mathsf M_{(r,s)}^{(n)}+\mathsf M_{(r+s)}^{(n)},&r\neq s,\\[2mm]
  2\mathsf M_{(r,r)}^{(n)}+\mathsf M_{(2r)}^{(n)},&r=s.
 \end{cases}
\end{equation}
More generally,
\begin{equation}\label{eq:monomial-quasi-shuffle}
 \mathsf M_\lambda^{(n)}\mathsf M_\nu^{(n)}
 =\sum_\rho N_{\lambda,\nu}^{\rho}
       \mathsf M_\rho^{(n)},
\end{equation}
where \(N_{\lambda,\nu}^{\rho}\) counts partial matchings between the
parts of \(\lambda\) and \(\nu\), a matched pair being replaced by its
sum.  The constants \(N_{\lambda,\nu}^{\rho}\) are nonnegative
integers independent of \(n\).

For illustration, \eqref{eq:MN-refinement} gives
\begin{align}
 \mathsf M_{21}^{(n)}
 &=-3\gamma_{(4)}^{(n)}-\gamma_{(3,2)}^{(n)},\notag\\
 \mathsf M_{22}^{(n)}
 &=2\gamma_{(5)}^{(n)}+\gamma_{(3,3)}^{(n)},\notag\\
 \mathsf M_{211}^{(n)}
 &=6\gamma_{(5)}^{(n)}
   +3\gamma_{(4,2)}^{(n)}
   +2\gamma_{(3,3)}^{(n)}
   +\gamma_{(3,2,2)}^{(n)}.
 \label{eq:monomial-class-examples}
\end{align}
The mixed products below are therefore ordinary quasi-shuffle
products in the \(\mathsf M\)-basis, followed by the positive
triangular change of basis
\eqref{eq:monomial-class-geometric-expansion}.

\subsection{Mixed cup products of tangent and tautological classes}

The same dictionary gives explicit cup products between the
characteristic classes considered above.  These products are ordinary
cup products on \(X_n\); the stable formalism computes them uniformly
in \(n\), with manifestly integral coefficients in the geometric
class-sum basis.

Recall from \eqref{eq:tangent-Chern-monomial} and
\eqref{eq:gamma-tautological} that
\[
 c_{2r}(TX_n)\longleftrightarrow(-1)^r e_r(X^2),
 \qquad
 c_k({\mathcal O}^{[n]})\longleftrightarrow(-1)^k e_k(X).
\]
If a variable is selected in both elementary functions, its exponent
is \(3\); hence
\begin{equation}\label{eq:mixed-elementary-monomial}
 e_r(X^2)e_k(X)
 =\sum_{j=0}^{\min(r,k)}
   m_{(3^j,2^{r-j},1^{k-j})}(X).
\end{equation}
Combining this identity with
\eqref{eq:MN-duality}--\eqref{eq:MN-refinement} gives
\begin{equation}\label{eq:mixed-tangent-tautological-product}
 \quad
 c_{2r}(TX_n)\smile c_k({\mathcal O}^{[n]})
 =(-1)^{r+k}
 \sum_{j=0}^{\min(r,k)}
 \sum_{\mu\vdash 2r+k}
 L_\mu^{(3^j,2^{r-j},1^{k-j})}
 \gamma_{\mu+\mathbf1}^{(n)}.
 \quad
\end{equation}
Here
\(\mu+\mathbf1=(\mu_1+1,\ldots,\mu_{\ell(\mu)}+1)\),
and, as usual, a term is omitted if its minimal support exceeds \(n\).
Every coefficient \(L_\mu^\lambda\) is given explicitly by
\eqref{eq:MN-refinement}.

The coefficient of the one-cycle class is particularly simple.  Since
\(L_{(|\lambda|)}^\lambda=\operatorname{RC}(\lambda)\),
\begin{equation}\label{eq:mixed-one-cycle-coefficient}
 \left[\gamma_{(2r+k+1)}^{(n)}\right]
 c_{2r}(TX_n)c_k({\mathcal O}^{[n]})
 =(-1)^{r+k}A_{r,k},
\end{equation}
where
\begin{equation}\label{eq:mixed-one-cycle-number}
 A_{r,k}
 =\sum_{j=0}^{\min(r,k)}
 \frac{(2r+k)!}
 {(r+j+1)!\,j!\,(r-j)!\,(k-j)!}.
\end{equation}
For example, \(A_{1,1}=4\), \(A_{1,2}=10\), and \(A_{2,1}=15\).

The first mixed products are
\begin{align}
 c_2(TX_n)c_1({\mathcal O}^{[n]})
 &=4\gamma_{(4)}^{(n)}+\gamma_{(3,2)}^{(n)},
 \label{eq:mixed-example-21}\\
 c_2(TX_n)c_2({\mathcal O}^{[n]})
 &=-10\gamma_{(5)}^{(n)}
   -4\gamma_{(4,2)}^{(n)}
   -2\gamma_{(3,3)}^{(n)}
   -\gamma_{(3,2,2)}^{(n)},
 \label{eq:mixed-example-22}\\
 c_4(TX_n)c_1({\mathcal O}^{[n]})
 &=-15\gamma_{(6)}^{(n)}
   -2\gamma_{(5,2)}^{(n)}
   -4\gamma_{(4,3)}^{(n)}
   -\gamma_{(3,3,2)}^{(n)}.
 \label{eq:mixed-example-41}
\end{align}
For instance,
\[
 e_1(X^2)e_2(X)=m_{31}+m_{211},
\]
and \eqref{eq:MN-refinement} gives
\[
 m_{31}(\bXi)=4c_4+c_{31},\qquad
 m_{211}(\bXi)=6c_4+3c_{31}+2c_{22}+c_{211},
\]
which proves \eqref{eq:mixed-example-22}.  The first identity
\eqref{eq:mixed-example-21} agrees with
\eqref{eq:cup-example-2}, since
\(c_2(TX_n)=-2\operatorname{ch}_2({\mathcal O}^{[n]})\).

Products of two tangent Chern classes are equally explicit.  If two
subsets of sizes \(r\) and \(s\) meet in \(j\) variables, the common
variables have exponent \(4\), while the remaining variables have
exponent \(2\).  Therefore
\begin{equation}\label{eq:tangent-tangent-monomial}
 e_r(X^2)e_s(X^2)
 =\sum_{j=0}^{\min(r,s)}
 \binom{r+s-2j}{r-j}
 m_{(4^j,2^{r+s-2j})}(X),
\end{equation}
and hence
\begin{align}
 c_{2r}(TX_n)c_{2s}(TX_n)
 ={}&(-1)^{r+s}
 \sum_{j=0}^{\min(r,s)}
 \binom{r+s-2j}{r-j}\notag\\
 &\qquad\times
 \sum_{\mu\vdash2r+2s}
 L_\mu^{(4^j,2^{r+s-2j})}
 \gamma_{\mu+\mathbf1}^{(n)}.
 \label{eq:tangent-tangent-product}
\end{align}
In particular,
\begin{equation}\label{eq:tangent-square-example}
 \quad
 c_2(TX_n)^2
 =5\gamma_{(5)}^{(n)}+2\gamma_{(3,3)}^{(n)}.
 \quad
\end{equation}
Indeed \(e_1(X^2)^2=m_4+2m_{22}\) and
\(m_{22}(\bXi)=2c_4+c_{22}\).
Finally, the one-cycle coefficient in
\eqref{eq:tangent-tangent-product} is
\begin{equation}\label{eq:tangent-tangent-one-cycle}
 \left[\gamma_{(2r+2s+1)}^{(n)}\right]
 c_{2r}(TX_n)c_{2s}(TX_n)
 =(-1)^{r+s}
 \sum_{j=0}^{\min(r,s)}
 \frac{(2r+2s)!}
 {(r+s+j+1)!\,j!\,(r-j)!\,(s-j)!}.
\end{equation}

For the Todd class,
\(\varphi(z)=z/(1-e^{-z})\).  One pair of roots contributes
\[
 \varphi(x)\varphi(-x)
 =\left(\frac{x/2}{\sinh(x/2)}\right)^2,
\]
and therefore
\begin{equation}\label{eq:tangent-Todd}
 \operatorname{td}(TX_n)=
 \prod_{i=1}^n
 \left(\frac{x_i/2}{\sinh(x_i/2)}\right)^2.
\end{equation}
Equivalently,
\begin{equation}\label{eq:tangent-Todd-log}
 \log\operatorname{td}(TX_n)
 =-\sum_{r\geq1}
 \frac{B_{2r}}{r(2r)!}\,p_{2r}(X).
\end{equation}
For example,
\[
 \left(\frac{x/2}{\sinh(x/2)}\right)^2
 =1-\frac{x^2}{12}+\frac{x^4}{240}
  -\frac{x^6}{6048}+\cdots.
\]
Since \(p_{2r}(X)=c_{2r}\) in the one-part Farahat--Higman
coordinates, all multiplicative characteristic classes of \(TX_n\)
belong to the completed subalgebra generated by
\(c_2,c_4,c_6,\ldots\).  At the operator level,
\[
 \Delta_\varphi\in
 \Q[[\nabla_{c_2},\nabla_{c_4},\ldots]].
\]
In particular, the vanishing of all odd Chern classes and of all odd
components of the Chern character is built into the stable formalism.
The first identity, \(c_1(TX_n)=0\), also reflects geometrically the
symplectic structure of \(X_n\) and the triviality of its canonical
bundle.
\section{Shifted symmetric functions and the defect degeneration}
\label{sec:shifted-defect}

The rational series $\widehat f$  provide a Fock-space realization of shifted
symmetric functions.  This identifies precisely which degeneration of
the Ivanov--Kerov algebra produces the Hilbert-scheme cup product.

\subsection{From shifted power sums to stable series}

Let \(\Lambda^*\) be the algebra of shifted symmetric functions and let
\(p_\mu^\#\) denote its normalized-character power sums
\cite{OkounkovOlshanski,IvanovKerov}.  For \(\mu\vdash m\) and
\(\lambda\vdash n\), they are characterized by
\begin{equation}\label{eq:shifted-power-eigenvalue}
 p_\mu^\#(\lambda) = (n)_m \frac{\chi^\lambda(\mu1^{n-m})}{\dim\lambda},
\end{equation}
with value zero when \(n<m\).  
Recall that the class product \(\times\) acts diagonally on the
Schur basis.  Then
\begin{equation}\label{eq:shifted-stable-identification}
 \widehat p_\mu\times s_\lambda
 =p_\mu^\#(\lambda)s_\lambda,
 \qquad
 p_\mu^\#\longleftrightarrow\widehat p_\mu.
\end{equation}
This is an algebra isomorphism between \(\Lambda^*\) and the stable
series equipped with \(\times\). 
In the class-sum
normalization, the correspondence is
\begin{equation}\label{eq:shifted-class-sum-identification}
 \frac{p_\mu^\#}{z_\mu}\longleftrightarrow
 \widehat C_\mu=\frac{\widehat p_\mu}{z_\mu}.
\end{equation}

\subsection{The defect filtration}

The usual shifted degree assigns degree \(r\) to \(p_r^\#\).  The
filtration relevant to ordinary cohomology is instead the algebraic
counterpart of the operator filtration introduced in
Section~\ref{sec:content-homogenization}:
\begin{equation}\label{eq:defect-filtration-shifted}
 \deg_{\mathrm{def}}p_r^\#=r-1,
 \qquad
 \deg_{\mathrm{def}}p_\mu^\#=|\mu|-\ell(\mu).
\end{equation}
This is the transposition length of a permutation of type \(\mu\), and
it is half the cohomological degree of the corresponding class.  The
generator \(p_1^\#(\lambda)=|\lambda|\) has defect zero: it records the
ambient weight and must be distinguished from the positive-defect
Farahat--Higman variables.

For a partition \(\mu\) with no parts equal to one, let
\(\sigma_{\mathrm{def}}\) denote the component of maximal defect and
discard the degree-zero size variable.  In our normalization,
\begin{equation}\label{eq:shifted-symbol-to-c}
 \sigma_{\mathrm{def}}
 \left(\frac{p_\mu^\#}{z_\mu}\right)
 =c_{\bar\mu},
 \qquad
 \bar\mu=(\mu_1-1,\ldots,\mu_{\ell(\mu)}-1).
\end{equation}
Consequently, the proper positive-defect part of
\(\operatorname{gr}_{\mathrm{def}}\Lambda^*\) is the graded
Farahat--Higman algebra \(\mathcal G\).  If the weight variable is
retained, one obtains the corresponding extension by the degree-zero
operator \(p_1^\#\).

\subsection{The square of the transposition class}

Let \(K_{(2)}(n)\) be the sum of the transpositions in \(\Sn_n\).  In
the full center,
\begin{equation}\label{eq:full-transposition-square}
 K_{(2)}(n)^2
 =\binom n2\,1+3K_{(3)}(n)+2K_{(2,2)}(n).
\end{equation}
The first term has defect zero, whereas the other two terms have the
maximal defect two.  In shifted symmetric functions,
\begin{equation}\label{eq:shifted-transposition-square}
 (p_2^\#)^2=2p_{1,1}^\#+4p_3^\#+p_{2,2}^\#,
\end{equation}
where \(p_{1,1}^\#(\lambda)=n(n-1)\) for \(\lambda\vdash n\).
Taking the maximal-defect symbol removes this first summand.  After
dividing by the appropriate \(z_\mu\), formula
\eqref{eq:shifted-transposition-square} becomes
\[
 \left(\frac{p_2^\#}{2}\right)^2
 \longmapsto
 3\frac{p_3^\#}{3}+2\frac{p_{2,2}^\#}{8},
\]
which is exactly
\[
 c_1^2=3c_2+2c_{11}.
\]
This example displays all three levels at once: the full stable center,
its shifted-character realization, and its top-defect cup product.

\subsection{The Rees interpolation}

Let \(F_d^{\mathrm{def}}\Lambda^*\) be the defect filtration and form
the Rees algebra (see {\it e.g.,} \cite[§ 65]{Eisenbud})
\[
 \mathcal R_{\mathrm{def}}(\Lambda^*)
 =\bigoplus_{d\geq0}u^dF_d^{\mathrm{def}}\Lambda^*.
\]
Its generic specialization recovers the full shifted algebra,
\[
 \mathcal R_{\mathrm{def}}(\Lambda^*)\big|_{u=1}
 \simeq\Lambda^*,
\]
whereas its special fiber is the associated graded algebra.  After
separating the degree-zero weight variable, its proper part is
\[
 \mathcal R_{\mathrm{def}}(\Lambda^*)\big|_{u=0}
 \simeq\mathcal G.
\]
The Rees parameter therefore interpolates between the full
Ivanov--Kerov product and the Lehn--Sorger cup product.  Lower-defect
terms, such as the first summand of
\eqref{eq:full-transposition-square}, vanish at \(u=0\), while the
minimal-factorization terms survive.

\subsection{The Rees parameter as an equivariant parameter}
\label{subsec:rees-equivariant}

The preceding interpolation has a direct geometric meaning.  Let
\(A=\mathbb C^\times\) act anti-diagonally on the plane,
\begin{equation}\label{eq:antidiagonal-action}
 a\mathbin{\cdot}(x,y)=(ax,a^{-1}y),
\end{equation}
and put
\[
 u=c_1(\mathbb C_1)\in H_A^2(\mathrm{pt})=\mathbb Q[u].
\]

For a partition \(\rho\vdash n\), write
\[
 d(\rho)=n-\ell(\rho)
\]
and let \(K_\rho\) be the sum of the permutations of cycle type
\(\rho\).  The defect filtration on \(Z\mathbb Q[\Sn_n]\) is
\[
 F_dZ\mathbb Q[\Sn_n]
 =\operatorname{span}\{K_\rho:d(\rho)\leq d\}.
\]
Its Rees algebra is a free \(\mathbb Q[u]\)-module with homogeneous
basis
\begin{equation}\label{eq:rees-class-basis}
 \widetilde K_\rho=u^{d(\rho)}K_\rho.
\end{equation}
Thus, if
\(K_\rho K_\sigma=\sum_\tau a_{\rho\sigma}^{\tau}K_\tau\), then
\begin{equation}\label{eq:rees-class-product}
 \widetilde K_\rho\widetilde K_\sigma
 =\sum_\tau a_{\rho\sigma}^{\tau}
   u^{d(\rho)+d(\sigma)-d(\tau)}\widetilde K_\tau.
\end{equation}
The exponent is nonnegative by the Farahat--Higman inequality.

\begin{theorem}[Equivariant realization of the Rees algebra]
\label{thm:equivariant-rees}
There is a graded \(\mathbb Q[u]\)-algebra isomorphism
\begin{equation}\label{eq:equivariant-rees-isomorphism}
 \Theta_n:\operatorname{Rees}_{\mathrm{def}}
       Z\mathbb Q[\Sn_n]
 \xrightarrow{\ \sim\ }
 H_A^*\bigl(\Hilb^n(\mathbb C^2);\mathbb Q\bigr),
\end{equation}
where \(\deg u=2\) and a class of defect \(d\) has degree \(2d\).
It can be normalized by
\begin{equation}\label{eq:elementary-jm-to-chern}
 \quad
 \Theta_n\bigl(u^r e_r(\Xi_n)\bigr)
 =c_r^A(\mathcal O^{[n]}),\quad 0\leq r<n .\quad
\end{equation}
Here \(\Xi_n=(\xi_1,\ldots,\xi_n)\) is the Jucys--Murphy alphabet
and \(\mathcal O^{[n]}=p_*\mathcal O_{Z_n}\) is the tautological
bundle.  Replacing the linearization of \eqref{eq:antidiagonal-action}
by its dual replaces \(u\) by \(-u\).
\end{theorem}
\begin{proof}
The isomorphism \eqref{eq:equivariant-rees-isomorphism} is proved in \cite{Vasserot},
see also \cite{KrylovShlykov} for this version. 
Let us prove \eqref{eq:elementary-jm-to-chern}.
The fixed points of \eqref{eq:antidiagonal-action} on the Hilbert
scheme are the monomial ideals \(I_\lambda\), \(\lambda\vdash n\).
The fibre of \(\mathcal O^{[n]}\) at \(I_\lambda\) has one weight
\(u c(\square)\) for every box \(\square\in\lambda\), where
\(c(\square)=j-i\).  Hence restriction to this fixed point gives
\begin{equation}\label{eq:chern-fixed-point-content}
 c_r^A(\mathcal O^{[n]})|_{I_\lambda}
 =u^r e_r(C_\lambda),
 \qquad C_\lambda=\{c(\square):\square\in\lambda\}.
\end{equation}

On the representation-theoretic side, the Jucys--Murphy elements are
simultaneously diagonal in the Young basis and their eigenvalues are
the contents of the boxes.  Therefore the central element
\(e_r(\Xi_n)\) acts in the irreducible representation \(V^\lambda\)
by the scalar \(e_r(C_\lambda)\).  Moreover, Jucys' identity gives
\begin{equation}\label{eq:jucys-elementary-defect}
 e_r(\Xi_n)=\sum_{d(\rho)=r}K_\rho.
\end{equation}
Thus \(u^r e_r(\Xi_n)\) is precisely the Rees homogenization of the
sum of all class sums of defect \(r\), and
\eqref{eq:chern-fixed-point-content} proves
\eqref{eq:elementary-jm-to-chern} after localization.
\end{proof}

Localization loses no
information here.  Put \(X=\Hilb^n(\mathbb C^2)\), and let
\(i:X^A\hookrightarrow X\) be the inclusion of the fixed-point set.
Since
\[
 X^A=\{I_\lambda:\lambda\vdash n\},
 \qquad
 H_A^*(X^A)=\bigoplus_{\lambda\vdash n}\mathbb Q[u],
\]
the restriction map is
\[
 i^*:H_A^*(X)\longrightarrow
       \bigoplus_{\lambda\vdash n}\mathbb Q[u].
\]
The equivariant localization theorem says that the kernel and
cokernel of this map are torsion over \(H_A^*(\mathrm{pt})=\mathbb
Q[u]\).  In the one-dimensional torus every nonzero character is a
nonzero integral multiple of \(u\); over \(\mathbb Q\), it therefore
suffices to invert \(u\).  Thus
\begin{equation}\label{eq:fixed-point-localization}
 i^*:H_A^*(X)[u^{-1}]
 \xrightarrow{\ \sim\ }
 \bigoplus_{\lambda\vdash n}\mathbb Q[u,u^{-1}].
\end{equation}
This can also be seen directly from the tangent weights.  For a box
\(\square\in\lambda\), the two weights contributed to
\(T_{I_\lambda}X\) by the anti-diagonal action are
\(-h_\lambda(\square)u\) and \(h_\lambda(\square)u\), where
\(h_\lambda(\square)\) is the hook length.  Consequently
\[
 e_A(T_{I_\lambda}X)
 =(-1)^n u^{2n}
   \prod_{\square\in\lambda}h_\lambda(\square)^2
\]
is invertible after adjoining \(u^{-1}\).  The self-intersection
formula then gives the reconstruction formula
\begin{equation}\label{eq:fixed-point-reconstruction}
 \alpha=\sum_{\lambda\vdash n}i_{\lambda *}
 \left(
  \frac{i_\lambda^*\alpha}{e_A(T_{I_\lambda}X)}
 \right),
 \qquad \alpha\in H_A^*(X)[u^{-1}],
\end{equation}
which proves injectivity in \eqref{eq:fixed-point-localization}
explicitly.

The Rees algebra is free of the same rank, with basis
\eqref{eq:rees-class-basis}.  Finally the
ordinary Chern classes of \(\mathcal O^{[n]}\) generate
\(H^*(\Hilb^n)\) \cite{LehnChern}; equivalently, the classes
\eqref{eq:jucys-elementary-defect} generate the associated graded
center.  Reduction modulo \(u\), followed by the graded Nakayama
lemma, shows that the map defined by
\eqref{eq:elementary-jm-to-chern} is surjective.  Equality of the two
free ranks then proves that it is an isomorphism.

In reduced stable notation a cycle of length \(\mu_i+1\) contributes
defect \(\mu_i\).  The compatible family of maps \(\Theta_n\), on
passing to the stable inverse limit in \(n\), identifies
\(\operatorname{Rees}_{\mathrm{def}}(\Lambda^*)\) with the algebra of
stable multiplication operators on
\(\bigoplus_{n\geq0}H_A^*(\Hilb^n(\mathbb C^2))\) in the
Nakajima/Fock realization.  Formula \eqref{eq:rees-class-product}
now proves the interpolation asserted above.  In particular,
\[
 \widetilde K_{(2)}^2
 =\binom n2u^2\,1+3\widetilde K_{(3)}
   +2\widetilde K_{(2,2)},
\]
whose special fibre is \(c_1^2=3c_2+2c_{11}\).

\subsection{Equivariant cut-and-join and Dubrovin's Hamiltonians}

The Rees-normalized vertex operator of
Subsection~\ref{subsec:Rees-vertex} already gives the first Chern class
operator as its first content mode.  Geometrically, with the
sign chosen so that the top term is our positive join operator,
equivariant multiplication by \(c_1^A(\mathcal O^{[n]})\) is
\cite{OkounkovPandharipandeHilb}
\begin{equation}\label{eq:equivariant-rees-cut-join}
 \mathcal D_u=\frac12\sum_{i,j\geq1}
 \left(
 ijp_{i+j}\frac{\partial^2}{\partial p_i\partial p_j}
 +u^2(i+j)p_ip_j\frac{\partial}{\partial p_{i+j}}
 \right).
\end{equation}
This is exactly \(\mathscr P_1(u)\) in
\eqref{eq:Rees-cut-and-join-from-vertex}.  
The first summand joins two cycles and raises the defect by one.  The
second cuts one cycle into two and lowers it by one; multiplication by
a defect-one class and supplies the compensating Rees factor
\(u^2\).  Hence \(\mathcal D_0\) is the ordinary cup-product operator,
whereas \(\mathcal D_1\) is the full Goulden--Jackson cut-and-join
operator.

There is an independent appearance of the same homogenization
in Dubrovin's quantization of the Hopf hierarchy
\cite{DubrovinSFT}.  His Planck constant, denoted here by
\(\hbar \), satisfies
\([\widehat p_k,\widehat q_l]=\hbar k\delta_{kl}\), and
his first nontrivial Hamiltonian is
\begin{equation}\label{eq:dubrovin-H1}
 \widehat H_1=\frac12\sum_{i,j\geq1}
 \left(
 \hbar (i+j)q_iq_j\frac{\partial}{\partial q_{i+j}}
 +\hbar ^2ijq_{i+j}
   \frac{\partial^2}{\partial q_i\partial q_j}
 \right).
\end{equation}
Consequently
\begin{equation}\label{eq:dubrovin-rees-parameter}
 \hbar ^{-2}\widehat H_1
 =\mathcal D_u,
 \qquad u^2=\hbar ^{-1},
\end{equation}
after identifying \(q_i=p_i\).  Thus Dubrovin's semiclassical
parameter is the inverse square of the degree-two equivariant/Rees
parameter; confusing the two parameters reverses the cut and join
weights.

Define the
uniform dilation
\begin{equation}\label{eq:uniform-Fock-dilation}
 (\Phi_a f)(p_1,p_2,\ldots)
 :=f(ap_1,ap_2,\ldots).
\end{equation}
Directly from the definitions,
\begin{equation}\label{eq:cut-join-uniform-conjugation}
 \Phi_a^{-1}\mathscr J\Phi_a=a\mathscr J,
 \qquad
 \Phi_a^{-1}\mathscr C\Phi_a=a^{-1}\mathscr C.
\end{equation}
Since
\(\widehat H_1=\hbar ^2\mathscr J+
\hbar \mathscr C\), taking
\(a=\hbar ^{-1/2}=u\) gives
\begin{equation}\label{eq:Dubrovin-H1-scaled-Schur}
 \Phi_u^{-1}\widehat H_1\Phi_u
 =\hbar ^{3/2}(\mathscr J+\mathscr C),
 \qquad
 \Phi_u^{-1}\mathcal D_u\Phi_u
 =u(\mathscr J+\mathscr C).
\end{equation}
Consequently the common eigenvectors in the fixed coordinates
\(p_1,p_2,\ldots\) are not the ordinary Schur functions, but
\begin{equation}\label{eq:Dubrovin-scaled-Schur-eigenvectors}
 \Phi_u(s_\lambda)
 =s_\lambda(up_1,up_2,\ldots)
 =s_\lambda\!\left(
 \frac{p_1}{\sqrt{\hbar }},
 \frac{p_2}{\sqrt{\hbar }},\ldots\right).
\end{equation}
Equivalently, they become the usual Schur functions only after the
Fock variables have been normalized by
\(p_k\mapsto p_k/\sqrt{\hbar }\).  
If \(\kappa_\lambda=\sum_{\square\in\lambda}c(\square)\), then
\begin{equation}\label{eq:Du-scaled-Schur-eigenvalue}
 \mathcal D_u\Phi_u(s_\lambda)
 =u\kappa_\lambda\Phi_u(s_\lambda).
\end{equation}
For example,
\[
 \Phi_u(s_{(2)})=\frac{u^2p_1^2+up_2}{2},
 \qquad
 \Phi_u(s_{(1,1)})=\frac{u^2p_1^2-up_2}{2}.
\]
Since \(\mathscr J(p_1^2)=p_2\) and
\(\mathscr C(p_2)=p_1^2\), one obtains
\[
 \mathcal D_u\Phi_u(s_{(2)})=u\Phi_u(s_{(2)}),
 \qquad
 \mathcal D_u\Phi_u(s_{(1,1)})=-u\Phi_u(s_{(1,1)}),
\]
in agreement with the contents \(\{0,1\}\) and \(\{0,-1\}\).

After this normalization, Dubrovin's common eigenvectors are the Schur
functions, and the partition-dependent part of his generating
eigenvalue is expressed through
\[
 \sum_{i\geq1}
 \left(e^{z(\lambda_i-i+1/2)}-e^{z(-i+1/2)}\right).
\]
The elementary identity
\begin{equation}\label{eq:boundary-to-content}
 \sum_{i\geq1}
 \left(e^{z(\lambda_i-i+1/2)}-e^{z(-i+1/2)}\right)
 =2\sinh(z/2)\sum_{\square\in\lambda}e^{zc(\square)}
\end{equation}
shows that, after removing the vacuum term and making the triangular
Bernoulli change of generators, these Hamiltonians have eigenvalues
given by the power sums
\(p_m(C_\lambda)=\sum_{\square}c(\square)^m\).  These are precisely
the eigenvalues of \(p_m(\Xi_n)\).  Under
\(u^2=\hbar ^{-1}\), Dubrovin's commuting Hamiltonians are
therefore the Rees-homogenized Jucys--Murphy content operators.  The
case \(m=1\) is \eqref{eq:equivariant-rees-cut-join}; the higher cases
give a simultaneous operator proof of
Theorem~\ref{thm:equivariant-rees} because symmetric polynomials in
the Jucys--Murphy elements generate the center.

This Bernoulli normalization already appears, in an equivalent operator
form, in Li--Qin--Wang \cite[Eq.~(3.8) and Lemma~3.6]{LiQinWangToda}.
With \(\varsigma(z)=e^{z/2}-e^{-z/2}\), their equivariant
Chern-character operator satisfies
\begin{equation}\label{eq:LQW-Hilbert-GW-operator}
 \mathfrak G_z=\mathfrak H(z)
 =\frac1{\varsigma(z)}
   \left(\varepsilon_0(z)-\frac1{\varsigma(z)}\,\mathrm{Id}\right)
=\frac{\widetilde{V}_0(z)-1}{\varsigma(z)^2},
\end{equation}
where \(\varepsilon_0(z)\) is the diagonal fermionic operator used for
stationary Gromov--Witten theory.

This finite-weight class-algebra realization of the whole hierarchy
was made explicit by Ruzza and Yang \cite[Appendix~A]{RuzzaYang}.
Their Proposition~A.1 expresses the generating series of the
dispersionless quantum KdV Hamiltonians, after the uniform Fock
rescaling, as the Frobenius image of multiplication by
\[
 2z\sinh(z/2)\sum_{r\geq0}\frac{z^r}{r!}
 \bigl(\xi_1^r+\cdots+\xi_n^r\bigr),
\]
together with the universal vacuum factor
\((z/2)/\sinh(z/2)\).  Thus their formula gives an independent
finite-\(n\) version of the passage from Dubrovin's shifted powers to
Jucys--Murphy power sums.  The equivariant isomorphism \(\Theta_n\)
adds the geometric interpretation: these multiplication operators
become cup multiplication by the equivariant Chern characters of the
tautological bundle.

\subsection{Content Hamiltonians and equivariant Chern characters}
\label{subsec:equivariant-content-Chern}

Let \(x_1,\ldots,x_n\) denote the equivariant Chern roots of the
tautological bundle \(\mathcal B_n=\mathcal O^{[n]}\).  At the fixed
point \(I_\lambda\), they are the numbers \(u c(\square)\),
\(\square\in\lambda\).  We use the convention
\(p_0(C_\lambda)=|\lambda|\).  Consequently
Theorem~\ref{thm:equivariant-rees}
implies, for every \(m\geq1\),
\begin{equation}\label{eq:power-JM-equivariant-chern-character}
  {\quad
 \Theta_n\bigl(u^mp_m(\Xi_n)\bigr)
 =p_m(x_1,\ldots,x_n)
 =m!\,\ch_m^A({\mathcal O}^{[n]}).
 \quad}
\end{equation}
Dubrovin's original Hamiltonians have shifted-power-sum eigenvalues.
Indeed, if
\[
 B_\lambda(w)=\sum_{i\geq1}
 \left(e^{w(\lambda_i-i+1/2)}-e^{w(-i+1/2)}\right),
\]
then \eqref{eq:boundary-to-content} says that
\begin{equation}\label{eq:Dubrovin-boundary-equivariant-chern}
  {\quad
 \frac{B_\lambda(uz)}{2\sinh(uz/2)}
 =\sum_{\square\in\lambda}e^{zu c(\square)}
 =\sum_{m\geq0}z^m
   \ch_m^A({\mathcal O}^{[n]})|_{I_\lambda}.
 \quad}
\end{equation}
Thus division by \(2\sinh(uz/2)\) converts Dubrovin's shifted powers
into the equivariant Chern characters.  The first nontrivial
Hamiltonian is unaffected: it is the divisor cut-and-join operator
\eqref{eq:equivariant-rees-cut-join}.  The parameters are related by
\(u^2=\hbar ^{-1}\).

After the substitution \(z\mapsto uz\), this is also precisely the
fixed-point form of the Li--Qin--Wang identity
\eqref{eq:LQW-Hilbert-GW-operator}.

\subsection{The disk state and the gluing pairing}
\label{subsec:Dubrovin-disk-tautological-state}

The preceding dictionary can be packaged more economically by the
vertex operator of \cite{LascouxThibon}.  Let \(\mathscr P_m\) be its
commuting content modes, characterized by
\begin{equation}\label{eq:LT-content-mode}
 \mathscr P_m(s_\lambda)=p_m(C_\lambda)s_\lambda.
\end{equation}
Let
\begin{equation}
E(z,\lambda,u_0,\hbar)=\hbar^{1/2}z e^{zu_0}\sum_{i\ge 1}e^{z\hbar^{1/2}(\lambda_i-i+\frac12)}
=1+\sum_{n\ge -1}E_n(\lambda,u_0,\hbar)z^{n+2}.
\end{equation}
After removing the partition-independent vacuum term from Dubrovin's
eigenvalues, define 
\begin{equation}\label{eq:Dubrovin-to-content-time-change}
 u^2\sum_{k\geq0}t_k
 \bigl(E_k(\lambda,0,\hbar )
       -E_k(\varnothing,0,\hbar )\bigr)
 =\sum_{m\geq0}\tau_m u^mp_m(C_\lambda),
 \quad u^2=\hbar ^{-1}.
\end{equation}
By \eqref{eq:Dubrovin-boundary-equivariant-chern}
this is an invertible triangular change of times.  The
term \(\tau_0|\lambda|\) will be absorbed into the degree variable.
Introduce a virtual alphabet \(\mathbb T\) by
\begin{equation}\label{eq:Dubrovin-virtual-time-alphabet}
 \frac{p_m(\mathbb T)}m=\tau_m\qquad(m\geq1)
\end{equation}
and set
\begin{equation}\label{eq:LT-multitime-vertex-operator}
 \mathcal V_{\mathbb T,u}
 :=\exp\left(\sum_{m\geq1}\tau_mu^m\mathscr P_m\right)
 =\sigma_1[\mathbb T\,u\Xi]\times-,
\end{equation}
where $\sigma_1[\mathbb T\,u\Xi]$ denotes the stable, $n!$-rescaled
representative of the fixed-weight central element and $\times$ is the
normalized class product of \eqref{eq:times-star-normalization}.  Equation
\eqref{eq:LT-content-mode} gives
\begin{equation}\label{eq:LT-multitime-vertex-eigenvalue}
 \mathcal V_{\mathbb T,u}(s_\lambda)
 =\sigma_1[\mathbb T\,uC_\lambda]s_\lambda
 =\exp\left(\sum_{m\geq1}
                 \tau_mu^mp_m(C_\lambda)\right)s_\lambda.
\end{equation}
Thus \(\mathcal V_{\mathbb T,u}\) is the group-like multitime
evolution built from the modes of the  vertex operator.

Let
\begin{equation}\label{eq:Dubrovin-vacuum-factor}
 V(\mathbf t,u)
 :=\exp\left(u^2\sum_{k\geq0}t_k
 E_k(\varnothing,0,\hbar )\right).
\end{equation}
The Frobenius formula
\begin{equation}\label{eq:exponential-Schur-cap}
 e^{ap_1}=\sum_\lambda
 a^{|\lambda|}\frac{f^\lambda}{|\lambda|!}s_\lambda
\end{equation}
and the uniform dilation \(\Phi_u\) now turn Dubrovin's
Theorem~1.5 into the single operator identity
\begin{equation}\label{eq:Dubrovin-disk-vertex-form}
  {\quad
 \frac{\Psi_{\rm SFT}^{\rm disk}}{V(\mathbf t,u)}
 =\Phi_u\left(\mathcal V_{\mathbb T,u}e^{up_1}\right).
 \quad}
\end{equation}
Indeed, the coefficient of \(\Phi_u(s_\lambda)\) on the right is
\[
 u^{|\lambda|}\frac{f^\lambda}{|\lambda|!}
 \exp\left(\sum_{m\geq1}\tau_mu^mp_m(C_\lambda)\right),
\]
which is exactly his Theorem~1.5 after
\eqref{eq:Dubrovin-to-content-time-change}.

Corollary~1.8 of \cite{DubrovinSFT} is also simpler in these
coordinates. According to \cite{DubrovinSFT}, the GW-potential of ${\mathbb P}^1$
is obtained by taking the scalar product with
\(e^{zup_1}\):
\begin{equation}\label{eq:Dubrovin-P1-Hall-pairing}
  {\quad
 \frac{Z_{\mathbb P^1}^{\bullet}
       (\mathbf t,z,\hbar )}
      {V(\mathbf t,u)}
 =
 \left\langle
   \mathcal V_{\mathbb T,u}e^{up_1},
   e^{zup_1}
 \right\rangle .
 \quad}
\end{equation}
Formula \eqref{eq:exponential-Schur-cap}, Schur orthonormality, and
\eqref{eq:LT-multitime-vertex-eigenvalue} give immediately
\begin{equation}\label{eq:Dubrovin-P1-pairing-expanded}
 \frac{Z_{\mathbb P^1}^{\bullet}}{V(\mathbf t,u)}
 =\sum_\lambda
 (zu^2)^{|\lambda|}
 \left(\frac{f^\lambda}{|\lambda|!}\right)^2
 \sigma_1[\mathbb T\,uC_\lambda].
\end{equation}
Since \(u^2=\hbar ^{-1}\), this is Dubrovin's spectral
formula
\[
 \sum_\lambda
 \left(\frac z{\hbar }\right)^{|\lambda|}
 \left(\frac{f^\lambda}{|\lambda|!}\right)^2
 \exp\left(\frac1{\hbar }
       \sum_{k\geq0}t_k
       \bigl(E_k(\lambda)-E_k(\varnothing)\bigr)\right).
\]
In particular, at \(\hbar =1\),
\begin{equation}\label{eq:Dubrovin-P1-Hall-pairing-hbar-one}
 \frac{Z_{\mathbb P^1}^{\bullet}}{V(\mathbf t,1)}
 =
 \left\langle
  \sigma_1[\mathbb T\Xi]\times e^{p_1},
  e^{zp_1}
 \right\rangle.
\end{equation}
The two factors \(f^\lambda/|\lambda|!\) have become completely
transparent: one comes from each cap, and the Hall scalar product
performs the gluing.

For comparison with the fixed \(p\)-coordinates of
Section~\ref{sec:shifted-defect}, define the conjugated operator and
the transported scalar product by
\begin{equation}\label{eq:conjugated-vertex-and-Hall-pairing}
 \mathcal V_{\mathbb T,u}^{A}
 :=\Phi_u\mathcal V_{\mathbb T,u}\Phi_u^{-1},
 \qquad
 \langle f,g\rangle_u
 :=\langle\Phi_u^{-1}f,\Phi_u^{-1}g\rangle.
\end{equation}
Then \eqref{eq:Dubrovin-P1-Hall-pairing} is equivalently
\begin{equation}\label{eq:Dubrovin-P1-conjugated-pairing}
 \frac{Z_{\mathbb P^1}^{\bullet}}{V(\mathbf t,u)}
 =
 \left\langle
 \mathcal V_{\mathbb T,u}^{A}e^{u^2p_1},
 e^{zu^2p_1}
 \right\rangle_u.
\end{equation}
This is the vertex-operator version of the Rees conjugation
\eqref{eq:Rees-conjugation} below.

Finally, the Hilbert-scheme interpretation is recovered directly from
the same scalar product.  On
\(X_n=\Hilb^n(\mathbb C^2)\), put
\begin{equation}\label{eq:Dubrovin-tautological-multiplicative-class}
 \mathscr A_{\boldsymbol\tau}({\mathcal O}^{[n]})
 :=\exp\left(\sum_{m\geq1}
       \tau_m m!\ch_m^A({\mathcal O}^{[n]})\right).
\end{equation}
Equations \eqref{eq:power-JM-equivariant-chern-character} and
\eqref{eq:LT-multitime-vertex-eigenvalue} identify its restriction at
\(I_\lambda\) with \(\sigma_1[\mathbb T\,uC_\lambda]\).  For the
anti-diagonal action \(s\cdot(x,y)=(sx,s^{-1}y)\), the tangent weights
are \(\{-uh(\square),uh(\square):\square\in\lambda\}\); hence
\begin{equation}\label{eq:Euler-hook-square}
 e_A(T_{I_\lambda}X_n)
 =(-1)^nu^{2n}H_\lambda^2,
 \qquad H_\lambda=\frac{n!}{f^\lambda}.
\end{equation}
Atiyah--Bott localization transforms
\eqref{eq:Dubrovin-P1-pairing-expanded} into
\begin{equation}\label{eq:P1-Hilbert-integral}
  {\quad
 \frac{Z_{\mathbb P^1}^{\bullet}}{V(\mathbf t,u)}
 =\sum_{n\geq0}Q^n
   \int_{\Hilb^n(\mathbb C^2)}^A
   \mathscr A_{\boldsymbol\tau}({\mathcal O}^{[n]}),
 \qquad Q=-zu^4.
 \quad}
\end{equation}
Since \(\Hilb^N(\mathbb C^2)\) is noncompact, the equivariant integral
in \eqref{eq:P1-Hilbert-integral} is, by definition, the fixed-point
localization sum in the fraction field \(\mathbb Q(u)\).
Stationary descendants first
give the completed-cycle eigenvalues already exhibited in
\eqref{eq:completed-cycle-vertex-spectrum}, and the Bernoulli
transformation turns them into tautological Chern characters; compare
\cite{OkounkovPandharipandeCompletedCycles}.  

\subsection{A conjugated \texorpdfstring{\(\W_{1+\infty}\)}{W(1+infinity)}
representation}\label{subsec:conjugated}

The equivariant parameter also clarifies the precise relation with
\(\W_{1+\infty}\).  Let \(\mathscr D_f\) be the simultaneous operator
of multiplication by \(f(\Xi_n)\) at \(u=1\), and suppose that
\(f\in\Sym_k\) is homogeneous.  By the vertex-operator construction
of \cite{LascouxThibon}, \(\mathscr D_f\) belongs to the completed
bosonic representation of \(U(\W_{1+\infty})\).  This follows first for
the power sums, and hence for every \(f\), since multiplication
operators compose according to multiplication of symmetric functions.

Recall the length operator \(\mathcal N\) from
\eqref{eq:length-operator}.
For a normally ordered monomial
\[
 A=p_{s_1}\cdots p_{s_a}
 \frac{\partial^b}
 {\partial p_{i_1}\cdots\partial p_{i_b}},
\]
the change of defect is \(\delta=b-a\), while
\[
 [\mathcal N,A]=(a-b)A=-\delta A.
\]
Consequently
\begin{equation}\label{eq:Rees-conjugation}
 u^{\mathcal N}Au^{-\mathcal N}=u^{-\delta}A,
 \qquad
 \mathscr D_f^{A}(u)
 =u^k u^{\mathcal N}\mathscr D_f u^{-\mathcal N},
\end{equation}
where \(\mathscr D_f^{A}(u)\) denotes equivariant multiplication by
the Rees-homogenized class \(u^kf(\Xi)\).  Indeed, a component which
raises the defect by \(\delta\) receives exactly the Rees weight
\(u^{k-\delta}\).  For \(k=1\), formula
\eqref{eq:Rees-conjugation} gives weight one to the join term and
weight \(u^2\) to the cut term, recovering
\eqref{eq:equivariant-rees-cut-join}.

After adjoining \(u^{-1}\), define
\begin{equation}\label{eq:conjugated-W-representation}
 \rho_u(X)=u^{\mathcal N}\rho(X)u^{-\mathcal N},
 \qquad X\in U(\W_{1+\infty}),
\end{equation}
where \(\rho\) is the usual bosonic representation.  Conjugation
preserves products and commutators, so \(\rho_u\) is again a
representation and
\[
 \mathscr D_f^{A}(u)
 \in \rho_u\bigl(\widehat{U(\W_{1+\infty})}\bigr)
       \otimes_{\mathbb Q}\mathbb Q[u,u^{-1}].
\]
Thus the generic equivariant fibre carries a conjugate of the standard
\(\W_{1+\infty}\) action.  The qualification ``conjugate'' is
essential: \(\mathcal N\) counts factors \(p_r\) and is not the usual
energy operator \(\sum_{r\geq1}r p_r\partial_{p_r}\).  Formula
\eqref{eq:Rees-conjugation} therefore does not by itself place the
equivariant operators in the unchanged image \(\rho(U(\W_{1+\infty}))\).

At \(u=0\) the conjugation is singular.  Its Rees extension nevertheless
has a regular special fibre, namely the maximal-defect component
\[
 \mathscr D_f^{A}(0)=\nabla_f.
\]
This is the associated-graded representation discussed in
Section~\ref{sec:Wsymbols}.

\section{The equivariant Lagrange basis}
\label{sec:equivariant-Lagrange}

We can now explain the appearance of the Lagrange basis without using
Macdonald's formula as its starting point.  The ordinary basis is the
genus-zero fibre of a canonical basis of the dual of the equivariant Rees
algebra.  

\subsection{The adjoint of Jucys--Murphy evaluation}

Fix \(n\), and let \(\rho\vdash n\).  Set
\[
 d(\rho)=n-\ell(\rho),\qquad
 \widetilde K_\rho=u^{d(\rho)}K_\rho.
\]
If \(f\in\Sym_k\) is homogeneous, then
\begin{equation}\label{eq:homogenized-JM-evaluation}
 u^k f(\Xi_n)
 =\sum_{\rho\vdash n}
 u^{k-d(\rho)}[K_\rho]f(\Xi_n)\,\widetilde K_\rho.
\end{equation}
Every nonzero exponent in this formula is a nonnegative even integer.
Indeed, a term of \(f(\Xi_n)\) is a word of length \(k\) in
transpositions, so
\[
 k\geq d(\rho),\qquad k\equiv d(\rho)\pmod2
\]
whenever it contributes to a permutation of type \(\rho\).

Let \(\widehat\Sym=\prod_{k\geq0}\Sym_k\) be the degree completion of
\(\Sym\), equipped degree by degree with the Hall scalar product.  We
define \(\mathbf G_\rho^{(n)}(u;X)\in\widehat\Sym[[u]]\) by
\begin{equation}\label{eq:def-equivariant-G-rho}
 \quad
 \left\langle f,\mathbf G_\rho^{(n)}(u)\right\rangle
 =u^{k-d(\rho)}[K_\rho]f(\Xi_n),
 \qquad f\in\Sym_k.\quad
\end{equation}
Thus \(\mathbf G_\rho^{(n)}\) represents the coefficient of
\(\widetilde K_\rho\) in the homogenized evaluation map
\eqref{eq:homogenized-JM-evaluation}.  Since symmetric polynomials in
the Jucys--Murphy elements generate the center, these elements realize
the basis dual to the Rees class basis inside the completed Fock
space.  More precisely, the evaluation map is surjective and its
adjoint embeds the dual of the Rees center into \(\widehat\Sym[[u]]\).

The definition has a closed form.  Write
\[
 \sigma_1[XY]
 =\exp\left(\sum_{r\geq1}\frac{p_r(X)p_r(Y)}r\right)
 =\sum_\lambda\frac{p_\lambda(X)p_\lambda(Y)}{z_\lambda}
\]
for the Cauchy kernel, and let
\(C_\lambda=\{j-i:(i,j)\in\lambda\}\) be the content alphabet.

\begin{theorem}[Character formula for the deformed dual basis]
\label{thm:equivariant-Lagrange-character}
For every \(\rho\vdash n\),
\begin{equation}\label{eq:equivariant-Lagrange-character}
 \mathbf G_\rho^{(n)}(u;X)
 =\frac{u^{-d(\rho)}}{n!}
  \sum_{\lambda\vdash n}
  (\dim\lambda)\chi^\lambda(\rho)\,
  \sigma_1[uXC_\lambda].
\end{equation}
Although the right-hand side is written with \(u^{-d(\rho)}\), it
belongs to \(\widehat\Sym[[u^2]]\).  Its component of degree \(k\)
vanishes unless \(k\geq d(\rho)\) and
\(k\equiv d(\rho)\pmod2\).
\end{theorem}

\begin{proof}
If a central element \(Z=\sum_\rho a_\rho K_\rho\) acts on
\(V^\lambda\) by the scalar \(Z(\lambda)\), character orthogonality
gives
\begin{equation}\label{eq:invert-central-eigenvalues}
 a_\rho=\frac1{n!}\sum_{\lambda\vdash n}
 (\dim\lambda)\chi^\lambda(\rho)Z(\lambda).
\end{equation}
For \(Z=f(\Xi_n)\), the Jucys--Murphy eigenvalue is
\(Z(\lambda)=f(C_\lambda)\).  On the other hand the reproducing
property of the Cauchy kernel says
\[
 \langle f(X),\sigma_1[uXC_\lambda]\rangle
 =u^k f(C_\lambda),\qquad f\in\Sym_k.
\]
Substitution in \eqref{eq:invert-central-eigenvalues} proves
\eqref{eq:equivariant-Lagrange-character}.  The final assertion also
follows directly from the parity argument preceding
\eqref{eq:def-equivariant-G-rho}.
\end{proof}
\subsection{The special fibre is the Lagrange basis}

For a reduced partition \(\mu\), recall the notation
\[
 \mu^+[n]
 =(\mu_1+1,\ldots,\mu_{\ell(\mu)}+1,
       1^{n-|\mu|-\ell(\mu)}),
\]
defined whenever \(n\geq N(\mu)=|\mu|+\ell(\mu)\).  Its defect is
\(|\mu|\).
The top Jucys--Murphy coefficient discussed earlier is
\begin{equation}\label{eq:MN-top-coefficient-recalled}
 [K_{\mu^+[n]}]m_\lambda(\Xi_n)
 =\langle m_\lambda,g_\mu\rangle,
 \qquad |\lambda|=|\mu|.
\end{equation}
Consequently Definition~\eqref{eq:def-equivariant-G-rho} immediately
gives
\begin{equation}\label{eq:G-special-fibre}
 \mathbf G_{\mu^+[n]}^{(n)}(0;X)=g_\mu(X).
\end{equation}
Here, the Lagrange basis does not arise from a
series-reversion problem.  It is forced as the fibre at \(u=0\) of
the basis dual to the equivariant class-sum basis. 

We can now separate the stable coefficients from the dependence on
the ambient weight \(n\).
Put
\[
 N(\mu)=|\mu|+\ell(\mu),\qquad q=n-N(\mu).
\]
In the Ivanov--Kerov algebra of partial permutations, let
\(A_{\mu,r}\) be the orbit sum whose nontrivial cycles have lengths
\(\mu_i+1\) and whose chosen support contains in addition exactly
\(r\) fixed points.  Forgetting the support gives
\begin{equation}\label{eq:partial-class-binomial-projection}
 A_{\mu,r}\longmapsto
 \binom{n-N(\mu)}r K_{\mu^+[n]}.
\end{equation}
Indeed, after the support of the nontrivial cycles has been fixed, one
only has to choose \(r\) points among the \(q\) fixed points of the
resulting permutation.

Let \(\Xi^{\mathrm{par}}\) denote the compatible family of partial
Jucys--Murphy elements.  Define the stable dual coefficients
\(\mathbf G_{\mu,r}(u;X)\) degree by degree by
\begin{equation}\label{eq:def-stable-partial-G}
 \bigl\langle f,\mathbf G_{\mu,r}(u)\bigr\rangle
 =u^{k-|\mu|}[A_{\mu,r}]f(\Xi^{\mathrm{par}}),
 \qquad f\in\Sym_k.
\end{equation}
The coefficient on the right is independent of the ambient symmetric
group as soon as it is large enough.  Projecting partial permutations
to ordinary permutations and using
\eqref{eq:partial-class-binomial-projection} gives 
\begin{equation}\label{eq:fixed-n-binomial-G}
 {\quad
 \mathbf G_{\mu^+[n]}^{(n)}(u)
 =\sum_{r\geq0}\binom{n-N(\mu)}r\mathbf G_{\mu,r}(u).
 \quad}
\end{equation}
In every homogeneous degree the sum is finite.  Thus all dependence on
\(n\) comes from forgetting how many auxiliary fixed points were
visited by the factorization; equivalently, it is the dual
manifestation of the degree-zero size variable \(p_1^\#\).

The proper stable projection is the term with no marked fixed point:
\begin{equation}\label{eq:proper-stable-G}
 {\quad
 \mathbf G_\mu^{\mathrm{prop}}(u)
 :=\mathbf G_{\mu,0}(u)
 =\mathbf G_{\mu^+[N(\mu)]}^{(N(\mu))}(u).
 \quad}
\end{equation}
This gives the stable basis independent of the ambient weight.  Indeed,
\[
 \mathbf G_\mu^{\mathrm{prop}}(u)=g_\mu+O(u^2),
\]
so the change from the Lagrange basis is unitriangular for the
\(u\)-adic filtration.  If
\(P_\mu(q)=\mathbf G_{\mu^+[N(\mu)+q]}^{(N(\mu)+q)}\), then
\eqref{eq:fixed-n-binomial-G} is its Newton expansion
\[
 P_\mu(q)=\sum_{r\geq0}\binom qr\mathbf G_{\mu,r}(u),
 \qquad \mathbf G_\mu^{\mathrm{prop}}(u)=P_\mu(0).
\]
One may therefore use either the proper basis
\((\mathbf G_{\mu,0})_\mu\), indexed by reduced partitions, or the
finer stable family \((\mathbf G_{\mu,r})_{\mu,r}\), which remembers
the fixed points visited and subsequently returned.  For the connected
generator \(\mu=(m)\), the minimal weight is \(n=m+1\); we now treat
this case completely.

\subsection{The connected deformation and the hook Schur formula}

Define
\begin{equation}\label{eq:def-connected-Gn}
 \mathbf G_n(u;X)
 :=\mathbf G_{(n+1)}^{(n+1)}(u;X)
 =\sum_{g\geq0}u^{2g}G_{n,g}(X),
 \qquad G_{n,g}\in\Sym_{n+2g}.
\end{equation}
By \eqref{eq:G-special-fibre}, \(G_{n,0}=g_n\).
The character of an \((n+1)\)-cycle vanishes outside the hooks, and
\[
 \chi^{(n+1-r,1^r)}((n+1))=(-1)^r,\qquad
 \dim(n+1-r,1^r)=\binom nr.
\]
The content alphabet of this hook is
\[
 C_{n,r}=\{0,1,\ldots,n-r\}\cup\{-1,-2,\ldots,-r\}.
\]
Theorem~\ref{thm:equivariant-Lagrange-character} therefore becomes
the following finite formula.

\begin{corollary}[Hook Schur formula]
\label{cor:equivariant-Lagrange-hook}
For every \(n\geq1\),
\begin{equation}\label{eq:equivariant-Lagrange-hook}
 \mathbf G_n(u;X)
 =\frac{u^{-n}}{(n+1)!}
  \sum_{r=0}^{n}(-1)^r\binom nr\,
  \sigma_1[uXC_{n,r}].
\end{equation}
\end{corollary}

Equivalently, the coefficients are given directly by
\begin{equation}\label{eq:Gng-monomial-moments}
 \langle m_\lambda,G_{n,g}\rangle
 =[K_{(n+1)}]m_\lambda(\Xi_{n+1}),
 \qquad |\lambda|=n+2g.
\end{equation}
These integers count monotone transposition words of signature
\(\lambda\) whose product is a fixed long cycle
\cite{MatsumotoNovak,GouldenGuayPaquetNovak0}.  Formula
\eqref{eq:Gng-monomial-moments} also proves positivity in the basis
dual to the monomial basis.

Here are the first examples, in power-sum coordinates:
\begin{align*}
 \mathbf G_1(u)
 &=p_1+u^2h_3+u^4h_5+O(u^6),\\
 \mathbf G_2(u)
 &=\frac12p_2+\frac32p_1^2\\
 &\quad+u^2\left(
  \frac54p_4+3p_3p_1+\frac78p_2^2\right.\\
 &\hspace{43mm}\left.
  +\frac{15}4p_2p_1^2+\frac98p_1^4\right)+O(u^4),\\
 \mathbf G_3(u)
 &=\frac13p_3+2p_2p_1+\frac83p_1^3\\
 &\quad+u^2\left(
 3p_5+10p_4p_1+5p_3p_2+\frac{50}3p_3p_1^2\right.\\
 &\hspace{32mm}\left.
 +10p_2^2p_1+20p_2p_1^3+\frac{16}3p_1^5
 \right)+O(u^4).
\end{align*}
The constant terms are respectively \(g_1,g_2,g_3\).

For example, the full-cycle monotone Hurwitz formula gives
\begin{equation}\label{eq:full-cycle-monotone-product}
 \sum_{g\geq0}
 [K_{(n+1)}]h_{n+2g}(\Xi_{n+1})q^g
 =\operatorname{Cat}_n
  \prod_{j=1}^{n}\frac1{1-j^2q},
\end{equation}
where \(q=u^2\) and
\(\operatorname{Cat}_n=(n+1)^{-1}\binom{2n}{n}\).  At \(q=0\) this
reduces to the Catalan coefficient of the ordinary Lagrange function;
the remaining factors record all higher-genus corrections.

\subsection{A fermionic derivation of the product formula}

Formula~\eqref{eq:full-cycle-monotone-product}, which is also due to
Matsumoto and Novak, can be recovered directly from a KP
\(\tau\)-function.  
We use the following elementary part of the fermionic method of Zhou
\cite{ZhouKP}.  Let
\[
 Z=\sum_\lambda \langle s_\lambda\rangle_Zs_\lambda
\]
be a KP \(\tau\)-function normalized by
\(\langle1\rangle_Z=1\).  In the big cell of the Sato Grassmannian it
has a fermionic expression
\[
 Z=\exp\!\left(\sum_{a,b\geq0}A_{a,b}
       \psi_{a+1}\psi^*_{-b}\right)|0\rangle .
\]
The sign in
\[
 \psi_{a+1}\psi^*_{-b}|0\rangle
   =(-1)^b |(a\mid b)\rangle
\]
shows that its normalized two-point function is
\begin{equation}\label{eq:Zhou-two-point-hooks}
 \langle\psi(x)\psi^*(y)\rangle_Z
 =1+\sum_{a,b\geq0}(-1)^b
   \langle s_{(a\mid b)}\rangle_Z x^{a+1}y^b.
\end{equation}
All higher connected correlators can then be obtained from this kernel
by Wick's rule.  On the diagonal, the Murnaghan--Nakayama identity
\[
 p_N=\sum_{b=0}^{N-1}(-1)^b
       s_{(N-1-b\mid b)}
\]
turns \eqref{eq:Zhou-two-point-hooks} into
\begin{equation}\label{eq:Zhou-diagonal-power-sums}
 \langle\psi(x)\psi^*(x)\rangle_Z
 =1+\sum_{N\geq1}\langle p_N\rangle_Zx^N.
\end{equation}
Thus a one-point power-sum correlator is determined entirely by the
hook coefficients of \(Z\).

We apply this observation to
\begin{equation}\label{eq:tau-complete-contents}
 Z_H(v,z)=\mathcal H(v)e^{zp_1},
 \qquad
 \mathcal H(v)s_\lambda
 =\prod_{\square\in\lambda}
   \frac1{1-vc(\square)}s_\lambda,
\end{equation}
where \(c(\square)=j-i\) is the ordinary content.  Here \(v\) is the
generating variable, while \(u\) remains the Rees parameter.  Since
\[
 e^{zp_1}=\sum_\lambda
  \frac{z^{|\lambda|}\dim\lambda}{|\lambda|!}s_\lambda,
\]
and a hook \((a\mid b)=(a+1,1^b)\) has dimension
\(\binom{a+b}{a}\) and content alphabet
\(\{0,1,\ldots,a\}\cup\{-1,\ldots,-b\}\), we obtain
\begin{equation}\label{eq:hook-average-complete-contents}
 \langle s_{(a\mid b)}\rangle_{Z_H}
 =\frac{z^{a+b+1}}{(a+b+1)!}\binom{a+b}{a}
   \frac1{\displaystyle
    \prod_{i=1}^{a}(1-iv)
    \prod_{j=1}^{b}(1+jv)}.
\end{equation}
Consequently, for \(N\geq1\),
\begin{align}
 \langle p_N\rangle_{Z_H}
 &=\frac{z^N}{N!}\sum_{b=0}^{N-1}(-1)^b
   \binom{N-1}{b}
   \frac1{\displaystyle
    \prod_{i=1}^{N-1-b}(1-iv)
    \prod_{j=1}^{b}(1+jv)}                                      \notag\\
 &=z^N\operatorname{Cat}_{N-1}
   \frac{v^{N-1}}
   {\displaystyle\prod_{j=1}^{N-1}(1-j^2v^2)}.
 \label{eq:Zhou-MN-correlator}
\end{align}
For completeness, the last simplification is the finite-difference
identity
\begin{equation}\label{eq:finite-difference-MN}
 \sum_{k=0}^{N-1}\binom{N-1}{k}
 \frac{(-1)^k}
 {(w-k)(w-k+1)\cdots(w+N-1-k)}
 =\delta^{N-1}\!\left(\frac1{(w)_N}\right),
\end{equation}
where \((w)_N=w(w+1)\cdots(w+N-1)\) and
\(\delta F(w)=F(w)-F(w-1)\).  More explicitly,
\[
 \delta^{N-1}\!\left(\frac1{(w)_N}\right)
 =(-1)^{N-1}\frac{(2N-2)!}{(N-1)!}
   \frac1{\prod_{j=-(N-1)}^{N-1}(w+j)}.
\]
Indeed, after setting \(w=v^{-1}\) and replacing
\(k\) by \(N-1-b\), the sum in the first line of
\eqref{eq:Zhou-MN-correlator}, before the factor \(z^N/N!\), is
\[
 (-1)^{N-1}v^{-N}
 \delta^{N-1}\!\left(\frac1{(w)_N}\right)
 \bigg|_{w=v^{-1}}.
\]
The displayed evaluation and
\((2N-2)!/((N-1)!N!)=\operatorname{Cat}_{N-1}\) give its second
line.  Equivalently,
one may put the summands in the first line of
\eqref{eq:Zhou-MN-correlator} over their common denominator
\(\prod_{j=1}^{N-1}(1-j^2v^2)\).

It remains to identify the correlator with the coefficient in
\eqref{eq:full-cycle-monotone-product}.  Expanding the eigenvalue in
\eqref{eq:tau-complete-contents} gives
\[
 \prod_{\square\in\lambda}\frac1{1-vc(\square)}
 =\sum_{r\geq0}h_r(C_\lambda)v^r.
\]
The Frobenius character formula therefore yields
\begin{equation}\label{eq:power-correlator-long-cycle}
 z^{-N}\langle p_N\rangle_{Z_H}
 =\sum_{r\geq0}[K_{(N)}]h_r(\Xi_N)v^r.
\end{equation}
Parity and the defect bound force \(r=N-1+2g\).  Substituting
\(N=n+1\) and \(q=v^2\) in
\eqref{eq:Zhou-MN-correlator}--\eqref{eq:power-correlator-long-cycle},
and dividing by \(v^n\), gives exactly
\eqref{eq:full-cycle-monotone-product}.  This product formula is thus
the diagonal two-point function of the hypergeometric KP
\(\tau\)-function \(Z_H\); the Catalan term is its lowest, or
genus-zero, coefficient.

\subsection{The deformed incidence coproduct}

Let
\[
 K_\rho K_\sigma
 =\sum_{\tau\vdash n}a_{\rho\sigma}^{\tau}(n)K_\tau.
\]
Dualizing the Rees product \eqref{eq:rees-class-product} gives the
coproduct
\begin{equation}\label{eq:deformed-G-coproduct}
 \Delta_u\mathbf G_\tau^{(n)}
 =\sum_{\rho,\sigma\vdash n}
 a_{\rho\sigma}^{\tau}(n)
 u^{d(\rho)+d(\sigma)-d(\tau)}
 \mathbf G_\rho^{(n)}\otimes\mathbf G_\sigma^{(n)}.
\end{equation}

Take \(\tau=(n+1)\), and fix a long cycle \(\gamma\).  A contribution
to \(a_{\rho\sigma}^{(n+1)}\) is a factorization
\(\alpha\beta=\gamma\), with \(\alpha,\beta\) of types
\(\rho,\sigma\).  The subgroup generated by \(\alpha,\beta\) is
transitive because it contains \(\gamma\).  The Riemann--Hurwitz
formula reads
\begin{equation}\label{eq:genus-from-defect}
 d(\rho)+d(\sigma)-n=2g.
\end{equation}
Consequently the Rees weight in
\eqref{eq:deformed-G-coproduct} is exactly \(u^{2g}=q^g\).  The
equivariant parameter counts handles.

For \(u=0\), only genus-zero, or minimal, factorizations survive.
They are canonically indexed by noncrossing partitions:
\[
 \pi\in NC_{n+1}
 \longmapsto
 \alpha_\pi\,\alpha_{K(\pi)}=\gamma,
\]
where \(K(\pi)\) is the Kreweras complement.  Thus
\eqref{eq:deformed-G-coproduct} specializes to the coproduct of the
total interval in the reduced incidence coalgebra of $NC_{n+1}$
\begin{equation}\label{eq:NC-total-interval-coproduct}
 \Delta g_n
 =\sum_{\pi\in NC_{n+1}}
 [0_{n+1},\pi]\otimes[\pi,1_{n+1}].
\end{equation}
Moreover,
\[
 [0_{n+1},\pi]\simeq\prod_{B\in\pi}NC_{|B|},
\]
which forces the multiplicativity
\(g_\mu=\prod_i g_{\mu_i}\).  The classical Lagrange functional
equation is simply the generating-series form of this interval
decomposition.  

At \(u=1\), formula \eqref{eq:deformed-G-coproduct} includes every
factorization and is the coproduct dual to the full center.  For
\(u\neq0\), the multiplicative formula
\(\mathbf G_\mu=\prod_i\mathbf G_{\mu_i}\) must not be expected:
positive-genus factorizations can connect distinct genus-zero
components.  The connected terms are obtained instead by the usual
logarithm/cumulant decomposition.  In this sense
\(\mathbf G_n(u)\) is a higher-genus, or quantum, Lagrange function,
and \eqref{eq:deformed-G-coproduct} is a genus deformation of the
reduced incidence coalgebra of noncrossing partitions.

\subsection{Linear equations for the deformed Lagrange functions}

Put
\[
 H(v):=\sigma_1[vX]
 =\exp\left(\sum_{k\geq1}\frac{v^kp_k(X)}k\right)
\]
and introduce two auxiliary series
\begin{align}
 \Psi_+(z;u)
 &=\sum_{a\geq0}\frac{z^a}{a!u^a}
   \prod_{i=1}^aH(iu),\label{eq:Psi-plus-G}\\
 \Psi_-(z;u)
 &=\sum_{b\geq0}\frac{(-z)^b}{b!u^b}
   \prod_{j=1}^bH(-ju).\label{eq:Psi-minus-G}
\end{align}
Although the two factors separately contain negative powers of \(u\),
their product is regular.

\begin{proposition}\label{prop:deformed-G-linear-system}
With \(\mathbf G_0(u)=1\), one has
\begin{equation}\label{eq:deformed-G-wave-factorization}
 \frac{\partial}{\partial z}
 \left(\sum_{n\geq0}\mathbf G_n(u)z^{n+1}\right)
 =\Psi_+(z;u)\Psi_-(z;u).
\end{equation}
If \(D=z\partial_z\) and
\(S_k(a)=1^k+\cdots+a^k\), then
\begin{equation}\label{eq:Psi-content-flows}
 \frac{\partial\Psi_\pm}{\partial p_k}
 =\frac{(\pm u)^k}{k}S_k(D)\Psi_\pm,
\end{equation}
and
\begin{align}
 uD\Psi_+
 &=zH\bigl(u(D+1)\bigr)\Psi_+,
 \label{eq:Psi-plus-quantum-Lagrange}\\
 uD\Psi_-
 &=-zH\bigl(-u(D+1)\bigr)\Psi_-.
 \label{eq:Psi-minus-quantum-Lagrange}
\end{align}
\end{proposition}

\begin{proof}
The hook formula \eqref{eq:equivariant-Lagrange-hook} and the
multiplicativity of the Cauchy kernel give
\[
 \sigma_1[uXC_{n,r}]
 =\prod_{i=1}^{n-r}H(iu)\prod_{j=1}^{r}H(-ju).
\]
Taking the coefficient of \(z^n\) in the product of
\eqref{eq:Psi-plus-G} and \eqref{eq:Psi-minus-G} proves
\eqref{eq:deformed-G-wave-factorization}.  On its term of index \(a\),
differentiation with respect to \(p_k\) multiplies by
\[
 \frac{u^k}{k}\sum_{i=1}^ai^k;
\]
the negative factor gives the same formula with \(u\) replaced by
\(-u\).  This proves \eqref{eq:Psi-content-flows}.  Finally, the ratios
of two successive coefficients are
\[
 ua\,[z^a]\Psi_+=H(au)[z^{a-1}]\Psi_+,
 \qquad
 ub\,[z^b]\Psi_-=-H(-bu)[z^{b-1}]\Psi_-,
\]
which are precisely \eqref{eq:Psi-plus-quantum-Lagrange} and
\eqref{eq:Psi-minus-quantum-Lagrange}.
\end{proof}

At \(u=0\), the left-hand side of
\eqref{eq:deformed-G-wave-factorization} specializes to the derivative
of the ordinary Lagrange series
\[
 G(z)=\sum_{n\geq0}g_nz^{n+1},
 \qquad G=zH(G).
\]
Thus the scalar Lagrange equation is the regular special fibre of the
factorized linear system above.

\subsection{Some explicit equivariant coefficients}

Write 
\[
 \beta_\rho^A:=\Theta_n(\widetilde K_\rho),
\]
where $\Theta_n$ is defined in Theorem \ref{thm:equivariant-rees}.
If \(f\in\Sym_k\), Definition~\eqref{eq:def-equivariant-G-rho}
has the geometric interpretation
\begin{equation}\label{eq:G-as-equivariant-coordinate}
 [\beta_\rho^A]\,f(x_1,\ldots,x_n)
 =\langle f,\mathbf G_\rho^{(n)}(u)\rangle,
\end{equation}
where the bracket denotes the coefficient in the equivariant class
basis \((\beta_\rho^A)_{\rho\vdash n}\).

For the long cycle, the hook Schur formula yields a finite multitime
expression:
\begin{align}
 &[\beta_{(n)}^A]\,
 \exp\left(\sum_{m\geq1}t_m\,m!\ch_m^A({\mathcal O}^{[n]})\right)
 \notag\\
 &\qquad=
 \frac{u^{1-n}}{n!}
 \sum_{r=0}^{n-1}(-1)^r\binom{n-1}{r}
 \exp\left(\sum_{m\geq1}t_mu^mp_m(C_{n-1,r})\right).
 \label{eq:long-cycle-multitime-chern}
\end{align}
In particular, since
\(p_1(C_{n-1,r})=n(n-1-2r)/2\),
\begin{equation}\label{eq:long-cycle-exp-c1-sinh}
  {\quad
 [\beta_{(n)}^A]e^{t c_1^A({\mathcal O}^{[n]})}
 =\frac1{n!}
 \left(\frac{2\sinh(nut/2)}u\right)^{n-1}.
 \quad}
\end{equation}
For \(n=2,3,4\), the right-hand side begins respectively as
\begin{align*}
 &t+\frac16u^2t^3+O(u^4),\\
 &\frac32t^2+\frac98u^2t^4+O(u^4),\\
 &\frac83t^3+\frac{16}3u^2t^5+O(u^4).
\end{align*}
The special fibre of \eqref{eq:long-cycle-exp-c1-sinh} is the Cayley
coefficient \(n^{n-1}t^{n-1}/n!\).

There are equally simple Chern and Segre classes examples.  Jucys' identity
gives
\begin{equation}\label{eq:long-cycle-top-chern}
 [\beta_{(n)}^A]c_{n-1}^A({\mathcal O}^{[n]})=1.
\end{equation}
Since \(h_k(x)=(-1)^ks_k({\mathcal O}^{[n]})\), where \(s_k\) is the
Segre class, \eqref{eq:full-cycle-monotone-product} gives
\begin{equation}\label{eq:long-cycle-equivariant-segre}
  {\quad
 \sum_{g\geq0}[\beta_{(n)}^A]
 h_{n-1+2g}(x_1,\ldots,x_n)
 =\operatorname{Cat}_{n-1}
  \prod_{j=1}^{n-1}\frac1{1-j^2u^2}.
 \quad}
\end{equation}

\section{The fixed scheme of the symmetric product}
\label{sec:Hikita-fixed-scheme}

There is a second, quite different geometric model for the ordinary
cohomology of the affine-plane Hilbert scheme.  It does not use the
torus-fixed monomial ideals of \(\Hilb^n(\A^2)\).  Instead, it uses the
scheme-theoretic fixed locus of the anti-diagonal torus on the
\emph{symmetric product} \(\operatorname{Sym}^n(\A^2)\).  Hikita's
theorem identifies its coordinate ring with
\(H^*(\Hilb^n(\A^2))\) \cite{Hikita}.  The resulting description is
particularly well suited to the present paper: its natural basis is
indexed by reduced cycle types, and its simplest generators are sent
to the one-cycle classes \(c_k\).

\subsection{Why a non-reduced fixed scheme appears}

Let
\[
 Y_n=\operatorname{Sym}^n(\A^2)
     =\operatorname{Spec}
       \C[x_1,\ldots,x_n,y_1,\ldots,y_n]^{\Sn_n}
\]
and let \(T=\C^\times\) act by
\begin{equation}\label{eq:Hikita-antidiagonal-action}
 t\cdot(x_i,y_i)=(t^{-1}x_i,ty_i).
\end{equation}
If an affine scheme \(Y=\operatorname{Spec}R\) is equipped with a
torus action, its fixed-point \emph{scheme} \(Y^T\) is defined by
quotienting \(R\) by the ideal generated by all nonzero weight
spaces.  
This is stronger than taking
the reduced set of fixed closed points.

In the present case the reduced fixed locus carries almost no
information: it is supported at the cycle \(n[0]\).  The nilpotent
thickening at that point is nevertheless large.  Hikita's theorem is
the graded algebra isomorphism
\begin{equation}\label{eq:Hikita-theorem}
 H^*(\Hilb^n(\A^2);\C)
 \simeq \C[Y_n^T].
\end{equation}
The grading on the right is induced by the simultaneous contracting
action
\[
 s\cdot(x_i,y_i)=(s^{-1}x_i,s^{-1}y_i).
\]
Thus ordinary cohomology is encoded by infinitesimal functions at one
fixed cycle, rather than by the isolated fixed points of the torus on
the resolution.

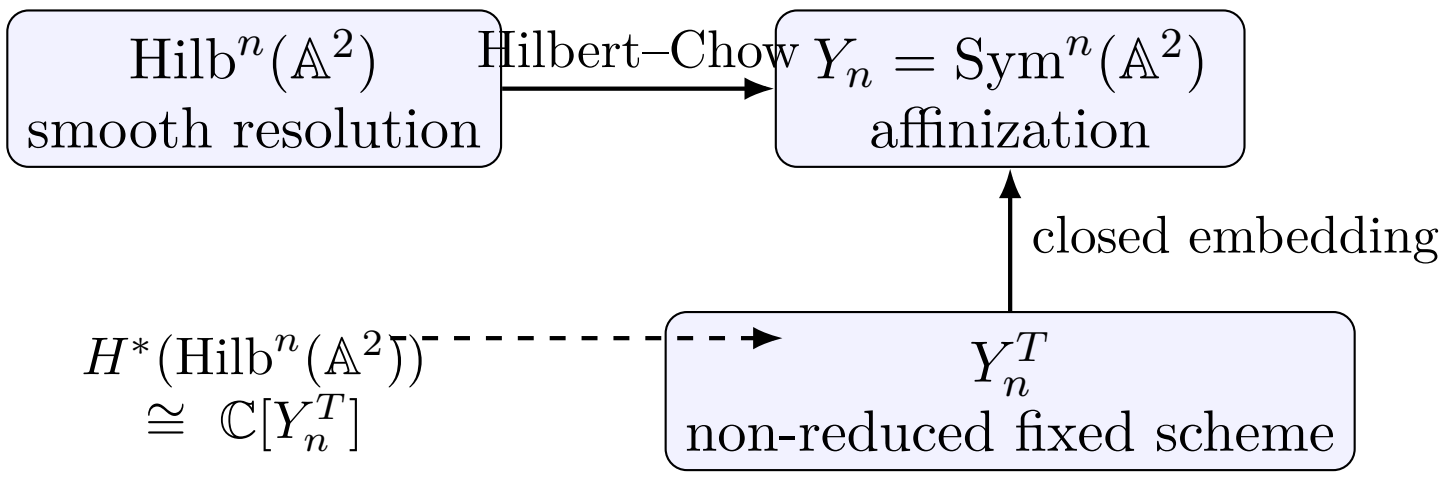
\begin{figure}[ht]
\centering
\begin{tikzpicture}[
 box/.style={rounded corners,draw,fill=blue!5,
             minimum width=31mm,minimum height=10mm,align=center},
 arr/.style={-{Latex[length=2mm]},thick}]
 \node[box] (h) at (0,0) {$\Hilb^n(\A^2)$\\smooth resolution};
 \node[box] (s) at (5.0,0) {$Y_n=\operatorname{Sym}^n(\A^2)$\\affinization};
 \node[box] (f) at (5.0,-2.0) {$Y_n^T$\\non-reduced fixed scheme};
 \draw[arr] (h)--node[above,font=\small] {Hilbert--Chow} (s);
 \draw[arr] (f)--node[right,font=\small] {closed embedding} (s);
 \node[align=center,font=\small] at (0,-2.0)
 {$H^*(\Hilb^n(\A^2))$\\$\cong\ \C[Y_n^T]$};
 \draw[arr,dashed] (0.9,-1.65)--(3.5,-1.65);
\end{tikzpicture}
\caption{Hikita's model.  The cohomology of the resolution is the
coordinate ring of a non-reduced fixed scheme in its affinization.}
\label{fig:Hikita-diagram}
\end{figure}

\subsection{MacMahon symmetric functions}

A \emph{bipartite partition} is an unordered sequence
\[
 \Lambda=((a_1,b_1),\ldots,(a_r,b_r)),
 \qquad (a_i,b_i)\in\N^2\setminus\{(0,0)\}.
\]
The associated monomial multisymmetric function is
\begin{equation}\label{eq:MacMahon-monomial}
 m_\Lambda
 =\sum x_{i_1}^{a_1}y_{i_1}^{b_1}\cdots
        x_{i_r}^{a_r}y_{i_r}^{b_r},
\end{equation}
where the sum is over distinct indices and equal monomials occur only
once.  These functions form a basis of the inverse limit
\begin{equation}\label{eq:MacMahon-ring}
 \mathscr M
 =\varprojlim_n
 \C[x_1,\ldots,x_n,y_1,\ldots,y_n]^{\Sn_n},
\end{equation}
the ring of MacMahon symmetric functions.  It is freely generated by
the multisymmetric power sums
\[
 m_{(a,b)}=\sum_i x_i^ay_i^b.
\]

The weight of \(m_{(a,b)}\) for
\eqref{eq:Hikita-antidiagonal-action} is \(b-a\).  Let
\begin{equation}\label{eq:MacMahon-fixed-quotient}
 \overline{\mathscr M}
 =\mathscr M/\langle m_{(a,b)}:a\ne b\rangle.
\end{equation}
Hikita proves
\begin{equation}\label{eq:MacMahon-fixed-polynomial}
 \overline{\mathscr M}
 \simeq \C[m_{(1,1)},m_{(2,2)},\ldots].
\end{equation}
At finite \(n\), one further quotients by the span of the
\(m_\Lambda\) with \(\ell(\Lambda)>n\).  Hence
\begin{equation}\label{eq:Hikita-finite-quotient}
 \C[Y_n^T]
 \simeq
 \mathscr M/
 \langle m_{(a,b)}\ (a\ne b),\;
          m_\Lambda\ (\ell(\Lambda)>n)\rangle.
\end{equation}
Although only the diagonal generators survive freely in the stable
quotient, one must retain the full multisymmetric multiplication when
deriving the finite relations.  Simply replacing every off-diagonal
generator by zero before multiplying would lose precisely the
nilpotent information carried by the fixed scheme.

\subsection{The reduced-cycle basis}

Let \(\lambda=(\lambda_1,\ldots,\lambda_\ell)\) be a reduced
cycle type,  satisfying
\begin{equation}\label{eq:Hikita-range}
 |\lambda|+\ell(\lambda)\leq n.
\end{equation}
Define
\begin{equation}\label{eq:Hikita-q-lambda}
 q_\lambda
 :=(-1)^{|\lambda|}
 \overline m_{(\lambda_1,0)\cdots(\lambda_\ell,0)
                    (0,1)^{|\lambda|}}
 \in\C[Y_n^T].
\end{equation}
Here the bar denotes the image in the fixed-scheme quotient.
We shall now derive directly, from the Lagrange description of the
top Farahat--Higman algebra, that the elements \(q_\lambda\) correspond
to the reduced class sums \(c_\lambda\).  Thus, once the
Lehn--Sorger theorem is admitted, no further geometric input
is needed to prove \eqref{eq:Hikita-theorem}.

\subsection{Balanced blocks and the dual Lagrange transform}

Put
\[
 d_k=\overline m_{(k,k)}=\sum_i(x_i y_i)^k.
\]
For \(B\subseteq[\ell]\), write
\(\lambda_B=\sum_{i\in B}\lambda_i\), and let
\(a_r(\lambda)\) be the multiplicity of \(r\) in \(\lambda\).
Denote by \(\Pi_\ell\) the lattice of set partitions of
\([\ell]=\{1,\ldots,\ell\}\).

\begin{proposition}[Balanced-block formula]
\label{prop:Hikita-balanced-blocks}
In \(\overline{\mathscr M}\),
\begin{equation}\label{eq:Hikita-balanced-block-formula}
 q_\lambda=
 \frac1{\prod_{r\geq1}a_r(\lambda)!}
 \sum_{\pi\in\Pi_\ell}(-1)^{\ell-|\pi|}
 \prod_{B\in\pi}
 \frac{(\lambda_B+|B|-1)!}{\lambda_B!}\,d_{\lambda_B}.
\end{equation}
The same polynomial, after the substitution \(d_k\mapsto p_k\), is
the element \(c_\lambda=\mathcal T(m_\lambda)\) of the symmetric-
function realization of the top Farahat--Higman algebra.
\end{proposition}

\begin{proof}
Label the
\(\ell+|\lambda|\) vectors
\[
 (\lambda_1,0),\ldots,(\lambda_\ell,0),
 \underbrace{(0,1),\ldots,(0,1)}_{|\lambda|\text{ copies}}.
\]
For arbitrary labelled vectors \(v_1,\ldots,v_s\), M\"obius inversion
on the lattice of set partitions gives
\begin{equation}\label{eq:labelled-distinct-indices}
 \sum_{i_1,\ldots,i_s\ {\mathrm{distinct}}}
 z_{i_1}^{v_1}\cdots z_{i_s}^{v_s}
 =\sum_{\rho\in\Pi_s}
   \prod_{C\in\rho}
   (-1)^{|C|-1}(|C|-1)!\,
   p_{\sum_{j\in C}v_j}.
\end{equation}
Here \(z_i^{(a,b)}=x_i^ay_i^b\) and
\(p_{(a,b)}=m_{(a,b)}\).

Modulo the nonzero-weight power sums, a block \(C\) in
\eqref{eq:labelled-distinct-indices} survives only when the sum of its
vectors is \((k,k)\).  It must therefore contain a nonempty set
\(B\subseteq[\ell]\) of horizontal vectors and exactly
\(\lambda_B\) of the labelled vectors \((0,1)\).  Its contribution is
\[
 (-1)^{|B|+\lambda_B-1}
 (|B|+\lambda_B-1)!\,d_{\lambda_B}.
\]
For a fixed \(\pi\in\Pi_\ell\), the vertical labels can be distributed
among its blocks in
\[
 \frac{|\lambda|!}{\prod_{B\in\pi}\lambda_B!}
\]
ways.  Finally, the labelled sum counts each monomial
\(|\lambda|!\prod_r a_r(\lambda)!\) times.  Dividing by this number
and including the sign \((-1)^{|\lambda|}\) in the definition of
\(q_\lambda\) yields \eqref{eq:Hikita-balanced-block-formula}.

The second assertion is now immediate from
\eqref{eq:dual-Lagrange-set-partitions}, 
whose derivation  was given in
Section~\ref{subsec:Lagrange-changes-of-basis}.  Formula
\eqref{eq:Hikita-balanced-block-formula} becomes precisely
\eqref{eq:dual-Lagrange-set-partitions} under the substitution
\(d_k\mapsto p_k\).
\end{proof}

For example, apply \eqref{eq:labelled-distinct-indices} to the labelled vectors
\[
 (k,0),(0,1)_1,\ldots,(0,1)_k.
\]
Modulo the nonzero-weight power sums, the only surviving set partition
has a single block.  Its M\"obius coefficient is
\((-1)^k k!\), whereas forgetting the labels of the \(k\) identical
vertical vectors divides the left-hand side by \(k!\).  Hence
\[
 \overline m_{(k,0)(0,1)^k}=(-1)^k d_k.
\]
The one-part specialization of
\eqref{eq:Hikita-q-lambda} and
\eqref{eq:Hikita-balanced-block-formula} is therefore
\begin{equation}\label{eq:Hikita-diagonal-reduction}
 q_{(k)}
 =(-1)^k\overline m_{(k,0)(0,1)^k}
 =d_k=\overline m_{(k,k)}.
\end{equation}
Thus the assignment
\begin{equation}\label{eq:Hikita-stable-map}
 \psi_\infty:\overline{\mathscr M}\longrightarrow\mathcal G_\C,
 \qquad d_k\longmapsto c_k,
\end{equation}
is an isomorphism of polynomial algebras and Proposition
\ref{prop:Hikita-balanced-blocks} gives
\begin{equation}\label{eq:Hikita-stable-basis-dictionary}
 \psi_\infty(q_\lambda)=c_\lambda.
\end{equation}

\subsection{Finite weight and a direct proof of Hikita's theorem}

We can now show that the stable isomorphism descends to weight
\(n\).  

\begin{lemma}[Support-triangular reduction]
\label{lem:Hikita-support-triangular}
Every zero-weight monomial \(\overline m_\Lambda\) is a linear
combination of elements \(q_\nu\) satisfying
\[
 |\nu|+\ell(\nu)\geq\ell(\Lambda).
\]
Consequently the kernel of
\(\overline{\mathscr M}\to\C[Y_n^T]\) is spanned by the
\(q_\nu\) for which \(|\nu|+\ell(\nu)>n\).
\end{lemma}

\begin{proof}
The first assertion is an elementary straightening procedure.  If a
zero-weight bipartite partition \(\Lambda\) is not already of the form
\((\nu,0)(0,1)^{|\nu|}\), choose a pair \((a,b)\neq(0,1)\) with
\(b>0\), and write \(\Lambda=(a,b)\Lambda'\).  In the fixed-scheme
quotient,
\[
 0=\overline m_{(0,1)}\,
   \overline m_{(a,b-1)\Lambda'}.
\]
Expanding this product either puts \((0,1)\) on a new index or merges
it with one of the existing pairs.  The coefficient of
\(\overline m_{(a,b)\Lambda'}\) is nonzero, so this relation solves
for that term.  Every term on the other side has at least
\(\ell(\Lambda)\) indices before the final straightening.  Induction
on
\[
 \sum_{(a,b)\in\Lambda}a-\mathop{\rm number}\{(0,1)\text{ in }\Lambda\}
\]
terminates at the required monomials.  It also preserves the displayed
lower bound on their minimal support.

In \(n\) pairs of variables all monomial multisymmetric functions of
length greater than \(n\) vanish.  The first assertion shows that their
images are combinations of \(q_\nu\) with
\(|\nu|+\ell(\nu)>n\).  Conversely, the defining representative of
such a \(q_\nu\) itself uses \(|\nu|+\ell(\nu)>n\) distinct indices
and therefore vanishes.  This proves the second assertion.
\end{proof}

Let \(\mathcal G_n\) denote the quotient of \(\mathcal G\) in which
\(c_\lambda=0\) when \(|\lambda|+\ell(\lambda)>n\).  It is the
top-degree center \(\gr Z(\C[\Sn_n])\).  Lemma
\ref{lem:Hikita-support-triangular} shows that
\eqref{eq:Hikita-stable-map} induces an isomorphism
\begin{equation}\label{eq:Hikita-finite-algebra-isomorphism}
 \psi_n:\C[Y_n^T]\xrightarrow{\ \sim\ }
 \gr Z(\C[\Sn_n]),
 \qquad
 \psi_n(q_\lambda)=c_\lambda(n).
\end{equation}
Indeed, the admissible \(q_\lambda\) span the source and their images
are the class basis of the target, so they are also linearly
independent.  Composing \(\psi_n\) with the Lehn--Sorger
isomorphism recalled in Section~\ref{sec:LS} proves
\eqref{eq:Hikita-theorem}.  The proof after Lehn--Sorger is thus
entirely algebraic: its two ingredients are M\"obius inversion for
distinct multisymmetric indices and the dual Lagrange transform.

In particular,
\begin{equation}\label{eq:Hikita-basis-dictionary}
 \psi_n(q_\lambda)=c_\lambda(n),
 \qquad
 \psi_n(d_k)=c_k(n).
\end{equation}
In words, the class of a \((k+1)\)-cycle is represented on the fixed
scheme by the diagonal power sum
\begin{equation}\label{eq:Hikita-diagonal-power-sum}
 d_k=\overline m_{(k,k)}=\sum_{i=1}^n(x_iy_i)^k.
\end{equation}
This gives a direct meaning to the polynomial generators \(c_k\) of
the top Farahat--Higman algebra.

\begin{table}[ht]
\centering
\begin{tabular}{c|c|c}
reduced type & fixed-scheme function & cohomology class\\ \hline
\((k)\)&\(\overline m_{(k,k)}\)&\(c_k(n)\)\\
\(\lambda\)&\(q_\lambda\)&\(c_\lambda(n)\)\\
product of diagonal power sums
 &\(\prod_i\overline m_{(\lambda_i,\lambda_i)}\)
 &\(\prod_i c_{\lambda_i}(n)\)
\end{tabular}
\caption{The fixed-scheme/Farahat--Higman dictionary.  The second
and third rows should not be confused: \(q_\lambda\) represents the
basis vector \(c_\lambda\), whereas a product of diagonal generators
represents a cup product of one-part classes.}
\label{tab:Hikita-dictionary}
\end{table}

\subsection{Multiplication and small examples}

Multiplication in \(\mathscr M\) is elementary.  Multiplying
\(m_{(a,b)}\) by \(m_\Lambda\) either places \((a,b)\) on a new
index, or merges it with one of the pairs \((c,d)\) already present,
replacing that pair by \((a+c,b+d)\).  Multiplicities occur when
equal pairs are present.  Proposition
\ref{prop:Hikita-balanced-blocks} shows at once that, after reduction
modulo \eqref{eq:MacMahon-fixed-quotient}, this is the top
Farahat--Higman multiplication.  Thus the elementary merge rule for
pairs is a multisymmetric realization of all top connection
coefficients, not merely of multiplication by one generator.

For \(n=2\), put \(u=\overline m_{(1,1)}\).  The only reduced types
are \(\varnothing\) and \((1)\), and
\begin{equation}\label{eq:Hikita-n2}
 \C[Y_2^T]\simeq\C[u]/(u^2),
 \qquad u\longleftrightarrow c_1(2).
\end{equation}

For \(n=3\), put
\[
 u=\overline m_{(1,1)},\qquad
 v=\overline m_{(2,2)}.
\]
The top product of two transposition classes is
\(c_1^2=3c_2\).  Hence
\begin{equation}\label{eq:Hikita-n3}
 u^2=3v,\qquad uv=v^2=0,
 \qquad
 \C[Y_3^T]\simeq\C[u]/(u^3).
\end{equation}
The reduced fixed locus is one point, but its third-order nilpotent
neighbourhood remembers all three partitions of \(3\).

For \(n=4\), use
\[
 u=\overline m_{(1,1)},\quad
 v=\overline m_{(2,2)},\quad
 w=q_{(1,1)},\quad
 r=\overline m_{(3,3)}.
\]
They correspond respectively to
\(c_1,c_2,c_{11},c_3\).  Direct transposition counting gives
\begin{equation}\label{eq:Hikita-n4}
 u^2=3v+2w,\qquad
 uv=4r,\qquad
 uw=2r,\qquad
 u^3=16r,
\end{equation}
and every product of total reduced degree greater than \(3\) is zero.
The graded dimensions are \(1,1,2,1\), indexed by the five partitions
of \(4\).  This is the first example in which the ring is not
generated by \(u\) alone.

\subsection{Minimal generators}

The preceding examples raise a natural finite-dimensional question:
how many of the one-part classes are needed to generate the whole
ring?  Bianchi, Christgau, and Pedersen proved that, if
\(m=\lfloor n/2\rfloor\), each of the two families
\begin{equation}\label{eq:BCP-two-generating-families}
 c_1(n),c_2(n),\ldots,c_m(n)
 \qquad\hbox{and}\qquad
 c_1(n),c_{1^2}(n),\ldots,c_{1^m}(n)
\end{equation}
is a minimal set of multiplicative generators of
\(H^*(\Hilb^n(\C^2);\Q)\) \cite{BianchiChristgauPedersen}.  In their
notation these two families are respectively
\(\gamma_2,\ldots,\gamma_{m+1}\) and
\(\delta_1,\ldots,\delta_m\).  Equivalently, the space of
indecomposables has dimension one in each reduced degree
\(1,\ldots,m\), and vanishes in the other degrees.

The Catalan description of the second family in
\eqref{eq:BCP-two-generating-families}, together with the product
formulas which it suggests, is established algebraically in
Subsection~\ref{subsec:minimal-generators-Catalan}.
The corresponding multiplication rules for tautological and tangent
characteristic classes are collected in
Section~\ref{sec:characteristic-class-calculus}.

This also explains the Catalan numbers in the proof of
\cite{BianchiChristgauPedersen}.  Their change-of-generators argument
uses the products \(c_{1^s}c_{j-s}\); the relevant Pascal-type matrix
has Catalan pivots.  Proposition
\ref{prop:matching-forgotten-Catalan} shows that these numbers are
already coordinates of the generators \(c_{1^r}\).  They are not an
accidental by-product of Gaussian elimination.  From the present
viewpoint, the two minimal systems in
\eqref{eq:BCP-two-generating-families} are the one-part class
coordinates and their Catalan--Lagrange transforms.

\subsection{The equivariant deformation and the Hikita--Nakajima
picture}
\label{subsec:equivariant-Hikita}

The preceding construction has a one-parameter equivariant
deformation \cite{KrylovShlykov}. 
We decribe it in some detail, since it also
provides a geometric interpretation of the Rees algebra and of the
deformed dual basis introduced in Section
\ref{sec:equivariant-Lagrange}.

Let \(T=\C^\times\) act on \(\A^2\) by
\[
 t\cdot(x,y)=(t^{-1}x,ty),
\]
and write \(\hbar\) for the generator of
\(H_T^*(\mathrm{pt})=\C[\hbar]\).  Thus \(x\) and \(y\) have
weights \(-\hbar\) and \(\hbar\).  The induced action on
\(\Hilb^n(\A^2)\) is the anti-diagonal equivariance used throughout
the article.

We first describe the variety which replaces the symmetric product.
Let \(V=\C^n\).  For \(a\in\C\), consider quadruples
\begin{equation}\label{eq:deformed-ADHM-data}
 (X,Y,i,j)\in
 \End(V)^2\oplus V\oplus V^*
\end{equation}
satisfying the deformed ADHM equation
\begin{equation}\label{eq:deformed-ADHM-equation}
 [X,Y]+ij=a\,\operatorname{Id}_V.
\end{equation}
The group \(GL(V)\) acts by simultaneous conjugation on \(X,Y\),
and in the natural way on \(i,j\).  The affine quotient
\begin{equation}\label{eq:deformed-affine-quiver-variety}
 \mathfrak M_0(n,1)_a
 =\{(X,Y,i,j):\eqref{eq:deformed-ADHM-equation}\}
   /\!/GL(V)
\end{equation}
is the affine Nakajima variety of the Jordan quiver.  Letting \(a\)
vary gives a flat family
\[
 \mathfrak M_0(n,1)_{\A^1}\longrightarrow\A^1_a.
\]
At \(a=0\) its fibre is
\begin{equation}\label{eq:ADHM-zero-fibre-symmetric-product}
 \mathfrak M_0(n,1)_0\simeq\operatorname{Sym}^n(\A^2),
\end{equation}
whereas every nonzero fibre is (by definition) a Calogero--Moser variety.  The torus
\(T\) acts fibrewise by
\begin{equation}\label{eq:torus-deformed-ADHM}
 t\cdot(X,Y,i,j)=(t^{-1}X,tY,i,j).
\end{equation}

For an affine scheme \(Z=\Spec A\) over \(\A^1_a\), the
\emph{relative fixed-point scheme} \(Z^T\) is obtained by quotienting
\(A\) by the ideal generated by all its nonzero \(T\)-weight spaces.
The parameter \(a\) has weight zero and therefore remains a function
on \(Z^T\).  Consequently
\[
 \C[(\mathfrak M_0(n,1)_{\A^1})^T]
\]
is an algebra over \(\C[a]\), whose special fibre at \(a=0\) is the
fixed-scheme algebra \(\C[Y_n^T]\) considered above.

Let \(Z_n=Z(\C[\Sn_n])\), and recall
the homogenized class
\begin{equation}\label{eq:Hikita-homogenized-class}
 \widetilde K_\rho=u^{d(\rho)}K_\rho.
\end{equation}
If
\(K_\lambda K_\mu=\sum_\nu
 a_{\lambda\mu}^{\nu}K_\nu\), then
\begin{equation}\label{eq:Hikita-Rees-product}
 \widetilde K_\lambda\widetilde K_\mu
 =\sum_\nu a_{\lambda\mu}^{\nu}
 u^{d(\lambda)+d(\mu)-d(\nu)}\widetilde K_\nu.
\end{equation}
The exponent is nonnegative and even.
Hence the structure constants belong to
\(\C[\kappa]\), where
\begin{equation}\label{eq:Hikita-kappa-u-square}
 \kappa=u^2.
\end{equation}
We denote by \(\mathscr R_n\) the resulting free
\(\C[\kappa]\)-algebra with basis
\((\widetilde K_\rho)_{\rho\vdash n}\).  It is the parity-compressed
Rees algebra of the defect filtration.  Its two elementary
specializations are
\begin{equation}\label{eq:Hikita-Rees-specializations}
 \mathscr R_n/(\kappa)
 \simeq\gr Z_n,
 \qquad
 \mathscr R_n/(\kappa-1)\simeq Z_n.
\end{equation}

The equivariant Hikita--Nakajima theorem, proved in this case by
Krylov and Shlykov \cite{KrylovShlykov}, identifies the three
deformations:
\begin{equation}\label{eq:equivariant-Hikita-Nakajima}
 H_T^*(\Hilb^n(\A^2))
 \simeq
 \operatorname{Rees} Z_n
 \simeq
 \C[(\mathfrak M_0(n,1)_{\A^1})^T].
\end{equation}
Here the first and last algebras are naturally defined over
\(\C[\hbar]\), with the deformation coordinate \(a\) identified
with \(\hbar\).  In the class basis their multiplication depends only
on \(\hbar^2\); after the harmless possible sign dictated by the
choice of the two tangent weights, our parameter is
\begin{equation}\label{eq:equivariant-Hikita-parameter-dictionary}
 u=\hbar,\qquad \kappa=u^2=-t_1t_2
 \quad\text{for }(t_1,t_2)=(-\hbar,\hbar).
\end{equation}
Equivalently, \(\mathscr R_n\) is the form over
\(\C[\hbar^2]\) of the usual Rees algebra in
\eqref{eq:equivariant-Hikita-Nakajima}.

There is a particularly explicit description of the isomorphism.
For a symmetric polynomial \(f\), the central element
\[
 f(\Xi_n)=f(\xi_1,\ldots,\xi_n),
 \qquad
 \xi_k=\sum_{i<k}(i,k),
\]
is sent to the restriction to the relative fixed scheme of the
function
\begin{equation}\label{eq:JM-to-YX-spectrum}
 [(X,Y,i,j)]\longmapsto f(\alpha_1,\ldots,\alpha_n),
\end{equation}
where \(\alpha_1,\ldots,\alpha_n\) are the roots of the
characteristic polynomial of \(YX\).  The order of the roots is
irrelevant because \(f\) is symmetric.  For \(a\neq0\), the fixed
scheme is reduced and its points are indexed by partitions
\(\lambda\vdash n\); at the point labelled by \(\lambda\),
\begin{equation}\label{eq:YX-spectrum-contents}
 \{\alpha_1,\ldots,\alpha_n\}=aC_\lambda,
 \qquad
 C_\lambda=\{j-i:(i,j)\in\lambda\}.
\end{equation}
Thus the familiar Jucys--Murphy evaluation
\(f(\Xi_n)|_\lambda=f(C_\lambda)\) is the evaluation of a
regular function on the Calogero--Moser fixed point.

For \(a\neq0\) the fixed scheme consists of \(p(n)\) reduced points, so
its coordinate ring is the semisimple algebra
\(\bigoplus_{\lambda\vdash n}\C\).  At \(a=0\) these points coalesce
into the non-reduced fixed scheme supported at \(n[0]\); its
coordinate ring is local and its positive-degree ideal is nilpotent.
Algebraically this is the degeneration from the primitive central
idempotents to the Farahat--Higman basis.

Finally, our deformed dual basis has a direct interpretation in this
picture.  By Theorem
\ref{thm:equivariant-Lagrange-character},
\begin{equation}\label{eq:Hikita-equivariant-dual-basis}
 \mathbf G_\rho^{(n)}(u;X)
 =\frac{u^{-d(\rho)}}{n!}
  \sum_{\lambda\vdash n}
  (\dim\lambda)\chi^\lambda(\rho)
  \sigma_1[uXC_\lambda].
\end{equation}
It is the basis dual to the Rees class basis
\((\widetilde K_\rho)\).  Formula
\eqref{eq:YX-spectrum-contents} shows that its Cauchy factors are the
reproducing kernels for evaluation on the spectra of \(YX\).  For a
reduced partition \(\mu\) and \(\rho=\mu^+[n]\), its specialization
at \(u=0\) is precisely the
Lagrange function \(g_\mu\), by
\eqref{eq:G-special-fibre}; away from zero, the character sum is the
Fourier transform from the Rees class basis to the functions supported
at the Calogero--Moser fixed points.  Likewise the operators
\(\Delta_\rho(u)\) are the multiplication operators in the
coordinate ring of the relative fixed scheme.

\section{The homological Lagrange basis and the punctual fibre}
\label{sec:homological-Lagrange}

The preceding sections used the Lagrange functions as the basis dual to
the stable classes \(c_\mu\).  We now explain the geometric meaning of
this duality: in fixed weight the
dual vectors are Nakajima cycles supported on the punctual Hilbert
scheme, and multiplication by a stable class becomes cap product on
these cycles.  For the class of a long cycle this recovers the ordinary
incidence coalgebra of noncrossing partitions.  It also turns top
connection coefficients into intersection numbers on the punctual
fibre.

We shall need only the following facts.  If \(Y\) is
a complex algebraic variety, a compact subvariety \(Z\subset Y\) has a
fundamental homology class \([Z]\in H_*(Y)\), even when \(Z\) is
singular.  A cohomology class \(a\in H^*(Y)\) acts on homology by the
cap product \(a\cap-\).  If \(Z\) is compact and the degrees add up to
its real dimension, then
\[
 \int_Zi^*a=\langle a,i_*[Z]\rangle,
\]
where \(i:Z\hookrightarrow Y\) and the bracket is the evaluation of
cohomology on homology.  Nakajima's correspondences are naturally
defined as Borel--Moore classes because the ambient varieties are not
compact.  In the applications below all inserted surface classes are
the class of the origin; the resulting cycles are supported on a
compact punctual fibre and therefore define ordinary homology classes.

\subsection{The fixed-weight dual basis}

Put \(X_n=\Hilb^n(\A^2)\).  Recall that for a reduced partition
\(
 \mu=(\mu_1,\ldots,\mu_r)
\)
with \(N(\mu)=|\mu|+r\leq n\), the corresponding ordinary cycle type
is \(\mu^+[n]\).
By \eqref{eq:geometric-class-Frobenius}, the cohomology class
\(\operatorname{ev}_n(c_\mu)\) is represented in the symmetric-function
model by
\begin{equation}\label{eq:cohomological-cmu-Frobenius}
 \frac{p_{\mu^+[n]}}{z_{\mu^+[n]}}.
\end{equation}
Here, as usual,
\(
 z_\rho=\prod_{j\geq1}j^{m_j(\rho)}m_j(\rho)!
\).

Define \(G_{\mu,n}\in H_*(X_n;\Q)\) by
\begin{equation}\label{eq:def-homological-G}
 \bigl\langle\operatorname{ev}_n(c_\lambda),G_{\mu,n}\bigr\rangle
 =\delta_{\lambda\mu}.
\end{equation}
The symmetric-function representative of the
dual vector is therefore
\begin{equation}\label{eq:homological-G-power-sum}
 G_{\mu,n}\longleftrightarrow p_{\mu^+[n]}.
\end{equation}
The factor \(z_\rho\) has a simple meaning: \(p_\rho/z_\rho\) is
a normalized cohomology class, whereas \(p_\rho\) is its
homological dual.

Let \([0]\in H_0(\A^2)\) be the class of the origin and let
\(\mathfrak q_{-j}([0])\) denote the Nakajima creation operator which
adds a punctual subscheme of length \(j\) supported at the origin.
With the normalization
\(
 \mathfrak q_{-j}([0])\leftrightarrow p_j
\), formula \eqref{eq:homological-G-power-sum} becomes
\begin{equation}\label{eq:homological-G-Nakajima}
 G_{\mu,n}
 =\prod_{i=1}^{r}\mathfrak q_{-(\mu_i+1)}([0])
   \mathfrak q_{-1}([0])^{n-|\mu|-r}|0\rangle.
\end{equation}
The operators commute, so the order of the factors is irrelevant.
Formula \eqref{eq:homological-G-Nakajima} also shows that these classes
are supported on
\[
 P_n:=\Hilb^n_0(\A^2)
 =\{I\in X_n:\operatorname{Supp}(\C[x,y]/I)=\{0\}\},
\]
the punctual Hilbert scheme.  This is a projective variety, irreducible, and  of
complex dimension \(n-1\) \cite{Briancon}.

Let \(R=\C[x,y]\), \(\mathfrak m=(x,y)\), and
\(V_n=R/\mathfrak m^n\).  Every colength-\(n\) ideal supported at the
origin contains \(\mathfrak m^n\).  Hence
\begin{equation}\label{eq:punctual-Grassmannian-description}
 P_n=\left\{
 W\in\operatorname{Gr}(\dim V_n-n,V_n):xW\subset W, yW\subset W
 \right\}.
\end{equation}
The two invariance conditions are closed, so
\eqref{eq:punctual-Grassmannian-description} realizes \(P_n\) as a
closed subvariety of a projective Grassmannian.  In the commuting-matrix
model of Section~\ref{sec:Hilb}, it is the quotient of the cyclic triples
\((X,Y,v)\) for which \(X\) and \(Y\) are commuting nilpotent matrices.

The dense curvilinear locus is also explicit.  In the chart in which
\(x\) is a local parameter, its ideals are
\begin{equation}\label{eq:punctual-curvilinear-chart}
 \left(x^n,
 y-a_1x-a_2x^2-\cdots-a_{n-1}x^{n-1}\right),
\end{equation}
so this chart is \(\A^{n-1}\).  The boundary consists of local
algebras which cannot be generated by one element.  The torus-fixed
points are the monomial ideals \(I_\lambda\), indexed by partitions
\(\lambda\vdash n\).

There are therefore two related, but different, realizations of the
basis \(g_\mu\).  The symmetric function
\begin{equation}\label{eq:abstract-Lagrange-gmu}
 g_\mu=\prod_i g_{\mu_i},
 \qquad
 g_m=\frac1{m+1}h_m[(m+1)X],
\end{equation}
is the abstract stable basis dual to \(c_\mu\).  Its realization in
weight \(n\) as a homology class is not the naive evaluation of the
same symmetric function: it is the suspension
\begin{equation}\label{eq:homological-suspension}
 \operatorname{ev}_n^\vee(g_\mu):=G_{\mu,n}
 \longleftrightarrow p_{\mu^+[n]}.
\end{equation}
This distinction avoids confusing the Lagrange change of basis in the
stable algebra with the Fock-space identification of a fixed-weight
homology group.

\begin{example}[The long cycle]\label{ex:long-cycle-punctual}
Take \(\mu=(n-1)\).  Then \(\mu^+[n]=(n)\), and
\[
 G_{n-1,n}=\mathfrak q_{-n}([0])|0\rangle
 =(-1)^{n-1}[P_n].
\]
On the cohomological side the dual class is \(p_n/n\), since
\(z_{(n)}=n\).  Consequently
\[
 \langle p_n/n,G_{n-1,n}\rangle=1,
\]
exactly as required by \eqref{eq:def-homological-G}.
The class \([P_n]\) is the effective
fundamental class, whereas \(G_{n-1,n}\) is the vector dual to our
Lehn--Sorger cohomological normalization.  The latter sends
\(e_k(\Xi_n)\) to \((-1)^kc_k(\mathcal O^{[n]})\), and therefore
introduces the factor \((-1)^{n-1}\) in top degree.  For \(n=2\), this
is forced by \(P_2\simeq\PP^1\): the determinant of the tautological
bundle has degree \(1\), not \(-1\).
\end{example}

\subsection{Stable inverse and direct limits}
\label{subsec:stable-homology-limits}

The direct sum $\bigoplus_nH^*(X_n)$ is the Fock space graded by
weight.  The graded Farahat--Higman algebra is obtained from a different
construction: one fixes the defect and lets the weight tend to infinity.
We make this distinction precise.

For $d\geq0$, set
\[
 \mathscr C_{d,n}=H^{2d}(X_n;\Q),
 \qquad
 \mathscr H_{d,n}=H_{2d}(X_n;\Q).
\]
Define a transition map on cohomology by
\begin{equation}\label{eq:stable-cohomology-transition}
 \rho_n:\mathscr C_{d,n+1}\longrightarrow\mathscr C_{d,n},
 \qquad
 \rho_n\bigl(\operatorname{ev}_{n+1}(c_\lambda)\bigr)
 =\operatorname{ev}_{n}(c_\lambda),
\end{equation}
where the right-hand side is zero when $N(\lambda)>n$.  This is an
algebra quotient after taking the direct sum over $d$: in a
defect-additive factorization the support of each factor is contained
in the support of the product, so the span of the classes with minimal
support larger than $n$ is an ideal.

Let $\lambda^+=(\lambda_1+1,\ldots,\lambda_r+1)$ and put
$k=n-N(\lambda)$.  In Frobenius coordinates,
\[
 \operatorname{ev}_{n}(c_\lambda)
 \longleftrightarrow
 \frac{p_{\lambda^+}p_1^k}{z_{\lambda^+}k!}.
\]
Since multiplication by $p_1$ is adjoint, for the Hall scalar product,
to $p_1^\perp=\partial/\partial p_1$, we have
\begin{equation}\label{eq:p1-perp-stable-transition}
 p_1^\perp\left(
  \frac{p_{\lambda^+}p_1^{k+1}}
       {z_{\lambda^+}(k+1)!}
 \right)
 =\frac{p_{\lambda^+}p_1^k}{z_{\lambda^+}k!}.
\end{equation}
Thus $\rho_n$ is represented by $p_1^\perp$.

The adjoint transition on homology is the Nakajima creation operator
\begin{equation}\label{eq:stable-homology-transition}
 \iota_n:=\mathfrak q_{-1}([0]):
 \mathscr H_{d,n}\longrightarrow\mathscr H_{d,n+1},
 \qquad
 \iota_n(G_{\lambda,n})=G_{\lambda,n+1}.
\end{equation}
In symmetric-function coordinates it is multiplication by $p_1$.
The maps \eqref{eq:stable-cohomology-transition} and
\eqref{eq:stable-homology-transition} are adjoint for the
cohomology--homology pairing.  They arise from Nakajima
correspondences and their transposes; they are not induced by morphisms
$X_n\to X_{n+1}$.

Define the stable groups degree by degree by
\begin{equation}\label{eq:stable-cohomology-homology-limits}
 \mathscr C_d^{\mathrm{st}}
 :=\varprojlim_n\mathscr C_{d,n},
 \qquad
 \mathscr H_d^{\mathrm{st}}
 :=\varinjlim_n\mathscr H_{d,n}.
\end{equation}
If $\lambda\vdash d$, then
\[
 N(\lambda)=d+\ell(\lambda)\leq2d.
\]
Hence, for $d>0$, both systems are stationary for $n\geq2d$; for
$d=0$ they consist of the unit class from weight zero onward.  No
completion or topological dual is therefore needed in any fixed
degree.  In particular, $X_0$ contributes the unit and
$X_1=\A^2$ contributes only the degree-zero class.

\begin{proposition}[Stable Kronecker duality]
\label{prop:stable-Kronecker-duality}
There are canonical graded vector-space identifications
\begin{equation}\label{eq:stable-G-identifications}
 \mathcal G
 \xrightarrow{\sim}
 \mathscr C^{\mathrm{st}}:=\bigoplus_{d\geq0}\mathscr C_d^{\mathrm{st}},
 \qquad
 c_\lambda\longmapsto
 \bigl(\operatorname{ev}_n(c_\lambda)\bigr)_{n\geq0},
\end{equation}
and
\begin{equation}\label{eq:stable-G-dual-identification}
 \mathcal G^\circ
 \xrightarrow{\sim}
 \mathscr H^{\mathrm{st}}:=\bigoplus_{d\geq0}\mathscr H_d^{\mathrm{st}},
 \qquad
 c_\lambda^\vee\longmapsto [G_{\lambda,n}],
\end{equation}
where $\mathcal G^\circ=\bigoplus_d\mathcal G_d^*$ is the restricted
graded dual and $c_\lambda^\vee$ is the functional dual to $c_\lambda$.
Under Macdonald's symmetric-function realization,
$c_\lambda^\vee$ is represented by the Lagrange function $g_\lambda$.
Under these identifications the stable pairing is
\[
 \left\langle
  \bigl(\operatorname{ev}_n(c_\lambda)\bigr)_n,
  [G_{\mu,n}]
 \right\rangle=\delta_{\lambda\mu}.
\]
Moreover, the cup products on $\mathscr C^{\mathrm{st}}$ are the
Farahat--Higman product on $\mathcal G$.
\end{proposition}

\begin{proof}
By the Lehn--Sorger theorem, a basis of $\mathscr C_{d,n}$ is indexed
by the reduced partitions $\lambda\vdash d$ satisfying
$N(\lambda)\leq n$.  Formula
\eqref{eq:stable-cohomology-transition} preserves each basis vector
once it has appeared.  Since every partition of $d$ satisfies
$N(\lambda)\leq2d$, the inverse limit has the basis of compatible
families indexed by all $\lambda\vdash d$.  This proves
\eqref{eq:stable-G-identifications} degree by degree.

The classes $G_{\lambda,n}$ are dual to this basis by
\eqref{eq:def-homological-G}, and
\eqref{eq:stable-homology-transition} preserves their labels.  The
same stabilization argument gives
\eqref{eq:stable-G-dual-identification} and the displayed Kronecker
pairing.  Finally, the Lehn--Sorger cup product has the stable
coefficients $a_{\alpha\beta}^{\lambda}$ after deletion of the terms
whose minimal support exceeds $n$.  Passing to compatible families
therefore recovers the product of $\mathcal G$.
\end{proof}

The restricted dual in
\eqref{eq:stable-G-dual-identification} is essential: the unrestricted
linear dual would contain infinite products over the defect grading,
whereas the stable homology considered here is the direct sum of its
finite-dimensional homogeneous components.

\subsection{Cup product, diagonal and cap product}

Write the stable product as
\begin{equation}\label{eq:stable-constants-for-cap}
 c_\alpha c_\beta
 =\sum_\lambda a_{\alpha\beta}^{\lambda}c_\lambda.
\end{equation}
After deleting the terms whose minimal support exceeds \(n\), the same
constants describe the cup product on \(X_n\).  Duality gives two useful
geometric forms of this statement.

First let \(\delta_n:X_n\to X_n\times X_n\) be the diagonal.  Pairing
\((\delta_n)_*G_{\lambda,n}\) with a product of two cohomology classes
gives their cup product, hence
\begin{equation}\label{eq:diagonal-homological-G}
 (\delta_n)_*G_{\lambda,n}
 =\sum_{\alpha,\beta}
 a_{\alpha\beta}^{\lambda}
 G_{\alpha,n}\boxtimes G_{\beta,n}.
\end{equation}
Second, the cap product is the corresponding one-output operation:
\begin{equation}\label{eq:cap-homological-G}
 \operatorname{ev}_n(c_\alpha)\cap G_{\lambda,n}
 =\sum_\beta a_{\alpha\beta}^{\lambda}G_{\beta,n}.
\end{equation}
Indeed, pairing the right-hand side with
\(\operatorname{ev}_n(c_\gamma)\) gives
\(a_{\alpha\gamma}^{\lambda}\), while the left-hand side gives
\[
 \bigl\langle
  \operatorname{ev}_n(c_\alpha)
  \operatorname{ev}_n(c_\gamma),G_{\lambda,n}
 \bigr\rangle.
\]
Thus \eqref{eq:diagonal-homological-G} and
\eqref{eq:cap-homological-G} are 
the same Farahat--Higman constants viewed contravariantly.

\begin{example}\label{ex:cap-c1-square}
The identity \(c_1^2=3c_2+2c_{11}\) implies
\[
 \operatorname{ev}_n(c_1)\cap G_{2,n}=3G_{1,n},
 \qquad
 \operatorname{ev}_n(c_1)\cap G_{11,n}=2G_{1,n}.
\]
Equivalently, the coefficient \(3\) counts the three ways to split a
standard \(3\)-cycle minimally into two transpositions, whereas the
coefficient \(2\) counts the two orders of two prescribed disjoint
transpositions.
\end{example}

\subsection{The reduced incidence Hopf algebra and stable geometric duality}
\label{subsec:incidence-stable-duality}

Let $\mathcal H_{NC}$ be the reduced incidence Hopf algebra of the
hereditary family of noncrossing-partition lattices.  Its underlying
vector space is spanned by the isomorphism classes of intervals in the
lattices $NC_M$.  Its product is the Cartesian product of posets, and
its coproduct is
\begin{equation}\label{eq:incidence-general-coproduct}
 \Delta_{\mathrm{inc}}[P]
 =\sum_{x\in P}[\widehat0,x]\otimes[x,\widehat1].
\end{equation}
Put
\begin{equation}\label{eq:incidence-y-lambda}
 y_r=[NC_{r+1}],
 \qquad
 y_\lambda=\prod_i y_{\lambda_i}.
\end{equation}
Every interval in a noncrossing-partition lattice is a Cartesian
product of complete intervals $NC_r$.  Consequently
\[
 \mathcal H_{NC}=\Q[y_1,y_2,\ldots].
\]
The assignment
\begin{equation}\label{eq:incidence-Lagrange-isomorphism}
 \Phi_{NC}:\mathcal H_{NC}\longrightarrow\Sym,
 \qquad y_\lambda\longmapsto g_\lambda,
\end{equation}
is an isomorphism of graded Hopf algebras
\cite{Einziger,NovelliThibon2}.  We use $g_\lambda(X)$ rather than the
equivalent convention $g_\lambda(-X)$ used in some references.

We first describe the coproduct on a generator.  Let \(NC_M\) be the
lattice of noncrossing partitions of the cyclically ordered set
\([M]=\{1,\ldots,M\}\).  For \(\pi\in NC_M\), define its
\emph{reduced type}
\begin{equation}\label{eq:reduced-type-NC}
 \operatorname{rt}(\pi)
 =\bigl(|B|-1:B\in\pi,\ |B|>1\bigr),
\end{equation}
with the parts rearranged in decreasing order.  Singleton blocks make
no contribution.  The interval below \(\pi\) decomposes as
\begin{equation}\label{eq:NC-lower-interval-product}
 [0_M,\pi]\simeq\prod_{B\in\pi}NC_{|B|};
\end{equation}
hence it is represented by
\(g_{\operatorname{rt}(\pi)}=\prod_{B,\,|B|>1}g_{|B|-1}\).

Let \(K(\pi)\) be the Kreweras complement.  If each block is read in
cyclic order, \(\pi\) defines a permutation \(\sigma_\pi\); the
defining property of the complement is
\begin{equation}\label{eq:Kreweras-factorization}
 \sigma_\pi\sigma_{K(\pi)}=(1\,2\,\cdots\,M).
\end{equation}
Moreover
\[
 |\operatorname{rt}(\pi)|
 +|\operatorname{rt}(K(\pi))|=M-1,
\]
so \eqref{eq:Kreweras-factorization} is a minimal factorization of the
long cycle.  Conversely every minimal factorization into two
permutations is obtained in this way.  Taking \(M=n+1\) gives
\begin{equation}\label{eq:Lagrange-NC-coproduct-expanded}
 \Delta g_n
 =\sum_{\pi\in NC_{n+1}}
 g_{\operatorname{rt}(\pi)}\otimes
 g_{\operatorname{rt}(K(\pi))}.
\end{equation}
Under \eqref{eq:incidence-Lagrange-isomorphism}, this is precisely the
coproduct \eqref{eq:incidence-general-coproduct} of the total interval
$y_n=[NC_{n+1}]$.  The general case follows by multiplicativity.

We may now formulate the duality without passing through two unrelated
copies of the algebra of symmetric functions.

\begin{theorem}[Stable geometric Hopf duality]
\label{thm:stable-geometric-Hopf-duality}
There is a canonical graded Hopf pairing
\begin{equation}\label{eq:FH-incidence-Hopf-pairing}
 \langle c_\lambda,y_\mu\rangle_{\mathrm{st}}
 =\delta_{\lambda\mu}
\end{equation}
which identifies the graded Farahat--Higman algebra with the restricted
graded dual of the reduced incidence Hopf algebra:
\begin{equation}\label{eq:G-incidence-graded-dual}
 \mathcal G\simeq\mathcal H_{NC}^{\circ}.
\end{equation}
Under Proposition~\ref{prop:stable-Kronecker-duality}, the basis vector
$y_\lambda$ is represented geometrically by the stable homology class
$[G_{\lambda,n}]$, and the incidence coproduct is represented by the
homological diagonal:
\begin{equation}\label{eq:incidence-coproduct-geometric-diagonal}
 \Delta_{\mathrm{inc}}y_\nu
 =\sum_{\alpha,\beta}a_{\alpha\beta}^{\nu}
   y_\alpha\otimes y_\beta
 \quad\longleftrightarrow\quad
 (\delta_n)_*G_{\nu,n}
 =\sum_{\alpha,\beta}a_{\alpha\beta}^{\nu}
   G_{\alpha,n}\boxtimes G_{\beta,n}.
\end{equation}
\end{theorem}

\begin{proof}
By Macdonald's theorem and
\eqref{eq:incidence-Lagrange-isomorphism},
\[
 \Delta_{\mathrm{inc}}y_\nu
 =\sum_{\alpha,\beta}a_{\alpha\beta}^{\nu}
   y_\alpha\otimes y_\beta.
\]
Therefore
\begin{align*}
 \langle c_\alpha c_\beta,y_\nu\rangle_{\mathrm{st}}
 &=\langle c_\alpha\otimes c_\beta,
      \Delta_{\mathrm{inc}}y_\nu\rangle_{\mathrm{st}}\\
 &=a_{\alpha\beta}^{\nu}.
\end{align*}
This proves that the incidence coproduct is dual to the
Farahat--Higman product.  Since every homogeneous component has finite
dimension, the pairing is perfect degree by degree and gives
\eqref{eq:G-incidence-graded-dual}.  Finally,
\eqref{eq:incidence-coproduct-geometric-diagonal} is
\eqref{eq:diagonal-homological-G} under the stable identifications
\eqref{eq:stable-G-identifications}--
\eqref{eq:stable-G-dual-identification}.
\end{proof}

For completeness, the product on stable homology which corresponds to
the Cartesian product of intervals can be written in Fock coordinates
as
\begin{equation}\label{eq:stable-homology-outer-product}
 [G_{\lambda,n}]\odot[G_{\mu,m}]
 :=[G_{\lambda\sqcup\mu,n+m}].
\end{equation}
This is well defined because replacing either representative by its
image under \eqref{eq:stable-homology-transition} multiplies both
sides by $p_1$.  Equivalently, it is the outer product of symmetric
functions, or the concatenation of the commuting Nakajima creation
operators.  It is not the intersection product on a fixed $X_n$.
The coproduct on $\mathcal G$ dual to this product is
\begin{equation}\label{eq:G-coproduct-dual-incidence-product}
 \Delta_{\mathcal G}c_\nu
 =\sum_{\lambda\sqcup\mu=\nu}c_\lambda\otimes c_\mu,
\end{equation}
where the sum is over ordered pairs of partitions whose multiset union
is $\nu$.  Repeated parts do not introduce binomial coefficients,
because the monomials $y_\lambda$ in
\eqref{eq:incidence-y-lambda} are not divided powers.

For comparison with \eqref{eq:cap-homological-G}, formula
\eqref{eq:Lagrange-NC-coproduct-expanded} says
\begin{equation}\label{eq:NC-cap-long-cycle}
 \operatorname{ev}_{n+1}(c_\alpha)\cap G_{n,n+1}
 =\sum_{\substack{\pi\in NC_{n+1}\\
             \operatorname{rt}(\pi)=\alpha}}
 G_{\operatorname{rt}(K(\pi)),n+1}.
\end{equation}
Thus the long-cycle component of the general Hopf duality is the usual
Kreweras description of the incidence coproduct.

\begin{example}[The first two coproducts]
For \(NC_3\), the bottom and top elements give
\(1\otimes g_2\) and \(g_2\otimes1\), while its three rank-one
partitions give \(g_1\otimes g_1\).  Hence
\begin{equation}\label{eq:Delta-g2-example}
 \Delta g_2=g_2\otimes1+1\otimes g_2+3g_1\otimes g_1.
\end{equation}
For \(NC_4\), the six rank-one elements have complementary reduced
types distributed as four copies of \((2)\) and two copies of
\((1,1)\).  Kreweras complementation exchanges ranks one and two, so
\begin{align}\label{eq:Delta-g3-example}
 \Delta g_3={}&g_3\otimes1+1\otimes g_3\\
 &+(4g_2+2g_{11})\otimes g_1
   +g_1\otimes(4g_2+2g_{11}).
\end{align}
The coefficients in the second formula already refine the total
Narayana number \(6\) by reduced cycle type.
\end{example}

\subsection{Intersection numbers on the punctual Hilbert scheme}

Let \(i_n:P_n\hookrightarrow X_n\), and abbreviate
\begin{equation}\label{eq:punctual-restricted-class}
 \gamma_\alpha=i_n^*\operatorname{ev}_n(c_\alpha).
\end{equation}
Since
\begin{equation}\label{eq:punctual-fundamental-sign}
 i_{n*}[P_n]=(-1)^{n-1}G_{n-1,n},
\end{equation}
the projection formula and
\eqref{eq:def-homological-G} give the following direct translation of
top connection coefficients.

\begin{theorem}\label{thm:punctual-stable-intersections}
If \(|\alpha^{(1)}|+\cdots+|\alpha^{(r)}|=n-1\), then
\begin{equation}\label{eq:punctual-general-intersection}
 \int_{P_n}
  \gamma_{\alpha^{(1)}}\cdots\gamma_{\alpha^{(r)}}
 =(-1)^{n-1}[c_{n-1}]
   \bigl(c_{\alpha^{(1)}}\cdots c_{\alpha^{(r)}}\bigr).
\end{equation}
Equivalently, \((-1)^{n-1}\) times this intersection number counts
minimal factorizations of the fixed long cycle
\((1\,2\,\cdots\,n)\) into permutations of reduced types
\(\alpha^{(1)},\ldots,\alpha^{(r)}\).  It also counts chains in
\(NC_n\) whose successive quotient intervals have these reduced types.
\end{theorem}

\begin{proof}
By the projection formula and Example~\ref{ex:long-cycle-punctual},
\begin{align*}
 \int_{P_n}\prod_j\gamma_{\alpha^{(j)}}
 &=\left\langle
   \prod_j\operatorname{ev}_n(c_{\alpha^{(j)}}),
   (-1)^{n-1}G_{n-1,n}\right\rangle\\
 &=(-1)^{n-1}[c_{n-1}]\prod_jc_{\alpha^{(j)}}.
\end{align*}
The coefficient has the factorization interpretation by the definition
of the Farahat--Higman product.  Since the defects add to \(n-1\), the
factorization is minimal.  Applying successively the two-factor
correspondence \eqref{eq:Kreweras-factorization} gives the equivalent
description by a chain of noncrossing partitions.
\end{proof}

The elementary symmetric functions give an especially simple closed
family.  Jucys' identity says that \(e_k(\Xi_n)\) is the sum of all
permutations of defect \(k\), and
\begin{equation}\label{eq:ek-Chern-punctual}
 \operatorname{ev}_n(e_k)=(-1)^kc_k(\mathcal O^{[n]}).
\end{equation}
The number of chains in \(NC_n\) with prescribed rank jumps
\(k_1,\ldots,k_r\), where \(k_1+\cdots+k_r=n-1\), is
\begin{equation}\label{eq:NC-chain-rank-jumps}
 \frac1n\prod_{j=1}^r\binom n{k_j}.
\end{equation}
One may obtain \eqref{eq:NC-chain-rank-jumps} directly from the
iterated coproduct \eqref{eq:Lagrange-NC-coproduct-expanded}: after
summing over all reduced types of size \(k_j\), the multivariate
Lagrange coefficient is \(n^{-1}\prod_j\binom n{k_j}\).
Combining this enumeration with Theorem
\ref{thm:punctual-stable-intersections} gives
\begin{equation}\label{eq:punctual-ek-intersections}
 \int_{P_n}\prod_{j=1}^r\operatorname{ev}_n(e_{k_j})
 =(-1)^{n-1}\frac1n\prod_{j=1}^r\binom n{k_j},
\end{equation}
and therefore
\begin{equation}\label{eq:punctual-Chern-intersections}
 \int_{P_n}\prod_{j=1}^r c_{k_j}(\mathcal O^{[n]})
 =\frac1n\prod_{j=1}^r\binom n{k_j}.
\end{equation}

\begin{example}[Cayley's number]
Taking \(r=n-1\) and \(k_1=\cdots=k_r=1\) in
\eqref{eq:punctual-ek-intersections} gives
\begin{equation}\label{eq:punctual-Cayley}
 \int_{P_n}\operatorname{ev}_n(e_1)^{n-1}
 =(-1)^{n-1}n^{n-2},
 \qquad
 \int_{P_n}c_1(\mathcal O^{[n]})^{n-1}=n^{n-2}.
\end{equation}
The sign-free geometric statement is the second integral, or the
projective degree \eqref{eq:punctual-projective-degree}.
Combinatorially it is at once the number of maximal chains in
\(NC_n\), the number of minimal transposition factorizations of a fixed
long cycle, and Cayley's number of labelled trees on \(n\) vertices.
\end{example}

Formula \eqref{eq:punctual-Cayley} has a direct projective 
meaning.  Let
\begin{equation}\label{eq:punctual-determinant-polarization}
 \mathcal L_n:=\det(\mathcal O^{[n]})|_{P_n}.
\end{equation}
The determinant line bundle
\(\det(\mathcal O^{[n]})\) is the standard relatively very ample line
bundle for the Hilbert--Chow morphism \cite{HaimanHilbert}; hence
\(\mathcal L_n\) is ample.  Taking
\(k_1=\cdots=k_{n-1}=1\) gives
\begin{equation}\label{eq:punctual-projective-degree}
 \deg_{\mathcal L_n}P_n
 =\int_{P_n}c_1(\mathcal L_n)^{n-1}
 =n^{n-2}.
\end{equation}
Thus Cayley's number is the projective degree of the punctual Hilbert
scheme for its natural determinant polarization.
\begin{example}[The top Segre class]
Since the inverse of the total Chern class is represented by the
complete functions,
\[
 s_k(\mathcal O^{[n]})=\operatorname{ev}_n(h_k).
\]
The coefficient of \(c_{n-1}\) in \(h_{n-1}\) is
\begin{align*}
 [c_{n-1}]h_{n-1}
 &=\langle h_{n-1},g_{n-1}\rangle\\
 &=\frac1n\langle h_{n-1},h_{n-1}[nX]\rangle
  =\frac1n\binom{2n-2}{n-1}.
\end{align*}
Therefore
\begin{equation}\label{eq:punctual-top-Segre-Catalan}
 \int_{P_n}s_{n-1}(\mathcal O^{[n]})
 =(-1)^{n-1}\operatorname{Cat}_{n-1}.
\end{equation}
The same Catalan number counts the elements of \(NC_n\); here it is an
intersection number on the punctual fibre rather than merely a
coefficient in a symmetric-function expansion.
\end{example}

\begin{example}[Weights two, three and four]\label{ex:punctual-small-n}
For \(n=2\),
\[
 \int_{P_2}\operatorname{ev}_2(e_1)=-1,
 \qquad
 \int_{P_2}c_1(\mathcal O^{[2]})=1.
\]
For \(n=3\), the two rank-jump compositions of \(2\) give
\[
 \int_{P_3}\operatorname{ev}_3(e_1)^2=3,
 \qquad
 \int_{P_3}\operatorname{ev}_3(e_2)=1,
\]
hence
\[
 \int_{P_3}c_1(\mathcal O^{[3]})^2=3,
 \qquad
 \int_{P_3}c_2(\mathcal O^{[3]})=1.
\]
For \(n=4\),
\begin{align*}
 \int_{P_4}\operatorname{ev}_4(e_1)^3&=-16,&
 \int_{P_4}\operatorname{ev}_4(e_1)\operatorname{ev}_4(e_2)&=-6,&
 \int_{P_4}\operatorname{ev}_4(e_3)&=-1,
\end{align*}
and therefore
\begin{align*}
 \int_{P_4}c_1(\mathcal O^{[4]})^3&=16,&
 \int_{P_4}c_1(\mathcal O^{[4]})c_2(\mathcal O^{[4]})&=6,&
 \int_{P_4}c_3(\mathcal O^{[4]})&=1.
\end{align*}
The first value can be refined by reduced type.  Since
\[
 c_1^2=3c_2+2c_{11},
 \qquad
 [c_3](c_1c_2)=4,
 \qquad
 [c_3](c_1c_{11})=2,
\]
one obtains
\[
 [c_3]c_1^3=3\cdot4+2\cdot2=16.
\]
Thus the sixteen maximal chains of \(NC_4\) split according to the
reduced type of their intermediate rank-two permutation.
\end{example}

\subsection{Further consequences of the Hopf duality}

Theorem~\ref{thm:stable-geometric-Hopf-duality} applies to iterated
products and diagonals.  If
\[
 c_{\lambda^{(1)}}\cdots c_{\lambda^{(r)}}
 =\sum_\nu
 a_{\lambda^{(1)},\ldots,\lambda^{(r)}}^\nu c_\nu,
\]
then
\begin{equation}\label{eq:iterated-incidence-coproduct-application}
 \Delta_{\mathrm{inc}}^{(r-1)}y_\nu
 =\sum_{\lambda^{(1)},\ldots,\lambda^{(r)}}
 a_{\lambda^{(1)},\ldots,\lambda^{(r)}}^\nu
 y_{\lambda^{(1)}}\otimes\cdots\otimes y_{\lambda^{(r)}}.
\end{equation}
Thus a differential-operator computation in $\mathcal G$ simultaneously
computes an iterated homological diagonal, a family of fixed-weight cup
products, and the number of noncrossing multichains with prescribed
successive interval types.  Summing over all types of prescribed ranks
gives Edelman's formula \eqref{eq:NC-chain-rank-jumps}
\cite{Edelman}; restricting the factors to cycles gives Biane's formula
for minimal factorizations of a long cycle \cite{Biane}.

There are also applications not requiring the Hilbert-scheme
realization.  The characters of $\mathcal H_{NC}$ are the multiplicative
functions on noncrossing partitions.  Their convolution is transported,
through \eqref{eq:incidence-Lagrange-isomorphism}, to multiplication of
the corresponding formal series; this is the Nica--Speicher transform
reviewed in \cite{NovelliThibon2}.  The antipode is the M\"obius
inversion of the incidence algebra and is transported to
$g_n(X)\mapsto g_n(-X)$.  Hence the same Lagrange formalism gives chain
enumeration, M\"obius inversion, and top connection coefficients.

Finally, the equivariant Lagrange basis of
Section~\ref{sec:equivariant-Lagrange} deforms the coefficients of
\eqref{eq:iterated-incidence-coproduct-application}.  At present this is
best regarded as a deformation of the stable homological coproduct.

\section{Conclusion}

The Lehn Chern character operator and the Lehn--Sorger description of
cup product give a geometric realization of the graded
Farahat--Higman algebra $\G$.  They also realize its multiplication
operators inside the universal enveloping algebra of a Block Lie
algebra.  Macdonald's top connection coefficients are both the
structure constants of $\G$ and intersection numbers on punctual
Hilbert schemes.

Two normalizations enter this description.  The product $\star_n$ is
transported literally from the center of $\Q[\Sn_n]$ and its
defect-associated graded is the cup product.  The product $\times_n$
is $\star_n/n!$ and is the normalization naturally acting on the
rational stable series.  

We computed the relations between several bases of $\G$, obtained
product rules, and gave normally ordered differential operators for
tautological Chern and Segre classes and for characteristic classes of
the tangent bundle.  These formulas explain the occurrence of Catalan,
Fuss--Catalan, and Cayley numbers in terms of Jucys--Murphy evaluations
and intersection theory.

The stable cohomology algebra is the inverse limit of the fixed-defect
cohomology groups, whereas its graded dual is the direct limit of the
corresponding homology groups.  Under this pairing, $\mathcal G$ is the
restricted graded dual of the reduced incidence Hopf algebra of
noncrossing partitions.  The Farahat--Higman product is dual to the
incidence coproduct, and the latter is realized geometrically by the
homological diagonal.

The Rees algebra retains the lower-defect information discarded by
ordinary cup product.  Its anti-diagonal equivariant realization gives
a deformation of the basis dual to the stable class sums.  At parameter
zero this basis is $(g_\mu)$; at nonzero parameter its coproduct records
higher-genus factorizations.  This degeneration is described by the
defect homogenization of the vertex operator of \cite{LascouxThibon}
and relates the content operators to Dubrovin's quantized Hopf
hierarchy.  We also discussed Hikita's model of
$H^*(\Hilb^n(\C^2))$ and gave an independent proof of his result.

\section*{Acknowledgments}
The author used ChatGPT (OpenAI) as an interactive aid in organizing
the manuscript, editing the English text, exploring mathematical ideas, and checking
computer-algebra calculations.  All mathematical statements and
conclusions remain the responsibility of the author.

\end{document}